\documentclass[12pt]{amsart}
\usepackage[T1]{fontenc}
\usepackage{lmodern,amsmath,amssymb,mathtools,mathrsfs,microtype}
\DeclareMicrotypeSet[expansion]{bodytext}{encoding={T1},family={lmr,lmss}}
\UseMicrotypeSet[expansion]{bodytext}
\usepackage[letterpaper,margin=1in]{geometry}
\usepackage{enumitem}
\usepackage{needspace}
\usepackage[colorlinks=true,linkcolor=blue,citecolor=blue,urlcolor=blue]{hyperref}
\hypersetup{pdftitle={Extensions with an AF ideal and a real-rank-zero AT quotient. I. Classification, range, and groupoid models},pdfauthor={George A. Elliott, Chun Guang Li, Zhuang Niu}}
\allowdisplaybreaks[2]
\newcommand{\C}{\mathbb C}
\newcommand{\T}{\mathbb T}
\DeclareRobustCommand{\AT}{\texorpdfstring{\ensuremath{\mathrm{A}\mathbb{T}}}{AT}}
\newcommand{\M}{\mathrm M}
\newcommand{\Ellgr}{\operatorname{Ell}_{\mathrm{gr}}}
\newcommand{\V}{\mathrm V}
\newcommand{\U}{\mathrm U}

\newcommand{\Cstar}{\mathrm{C}^*}
\newcommand{\Cr}{\mathrm{C}_r^*}
\newcommand{\ind}{\operatorname{ind}}
\newcommand{\Z}{\mathbb Z}
\newcommand{\Kzero}{\mathrm{K}_0}
\newcommand{\Kone}{\mathrm{K}_1}
\newcommand{\id}{\mathrm{id}}
\newcommand{\Ad}{\operatorname{Ad}}

\newcommand{\rr}{\operatorname{rr}}
\newcommand{\sr}{\operatorname{sr}}
\newcommand{\Inv}{\operatorname{Inv}}
\newcommand{\dist}{\operatorname{dist}}
\newcommand{\diag}{\operatorname{diag}}

\newtheorem{theorem}{Theorem}[section]
\newtheorem{lemma}[theorem]{Lemma}
\newtheorem{proposition}[theorem]{Proposition}
\newtheorem{corollary}[theorem]{Corollary}
\newtheorem{introtheorem}{Theorem}

\theoremstyle{definition}
\newtheorem{definition}[theorem]{Definition}
\newtheorem{remark}[theorem]{Remark}
\newtheorem{example}[theorem]{Example}
\numberwithin{equation}{section}
\title[Extensions with an AF ideal and an \AT{} quotient. I]{Extensions with an AF ideal\\and a real-rank-zero \AT{} quotient.\\I. Classification, range, and groupoid models}
\author[G. A. Elliott]{George A. Elliott}
\address{Department of Mathematics, University of Toronto, 40 St. George Street, Toronto, Ontario M5S 2E4, Canada}
\email{elliott@math.toronto.edu}
\author[C. G. Li]{Chun Guang Li}
\address{School of Mathematics and Statistics, Northeast Normal University, Changchun 130024, P. R. China}
\email{licg864@nenu.edu.cn}
\author[Z. Niu]{Zhuang Niu}
\address{Department of Mathematics and Statistics, University of Wyoming, Laramie, WY 82071, USA}
\email{zniu@uwyo.edu}
\begin{document}
\begin{abstract}
Consider separable unital $\Cstar$-algebras with a distinguished
AF ideal and a real-rank-zero \AT{} quotient. They are shown to be
classified by their scaled projection monoid diagrams with the middle
unit, the graded dimension range of the quotient, and the index map.
The range of this invariant is characterized, and every such extension
is shown to admit an untwisted principal groupoid model of dynamic
asymptotic dimension at most one.
\end{abstract}
\maketitle
\tableofcontents

\section{Introduction}

The classification of nonsimple $\Cstar$-algebras has been part
of the classification programme from the beginning. In Elliott's
classification of AF algebras \cite{ElliottAF}, the scaled ordered
$\Kzero$ group records the projection classes, and its order
ideals correspond to the ideals of the algebra. An extension of
one AF algebra by another is again AF. The role of dimension
groups in classifying such extensions was studied by Handelman
\cite{Handelman} and by Brown and Elliott \cite{BrownElliott}.

For inductive limits of circle algebras, or \AT{} algebras, there
is a further question. Which classes in $\Kone$ can be represented
in a given projection corner? Elliott's classification of
real-rank-zero (RR0) \AT{} algebras \cite{ElliottAT} includes
nonsimple algebras and records this information in the graded
dimension range. Lin and R\o rdam \cite{LR} showed that an extension
of two RR0 \AT{} algebras is again an RR0 \AT{} algebra precisely
when both boundary maps in the six-term exact sequence vanish.

In this paper we allow a nonzero index map. We consider a
separable unital extension
\begin{equation}\label{intro-extension}
 0\longrightarrow I\overset{\iota}{\longrightarrow}A
 \overset{q}{\longrightarrow}Q\longrightarrow0
\end{equation}
with $I$ AF and $Q$ an RR0 \AT{} algebra. We distinguish $I$
since $Q$ itself may have AF ideals. Neither endpoint need be
simple. The ideal may be nonstable and nonessential, and there
is no restriction on the ideal lattice. The middle algebra has
real rank zero (Proposition~\ref{af-middle-rr0}). The boundary map into $\Kone(I)=0$ vanishes, and $A$ is an
\AT{} algebra precisely when $\partial_A:\Kone(Q)\to\Kzero(I)$
vanishes.

A related classification in the presence of nonzero index is
that of Lin and Su \cite{LS} for RR0 limits of generalized
Toeplitz algebras. Their building blocks use extensions of
$C(\T)$ by the compact operators, and their invariant includes
the projection monoid and data from partial isometries.
Yao and Fang \cite{YF2010,YF2012} showed that this class of
limits does not exhaust the extensions in \eqref{intro-extension}.
Their examples include one with ideal $\mathcal K$ and another
with simple quotient.

What does the projection monoid of $A$ retain about the index?
Write $\V(D)$ for the monoid of Murray--von Neumann classes of
matrix projections over $D$, and $\Sigma(D)$ for its native scale,
the classes represented in $D$ itself. Identify $\V(I)$ with
$\Kzero(I)^+$ and with its image in $\V(A)$. For $y=[p]\in\V(Q)$ put
\[
 H_Q(y)=\operatorname{im}\bigl(\Kone(p\M_n(Q)p)
              \longrightarrow\Kone(Q)\bigr),\qquad p\in\M_n(Q).
\]
This is the subgroup supported on the corner of $p$.
Lemma~\ref{lem-sixterm-full-support-scale} gives the local index formula,
for $m\in\V(A)$ and $a,b\in\V(I)$,
\begin{equation}\label{intro-local-index}
 m+a=m+b\quad\Longleftrightarrow\quad
 a-b\in\partial_A\bigl(H_Q(q_*m)\bigr).
\end{equation}
At $m=[1_A]$ this detects the whole index image. In particular
a nonzero index prevents cancellation, even for some stably
finite middle algebras. Over a proper quotient support the
subgroup can be smaller. Passing to $\Kzero(A)$ identifies $m+a$
and $m+b$ whenever $a-b\in\operatorname{im}\partial_A$, regardless
of that support. This loss of information motivates both the
classification and the range theorem.

\medskip
\noindent\textbf{Classification.}
We use the marked diagram
\[
 (\V(I),\Sigma(I))\longrightarrow(\V(A),\Sigma(A))
                  \longrightarrow(\V(Q),\Sigma(Q))
\]
together with $[1_A]$, Elliott's graded dimension range
$\Ellgr(Q)$ and $\partial_A$. Denote these data by $\Inv(A,I)$.
Given the quotient monoid and scale, the graded data amount to
$\Kone(Q)$ and the subgroups $H_Q(y)$
(Lemma~\ref{quotient-graded-range}). For example, for a finite
direct sum $Q=\bigoplus_j Q_j$ of simple algebras,
$H_Q(y)=\bigoplus_{y_j\ne0}\Kone(Q_j)$.

For a second extension $(B,J)$ of the same kind write $R=B/J$. A unital morphism
of the invariants is determined by a pair of maps
\[
 \Theta:\V(A)\longrightarrow\V(B),\qquad
 \eta:\Kone(Q)\longrightarrow\Kone(R).
\]
Here $\Theta$ is a monoid map preserving the unit class and
carrying $\V(I)$ into $\V(J)$. It induces both endpoint monoid
maps $\theta_I,\theta_Q$ and preserves the scales
(Remark~\ref{rem:finite-control-transfer}). The group homomorphism
$\eta$ must satisfy
\[
 G(\theta_I)\partial_A=\partial_B\eta,\qquad
 \eta(H_Q(y))\subseteq H_R(\theta_Q(y))\quad(y\in\V(Q)),
\]
where $G(\theta_I)$ is the map on group completions.
These are exactly the conditions in Definition~\ref{def-invariant}.

\begin{introtheorem}\label{intro-classification}
Let $(A,I)$ and $(B,J)$ be as in \eqref{intro-extension}.
Unital homomorphisms $A\to B$ carrying $I$ into $J$, up to
approximate unitary equivalence by unitaries in $B$, correspond
bijectively to unital morphisms $\Inv(A,I)\to\Inv(B,J)$.
Every isomorphism of the invariants is induced by a unital
isomorphism carrying $I$ onto $J$.

If $\Kone(B)=0$, every unit-preserving monoid map
$\Theta:\V(A)\to\V(B)$ carrying $\V(I)$ into $\V(J)$ determines
exactly one such approximate unitary equivalence class.
\end{introtheorem}

Theorem~\ref{thm-marked-classification} gives the full statement
and proof of Theorem~\ref{intro-classification}. In particular,
among extensions with vanishing middle $\Kone$, the triple
\[
             \bigl(\V(A),[1_A],\V(I)\bigr)
\]
is a complete invariant.

For homomorphisms, the map on the ideal may be degenerate or
have a kernel. A realizing homomorphism is injective exactly when $\Theta$
kills no nonzero class in $\Sigma(A)$
(Corollary~\ref{cor-homomorphism-embedding}).

For homomorphisms the target $B$ may be any
separable unital RR0 algebra with an AF ideal $J$
(Theorems~\ref{thm-homomorphism-classification}
and~\ref{thm-marked-classification}). In this generality the
support condition requires each class in $\eta(H_Q(y))$,
for $y\in\Sigma(Q)$, to be represented by a unitary in the
quotient corner of class $\theta_Q(y)$, completed by the identity.
When $\Kone(B)=0$ no separate odd data are needed.

\medskip
\noindent\textbf{Comparison with six-term data.}
The use of the six-term exact sequence as a classification
invariant goes back to R\o rdam's work \cite{RordamExtensions}
on essential extensions of certain stable purely infinite
simple algebras. Eilers, Restorff and Ruiz \cite{ERR} treated
full extensions of certain classifiable algebras, including
the positive cones on the two endpoint $\Kzero$ groups in the
invariant. For certain unital extensions of \AT{} algebras,
Wei \cite{Wei} combined the six-term sequence with the Elliott
invariants of the endpoints to obtain classification up to stable
isomorphism. In the quasidiagonal case considered there, adding
the unit class gives classification up to isomorphism.

How much of the invariant in Theorem~\ref{intro-classification}
can be recovered from a single six-term sequence?
For simple $Q$ the pointed six-term sequence with the cones on
all three $\Kzero$ groups classifies the marked extensions.
The same holds if every nonzero quotient projection class supports
all of $\Kone(Q)$ (Corollary~\ref{cor-simple-quotient-ordered-sixterm}).

For general $Q$ two difficulties arise. The extensions in
Remark~\ref{rem-sixterm-fixed-endpoint-counterexample} have the
same endpoints, the same support subgroups and the same index.
They differ in which ideal classes lie below lifts of a fixed
quotient projection. Their middle algebras have centres $\C^2$
and $\C$. In Example~\ref{ex:global-local-support} the
isomorphisms of six-term sequences mix the quotient support
subgroups. This gives infinitely many full essential stably
finite extensions with isomorphic pointed ordered six-term
sequences and pairwise nonisomorphic projection monoids.

One can instead use groups attached to suitable ideals. For
algebras over a finite space, Meyer and Nest \cite{MeyerNest}
organized the $\mathrm K$-groups of subquotients and their
natural maps into filtrated $\mathrm K$-theory. Their four-point
example also shows that these data can be insufficient in general.
In our setting the following family of local groups with their
positive cones recovers the middle monoid, even when the cones
give only preorders. For each $y\in\V(Q)$
let $L_y$ be the ideal generated by the entries of a projection
representing $y$. The fibre over $y$ is precisely the set of
positive classes in $\Kzero(q^{-1}(L_y))$ mapping to $y$ in
$\Kzero(L_y)$. Addition over $y,z$ takes place in the group for
$y+z$, using the inclusion maps
(Section~\ref{subsec-compatible-monoid-presentation}).

\medskip
\noindent\textbf{Outline of the classification argument.}
For an invariant isomorphism the endpoint maps can be realized
separately by AF classification \cite{ElliottAF} and the
classification of RR0 \AT{} algebras \cite[Section~7]{ElliottAT}.
The problem is to realize the compatible middle map.
Theorem~\ref{thm:existence-full-target} treats existence at
a finite circle stage. The sequence algebra
map agrees on the ideal with the constant copy of the chosen
ideal map. Its unital completely positive lifts induce the
prescribed quotient map up to a fixed inner conjugacy in the quotient.

For uniqueness we first align the maps on the AF preimage of
the constant matrices. Section~\ref{sec-local-buffers} then
compares the circle lifts in the idealizer of the common image
of the ideal. Proposition~\ref{local-marked-operator}
uses cycles and a logarithm annihilating this image, with Lin's
results \cite{LinExp,LinKone} applied at the individual coordinates.
Section~\ref{sec:quotient-models} uses small eigenvalue variation
\cite{BE} to supply the matrix corners for this comparison.

In Theorem~\ref{eventual-uniqueness} the finite tests depend
only on the source, the finite set and the tolerance. One quotient $\Kone$ test per later
summand containing a wrapping copy suffices, with an error bound
independent of the degrees. Section~\ref{sec:finite-control-intertwining}
gives the intertwining arguments. For uniqueness alone the ideal
of the unital RR0 target need only have vanishing $\Kone$
(Lemma~\ref{lem:finite-composition}).

\Needspace{19\baselineskip}
\medskip
\noindent\textbf{Range.}
The local formula \eqref{intro-local-index} also gives a
criterion for a proposed monoid and index to occur. Here we fix
the quotient algebra itself and allow arbitrary real rank. Write $x\le y$ in a monoid if $x+z=y$ for some $z$.
An equality $x_1+x_2=z_1+z_2$ admits a refinement if
there is a matrix $(v_{ij})$ over the monoid with row sums
$x_i$ and column sums $z_j$.

\begin{introtheorem}\label{intro-range}
Fix a separable AF algebra $I$, a nonzero separable unital \AT{}
algebra $Q$ and a homomorphism $\delta:\Kone(Q)\to G=\Kzero(I)$.
Let $M$ be a commutative monoid containing $J=G^+$ as an order
ideal. Suppose an element $u\in M$ and a monoid map $\pi:M\to\V(Q)$ satisfy
\[
 M/J\overset{\bar\pi}{\cong}\V(Q),\qquad
 \pi(u)=[1_Q],\qquad J\cap[0,u]=\Sigma(I),
\]
where $\bar\pi$ is induced by $\pi$ on the algebraic ideal
quotient. Thus $\pi(x)=\pi(y)$ exactly when $x+a=y+b$ for
some $a,b\in J$. Assume that every equality $x+y=z+a$ in $M$ with
$a\in J$ admits a refinement.

There is a separable unital extension of $Q$ by $I$ realizing
the diagram $J\hookrightarrow M\overset{\pi}{\to}\V(Q)$ with
unit $u$, middle scale $[0,u]$ and index $\delta$ if and only if
\[
 \operatorname{Stab}_M(m):=\{a-b:a,b\in J,\ m+a=m+b\}
       =\delta(H_Q(\pi(m)))\qquad(m\in M).
\]
An essential realization exists in this case precisely when
every nonzero $m$ dominates a nonzero element of $J$.
\end{introtheorem}

The full range criterion, Theorem~\ref{thm-intrinsic-af-at-range},
includes Theorem~\ref{intro-range} and gives shorter tests when
$M$ has full refinement. In that case it suffices to check the
identity at one lift of each rank-one block class from a single
unital circle presentation of $Q$. If in addition $Q$ is simple,
the test at $u$ alone suffices.

The construction in Sections~\ref{sec-compatible-range-presentations}--\ref{sec-intrinsic-af-at-range}
attains the least possible Busby kernel. For RR0 quotients every realization
has this kernel. The last remark
of Section~\ref{sec-intrinsic-af-at-range} gives a single diagram
with $I=\mathcal K$, $Q=C(\T)$ and zero index for which every
proper ideal of $Q$ occurs as kernel.

For comparison, suppose $I,Q\ne0$, $Q$ has RR0 and $I$ has
no nonzero unital quotient. Prescribe only $\delta$ and an
extension of abelian groups
\[
 0\longrightarrow G/\operatorname{im}\delta\longrightarrow K
     \longrightarrow\Kzero(Q)\longrightarrow0
\]
with a chosen lift of $[1_Q]$, leaving the cone of $K$ unspecified.
An essential realization of this pointed sequence exists precisely
when every bounded trace on $I$ annihilates the index image (Theorem~\ref{prop-continuous-scale-index-range}).
For stable $I$ every such sequence admits a full essential
realization, and all full realizations give the maximal middle
cone (Theorem~\ref{thm-stable-pointed-range}). For a single circle,
Theorem~\ref{thm:nonstable-circle-index-range} computes the index
range for nonzero nonunital AF ideals. Section~\ref{sec-middle-elementary-range}
computes the middle monoid for finite sums of matrix circles.

\Needspace{10\baselineskip}
\medskip
\noindent\textbf{Groupoid models.}
For RR0 quotients we also ask for a groupoid model of the
entire extension. Putnam \cite{PutnamGroupoid} constructed
minimal equivalence relations on the Cantor set with prescribed
$\mathrm K$-theory in the simple case. The construction of
$\Cstar$-diagonals by Li and Raad \cite{LiRaad} covers, in
particular, \AT{} algebras. Here the model must realize the
marked ideal and the index map as well as the quotient.

\begin{introtheorem}\label{intro-groupoid-model}
Every extension \eqref{intro-extension} is isomorphic to the
untwisted reduction sequence
\[
 0\longrightarrow \Cr(G|_U)\longrightarrow \Cr(G)
   \longrightarrow \Cr(G|_{Y\setminus U})\longrightarrow0
\]
of a second-countable locally compact Hausdorff principal amenable
ample groupoid $G$ with compact unit space $Y$ and invariant
open set $U$. The reduction over $U$ is AF. For $Q\ne0$ the
closed reduction can be taken to be the cyclic model of
Section~\ref{grp:sec:quotient}.

There is an open AF subgroupoid $H$ with unit space $Y$ and
$H|_U=G|_U$. Every $G$-orbit is a union of at most two $H$-orbits,
each dense in that orbit. Intersection with $\Cr(H)$ identifies
the ideal lattices of $\Cr(G)$ and $\Cr(H)$, and restriction
is an affine homeomorphism of their tracial state spaces.
For $A\ne0$ the unit ball of $\Cr(H)$ is dense in the unit ball
of $\Cr(G)$ for the uniform tracial $2$-seminorm.

For every compact $K\subseteq G$ there is a clopen colouring of
$Y$ with at most two colours such that every arrow of $K$ with
both ends of the same colour belongs to $H$.

In particular $G$ has dynamic asymptotic dimension at most one.
For $A\ne0$,
\[
 \dim_{\mathrm{nuc}} A=
 \begin{cases}
 0&\text{if }Q\text{ is AF},\\
 1&\text{otherwise}.
 \end{cases}
\]
\end{introtheorem}

Theorem~\ref{intro-groupoid-model} is the unital case of
Theorem~\ref{thm:groupoid-realization}, which also treats nonunital
extensions by allowing locally compact unit spaces. In the unital case the AF subalgebra $\Cr(H)$ contains
the marked ideal and the seminorm above is
\[
 \|a\|_{2,u}=\sup_{\tau\in\mathrm T(A)}\tau(a^*a)^{1/2}
      \qquad (a\in A=\Cr(G),\ A\ne0).
\]
Here $Q$ is AF exactly when $\Kone(Q)=0$. The dimension bound
uses the theorem of Guentner, Willett and Yu \cite{GWY}.
For a related estimate for full extensions with stable ideal see
\cite[Theorem~C]{EFS}.

\Needspace{8\baselineskip}
\medskip
\noindent\textbf{Connection with Part II.}
The stably finite extension in
Example~\ref{grp:ex:odometer} is essential with simple quotient, $\Kone(A)=0$
and $\dim_{\mathrm{nuc}}A=1$. Its index sends a generator to
$(\mathbf1,-\mathbf1)$, ruling out a Cantor realization with
one minimal component.

Part~II \cite[Theorems~A--C]{ENII} determines the range for
aperiodic Cantor systems with finitely many minimal components.
For orbit equivalence we allow infinitely many components.
It suffices that in one system their union be closed and the
residual ideal satisfy one of two conditions. When both unions
are closed, a homeomorphism inducing the same isomorphism of
reduced monoids as a given orbit equivalence is a uniform limit
of orbit equivalences inducing that isomorphism.

\medskip
\noindent\textbf{Acknowledgements.}
The work was carried out using ChatGPT.
The first author is supported by an NSERC Discovery Grant,
the second author is supported by an NNSF Grant of China
(No.~12671150), and the third author is supported by a
Simons Foundation Grant (MP-TSM-00002606).

\section{The invariant and finite AF lifting}

We describe the invariant and its morphisms, then prove the lifting
results for finite sums of matrix circles.

\medskip
\noindent\textbf{Conventions.}
We assume separability of the extension algebras and endpoints,
allowing nonseparable auxiliary sequence, multiplier and corona
algebras. Homomorphisms between unital algebras are unital unless otherwise
specified. Maps of marked ideals, ideal and corner inclusions and
individual component maps of direct sums need not be unital.

\medskip
\noindent\textbf{Projection monoids and native scales.}
For a $\Cstar$-algebra $D$, not necessarily unital, let
$\M_\infty(D)=\bigcup_{n\geq1}\M_n(D)$, using the embeddings
$x\mapsto\diag(x,0)$. Two projections $p,q\in\M_\infty(D)$
are Murray--von Neumann equivalent, written $p\sim q$, if, after
adjoining zero corners, there is a partial isometry $v$ with
$v^*v=p$ and $vv^*=q$. The \emph{projection monoid} is
\[
 \V(D)=\operatorname{Proj}(\M_\infty(D))/\!\sim,
 \qquad [p]+[q]=[p\oplus q],\qquad 0=[0].
\]
It is a conical commutative monoid. In its algebraic preorder,
$x\leq y$ means $x+z=y$ for some $z\in\V(D)$.
The \emph{native projection scale} is the subset
\[
 \Sigma(D)=\{[p]\in\V(D):p=p^*=p^2\in D\}.
\]
It is hereditary for this preorder and need not be closed under
addition. If $D$ is unital, then
$\Sigma(D)=[0,[1_D]]=\{x\in\V(D):x\leq[1_D]\}$.
We write $G(M)$ for the Grothendieck group of a commutative monoid
$M$. For AF algebras, $\V(D)$ is cancellative and identifies with
$\Kzero(D)^+$, with $G(\V(D))=\Kzero(D)$ and its usual projection
scale. For a general middle algebra we retain $\V(D)$ itself.

Let $\mathscr C$ be the class of pairs $(A,I)$ in
\eqref{intro-extension}, with $I$ AF and $Q$ an arbitrary unital RR0
\AT{} algebra. No restriction is imposed on its ideal lattice.
Finite-dimensional summands are allowed. A zero quotient has unit zero and no $\Kone$ tests.
If $I=A$, then $[1_B]\in\V(J)$ forces $B=J$ for a unital morphism,
so the AF classification theorems apply. If only the target quotient vanishes, all symbols agree in
the zero quotient and the first case of
Proposition~\ref{local-marked-operator} applies to the target
sequence algebra.

\Needspace{9\baselineskip}
\begin{definition}[Elliott's graded dimension range]
\label{elliott-graded-invariant}
For a unital RR0 \AT{} algebra $Q$ write
\begin{equation}\label{elliott-quotient-data}
 \Ellgr(Q)=\bigl(\mathrm{K}_*(Q),\mathrm{K}_*(Q)_+,D_*(Q),[1_Q]\bigr),
 \qquad \mathrm{K}_*(Q)=\Kzero(Q)\oplus \Kone(Q).
\end{equation}
The graded positive cone consists of pairs
\[
 ([p],[v+(1_n-p)]),\qquad
 p\in\operatorname{Proj}(\M_n(Q)),\quad
 v\in U(p\M_n(Q)p),\quad n\geq1.
\]
The graded dimension range $D_*(Q)$ consists of the same pairs with
$p\in Q$ and $v\in U(pQp)$. The zero corner contributes $(0,0)$.
An isomorphism preserves the grading, graded positive cone, graded
dimension range, and distinguished unit. These are Elliott's quotient
data \cite{ElliottAT}.
\end{definition}

The following notation also applies to the finite circle algebras
used later, without a real rank hypothesis. For $x\in\V(Q)$
choose a projection $p\in\M_n(Q)$ with $[p]=x$
and define its corner-support subgroup by
\begin{equation}\label{corner-support-subgroup}
 H_Q(x)=\operatorname{im}\bigl(\Kone(p\M_n(Q)p)
                   \longrightarrow \Kone(Q)\bigr).
\end{equation}
The map uses corner inclusion and the canonical identification
$\Kone(\M_n(Q))=\Kone(Q)$. Equivalently, if $L_x\triangleleft Q$ is
the ideal generated by the matrix entries of $p$, then
$H_Q(x)=\operatorname{im}(\Kone(L_x)\to \Kone(Q))$.
Indeed $p$ is full in $\M_n(L_x)$, so these two images agree by
Morita invariance. Murray--von Neumann equivalent projections generate
the same ideal after stabilization. Hence $L_x$ and $H_Q(x)$ depend
only on $x$. When $Q$ has real rank zero,
Proposition~\ref{af-middle-rr0} below shows that all these
corner and ideal $\Kone$ maps are injective. In particular $H_Q(x)$
retains the $\Kone$ group supported on the ideal generated by $x$.

\begin{definition}\label{def-invariant}\label{def-invariant-morphism}
Write $Q=A/I$ and $R=B/J$ for the quotients of pairs
$(A,I),(B,J)\in\mathscr C$. The invariant $\Inv(A,I)$ is the scaled diagram
\begin{equation}\label{invariant-diagram}
 \V(I)\overset{\iota_*}{\longrightarrow}\V(A)
 \overset{q_*}{\longrightarrow}\V(Q),
\end{equation}
with its full scales and $[1_A]$, together with $\Ellgr(Q)$ and the map
$\partial_A:\Kone(Q)\to \Kzero(I)$.
A \emph{unital morphism} to $\Inv(B,J)$ consists of monoid maps
$\theta_I,\Theta,\theta_Q$ intertwining \eqref{invariant-diagram},
carrying each native scale into the corresponding target scale and
satisfying $\Theta([1_A])=[1_B]$, together with a group homomorphism
$\eta:\Kone(Q)\to \Kone(R)$.  The graded map
$\kappa=G(\theta_Q)\oplus\eta$ must carry the graded positive cone
and the graded dimension range into their target counterparts.
We also require
\begin{equation}\label{boundary-compatibility}
 G(\theta_I)\partial_A=\partial_B\eta.
\end{equation}
No component map is assumed injective or surjective.  An
\emph{isomorphism} is a morphism admitting an inverse of the same kind.
Every unital homomorphism $A\to B$ carrying $I$ into $J$ induces such
a morphism by functoriality.
\end{definition}

By Lemma~\ref{quotient-graded-range} the graded condition for a
morphism amounts to $\eta(H_Q(x))\subseteq H_R(\theta_Q(x))$ for
all $x\in\V(Q)$. Applying it also to the inverse gives, for an
isomorphism,
\begin{equation}\label{corner-support-compatibility}
 \eta(H_Q(x))=H_R(\theta_Q(x))\qquad(x\in\V(Q)).
\end{equation}

When $Q=\bigoplus_{i\in S}Q_i$ is a finite direct sum of simple
algebras, write $x=(x_i)$. Then
\[
 H_Q(x)=\bigoplus_{x_i\ne0}\Kone(Q_i).
\]
The minimal nonzero order ideals of $\V(Q)$ are the summand
monoids, since every nonzero projection in a simple summand is
full. Hence \eqref{corner-support-compatibility} requires $\eta$
to respect the permutation of summands induced by $\theta_Q$.
For example, a shear of $\mathbb Z^2$ cannot permute the two
coordinate subgroups when both summands have $\Kone=\mathbb Z$.
A summand with zero $\Kone$ contributes nothing to $H_Q(x)$.

\begin{lemma}[The quotient's graded dimension range]\label{quotient-graded-range}
For a unital RR0 \AT{} algebra $Q$, the data
$(\V(Q),\Sigma(Q),\Kone(Q),(H_Q(x))_x)$ are equivalent to Elliott's
graded ordered $\mathrm{K}$-theory with its graded dimension range. More
precisely, cancellation identifies $\V(Q)$ with $\Kzero(Q)^+$, and
\begin{align}
 \mathrm{K}_*(Q)_+&=\{(x,g):x\in\V(Q),\ g\in H_Q(x)\},
       \label{quotient-graded-cone}\\
 D_*(Q)&=\{(x,g):x\in\Sigma(Q),\ g\in H_Q(x)\}.
       \label{quotient-graded-scale}
\end{align}
Let $R$ be another such algebra and $\theta_Q:\V(Q)\to\V(R)$ a
unit-preserving monoid map. For a homomorphism $\eta:\Kone(Q)\to\Kone(R)$,
preserving both graded sets in the forward direction amounts to
$\eta(H_Q(y))\subseteq H_R(\theta_Q(y))$ for $y\in\Sigma(Q)$.
These inclusions then hold for all $x\in\V(Q)$.
\end{lemma}
\begin{proof}
\AT{} algebras have stable rank one, hence cancellation. By definition a
positive graded class is represented by a projection $p$ in a matrix
algebra and a unitary $u$ in its corner, registered globally as
$u+(1-p)$. The graded dimension range uses projections in $Q$ itself.
Stable rank one passes to the corner, and every class of its $\Kone$
group is represented by an actual corner unitary
\cite[Theorem~2.10]{RieffelU}. This proves
\eqref{quotient-graded-cone} and \eqref{quotient-graded-scale}.

Write $u=[1_Q]$ and $x\le nu$, $n\ge1$. By continuity of ordered
$\Kzero$, represent $x,u,nu-x$ by nonnegative rank vectors at a
common circle stage. Pass to a later stage where the relation
holds exactly, so the vectors $X,U$ for $x,u$ satisfy $X\le nU$.
Let $y_j$ be the images of the coordinatewise vectors
$\min\{U,(X-(j-1)U)_+\}$ for $1\le j\le n$. Then $x=\sum_j y_j$,
$y_j\le y_1\le u$ and $y_1\le x\le ny_1$. Subequivalence to a
finite sum of copies implies membership in the generated ideal, so
$L_x=L_{y_1}$. Thus
\begin{equation}\label{support-from-graded-scale}
 H_Q(x)=H_Q(y_1),\qquad y_1\in\Sigma(Q),\qquad y_1\le x\le ny_1.
\end{equation}
The same bounds give $H_R(\theta_Q(x))=H_R(\theta_Q(y_1))$.
This proves the assertion on morphisms by taking fibres.
Moreover $(x,g)=(y_1,g)+\sum_{j>1}(y_j,0)$ for $g\in H_Q(x)$,
so the graded dimension range generates the cone. Its even
projection is the scale, with largest element $u$.
\end{proof}

\Needspace{9\baselineskip}
\begin{proposition}[Elliott quotient realization]
\label{elliott-quotient-realization}
Let $Q$ and $R$ be separable unital \AT{} algebras of real rank zero,
not necessarily simple. Let
\begin{align*}
 \theta_0&:(\Kzero(Q),\Kzero(Q)^+,\Sigma(Q),[1_Q])
       \longrightarrow(\Kzero(R),\Kzero(R)^+,\Sigma(R),[1_R]),\\
 \theta_1&:\Kone(Q)\longrightarrow \Kone(R)
\end{align*}
be isomorphisms. We claim that the following conditions are equivalent.
\begin{enumerate}[label=\textup{(\roman*)},leftmargin=*]
\item $\theta_1(H_Q(x))=H_R(\theta_0(x))$ for every
$x\in \Kzero(Q)^+$.
\item $\theta_0\oplus\theta_1$ is an isomorphism
$\Ellgr(Q)\to\Ellgr(R)$.
\item There is a unital isomorphism $\gamma:Q\to R$ with
$\gamma_{*i}=\theta_i$ for $i=0,1$.
\end{enumerate}
\end{proposition}
\begin{proof}
Lemma~\ref{quotient-graded-range} identifies the graded cone and
range with the corner-support data, proving the equivalence of
\textup{(i)} and \textup{(ii)}. By the proof of Elliott's Theorem~7.1 and the observation
in \cite[Section~7.3]{ElliottAT}, every prescribed graded group
isomorphism carrying $D_*(Q)$ onto $D_*(R)$ is induced by an
isomorphism of the algebras. This applies to nonsimple RR0
\AT{} algebras as well. This gives \textup{(ii)}$\Rightarrow$\textup{(iii)}.
The resulting isomorphism is unital. Finally, an algebra isomorphism
carries projection corners to the corresponding corners, so naturality
of their $\Kone$ inclusions proves \textup{(iii)}$\Rightarrow$\textup{(i)}.
\end{proof}

\begin{remark}[Scope of the quotient invariant]\label{elliott-quotient-scope}
Both $\mathrm{K}$-groups of an \AT{} algebra are torsion free, since this holds
at every circle-algebra stage and passes to direct limits. Elliott's
classification applies directly to this class, so no total-$\mathrm{K}$-theory
or coefficient-order reduction is needed. The graded dimension range
retains the supports of $\Kone$ classes in nonsimple quotients. We make no corresponding simplification for general
nonsimple RR0 AH algebras with torsion.
\end{remark}

For an invariant isomorphism, AF classification realizes $\theta_I$
by an isomorphism $\alpha:I\to J$.
Proposition~\ref{elliott-quotient-realization} realizes the quotient
graded dimension-range map $\kappa$ by a unital isomorphism
$\gamma:Q\to R$. In particular $\gamma$ realizes
$(\theta_Q,\eta)$. Thus the compatible data can be expressed as
\begin{equation}\label{compatible-concrete-data}
 \Theta\iota_*^A=\iota_*^B\V(\alpha),\qquad
 q_*^B\Theta=\V(\gamma)q_*^A,
 \qquad \alpha_{*0}\partial_A=\partial_B\gamma_{*1}.
\end{equation}
Only the invariant maps of $\alpha$ and $\gamma$ are prescribed in the
classification conclusion.

\medskip
\noindent\textbf{Lifting the generators.}
A homomorphism from a finite sum of matrix circles is determined
by its values on the constant matrix units and one corner unitary
per summand. We first lift the matrix units. For the circle
coordinates we shall need partial isometries with control of
both defect projections.

\begin{lemma}\label{af-finite-frames}
Let $D$ be finite-dimensional and unital, and let $B$ be unital.
A monoid map $\V(D)\to\V(B)$ carrying $[1_D]$ to $[1_B]$ is realized
by a unital homomorphism. Two such homomorphisms with the same $\V$-map
are unitarily conjugate. If two possibly nonunital homomorphisms $D\to J$ into an AF
algebra have the same $\V$-map, they are conjugate by a unitary
in $1+J$.
\end{lemma}
\begin{proof}
Write $D=\bigoplus_a\M_{d_a}$. Choose representatives for the images
of its minimal-projection classes. The unit equation says that their
orthogonal sum, with multiplicities $d_a$, is equivalent in a finite
matrix algebra to $1_B\oplus0$. Transporting these projections and
matrix units along that equivalence puts the required representation
inside $B$.

If two projections $p,q\in B$ have the same class in $\V(B)$, an
implementer in a matrix algebra is supported by
$(q\oplus0)$ and $(p\oplus0)$. Its only nonzero matrix entry is the
first one, so it is an actual partial isometry in $B$. Choose these
implementers for the corresponding minimal projections and propagate
them along the two matrix-unit systems. Their sum is a unitary because
both representations are unital.

For maps into $J$ the same sum is a partial isometry in $J$
between the two supports. Use the unitization $J^\dagger$ obtained
by adjoining a new unit even when $J$ has one. This is AF, so
cancellation gives an equivalence of the complementary projections.
Multiply the complementary implementer by a scalar so that its
image in $J^\dagger/J$ is $1$, then add it to the original partial
isometry. The resulting unitary agrees with that partial isometry
on its initial support. In an ambient unital algebra $B$ containing $J$,
the map $x+\lambda1^\dagger\mapsto x+\lambda1_B$ gives the
required unitary in $1_B+J$.
\end{proof}

The inclusion $\V(J)\to\V(B)$ of an ideal is injective since an implementer
between ideal projections is itself supported in the ideal. Likewise,
for a hereditary subalgebra $H$ of AF $J$, the map $\Kzero(H)\to \Kzero(J)$
is injective. AF cancellation reduces equality of projection classes
to an equivalence, and its supported implementer belongs to $H$.

\begin{lemma}\label{af-constant-preimage}
If $I$ is AF and $D\subset E/I$ is finite-dimensional, its preimage
$C=q^{-1}(D)$ is AF. Suppose now that $E$ is unital and $q(1_E)\in D$. Then there
is a unital finite-dimensional $D_0\subset C$ mapping onto $D$.
The quotient-bearing summands of $D_0$ give matrix-frame lifts whose
total support is a projection $p\le1$, with $1-p\in I$.
One can choose an increasing unital AF exhaustion $(D_n)$ of $C$
containing $D_0$, for which $I_n=D_n\cap I$ have dense union in $I$.
Their units form a projection approximate unit for $I$ and commute
with $D_0$.
\end{lemma}
\begin{proof}
AF algebras are closed under extensions
\cite[Theorem~III.6.3]{Davidson}, so $C$ is AF.
In any increasing unital finite-dimensional exhaustion the images in
the finite-dimensional quotient are increasing subalgebras with dense
union. Their dimensions stabilize, and an image is eventually all of
$D$. Split that finite-dimensional quotient by its direct summands.
This gives the stated matrix frame and ideal residual. One can
start an exhaustion at any such $D_0$ by
\cite[Theorem~III.3.4]{Davidson}.

Let $\lambda:D\to D_0$ be the section given by the quotient-bearing
summands. It need not be unital. For $d\in D_n$ and $x\in I$,
\[
 d-\lambda q(d)\in I_n,\qquad
 \|x-(d-\lambda q(d))\|\le 2\|x-d\|.
\]
Thus $\bigcup_n I_n$ is dense in $I$. The unit of $I_n$ is central
in $D_n$ since $I_n$ is an ideal there. These units are increasing
and form the required approximate unit.
\end{proof}

\begin{lemma}\label{af-partial-unitary-lift}
Let $B$ be unital and let $J\triangleleft B$ be AF. Every quotient
unitary $a\in B/J$
has a partial-isometry lift $v$ with defects in $J$. It has a unitary
lift precisely when its index vanishes. We use the convention
\begin{equation}\label{index-convention}
 \partial[a]=[1-v^*v]-[1-vv^*].
\end{equation}
\end{lemma}
\begin{proof}
More generally let $P,Q\in B$ be projections and $x\in QBP$
with $\bar x^*\bar x=\bar P$, $\bar x\bar x^*=\bar Q$ in $B/J$.
We seek a partial isometry $v\in QBP$ with $\bar v=\bar x$.
If $\bar P=0$ take $v=0$. Otherwise $x^*x-P\in PJP$, so choose
a projection $e\in PJP$ with $\|(P-e)(x^*x-P)(P-e)\|<1$. Then
\[
 v=x(P-e)\big((P-e)x^*x(P-e)\big)^{-1/2}
\]
works, using the inverse in the $P-e$ corner. In either case
$e=P-v^*v\in PJP$ and $f=Q-vv^*\in QJQ$. If $[e]=[f]$ in
$\Kzero(J)$, AF cancellation gives a partial isometry $w\in fJe$ from $e$ to $f$.
Then $v+w$ has the same symbol and supports $P,Q$.

Apply this to $P=Q=1_B$ and any lift $x$ of $a$. The defects
have equal class precisely when the index vanishes by
\eqref{index-convention}, and a unitary lift has zero defects.
\end{proof}

\begin{lemma}[Prescribed defects]\label{af-literal-defects}
Let $B$ be unital, $J\triangleleft B$ AF, $\pi:B\to B/J$ the
quotient map and $p\in B$ a projection. Let $r,s\in pJp$ be
projections and $a\in\U(\bar p(B/J)\bar p)$, where $\bar p=\pi(p)$.
There is $T\in pBp$ with
\[
 \pi(T)=a,\qquad T^*T=p-r,\qquad TT^*=p-s
\]
if and only if
\begin{equation}\label{literal-defect-conditions}
 \partial_B[a+1-\bar p]=[r]-[s]\quad\text{in }\Kzero(J).
\end{equation}
Equivalently $\partial_p[a]=[r]-[s]$ in $\Kzero(pJp)$.
In particular the index condition implies $[p-r]=[p-s]$ in $\V(B)$.
\end{lemma}
\begin{proof}
Necessity follows by applying \eqref{index-convention} to $T+1-p$.
Conversely put $P=p-r$ and $Q=p-s$. Compress any lift of $a$
on the left by $Q$ and on the right by $P$. By the rectangular
construction in Lemma~\ref{af-partial-unitary-lift} there is
$v\in QBP$ with symbol $a$, $v^*v=P-e$ and $vv^*=Q-f$ for
projections $e\in PJP$ and $f\in QJQ$. The defects of $v+1-p$
are $r+e$ and $s+f$. Hence
\[
 [r]-[s]=\partial_B[a+1-\bar p]=[r]+[e]-[s]-[f].
\]
Thus $[e]=[f]$ in $\Kzero(J)$ and the same construction fills the
two residual defects, giving $T$. This includes $\bar p=0$.
Naturality and injectivity of $\Kzero(pJp)\to\Kzero(J)$ give
the equivalent corner formulation.
\end{proof}

\begin{lemma}[Port correction]\label{af-port}
Let $p,s$ be as in Lemma~\ref{af-literal-defects}.
Suppose $c,d\in J$ are partial isometries with the same initial
projection and with both final projections below $p-s$. There is
$Z\in\U(pBp)$ with $Z-p\in pJp$ such that $Zs=s$ and $Zd=c$.
\end{lemma}
\begin{proof}
Set $q=p-s$ and $H=qJq$. The partial isometry $cd^*\in H$ has
initial projection $dd^*$ and final projection $cc^*$. As in
Lemma~\ref{af-finite-frames}, complete it in $H^\dagger$ and
map the new unit to $q$. The resulting unitary $W$ of $qBq$
has $W-q\in H$ and $Wd=cd^*d=c$. Take $Z=s+W$.
\end{proof}

\begin{lemma}[Preparing defects]\label{af-prepare-defects}
Use the unital setting and the exhaustion of
Lemma~\ref{af-constant-preimage}. For finitely many projections
$p_a\in D_0$ let $v_a\in p_a E p_a$ be partial isometries whose
symbols are unitaries relative to $q(p_a)$. Given $\varepsilon>0$,
there is one $n$ such that each $v_a$ can be perturbed by less than
$\varepsilon$ within its corner, preserving its symbol, to a partial
isometry with both defects in $p_a I_n p_a$. This holds also for
finitely many matrix amplifications.
\end{lemma}
\begin{proof}
The two defects belong to $p_a I p_a$. By density of the increasing
union of $p_a I_n p_a$, approximate them by selfadjoints there
and cut at $1/2$ to obtain arbitrarily close projections at a
single stage. For an old and a new defect $r,r'$ in this corner
the polar unitary of
\[
 r'r+(p_a-r')(p_a-r)
\]
conjugates $r$ to $r'$, has symbol $q(p_a)$ and tends to $p_a$
as $\|r-r'\|\to0$. If $u,w$ are these unitaries for the initial
and final defects, replace $v_a$ by $wv_a u^*$. The new defects
lie under the central unit of $I_n$ in $D_n$. For a matrix corner use the same argument in the
amplified stages and take a common final index.
\end{proof}

In particular one may take $p_a=1$ and $D=\C q(1)$, or take the rank-one projections of a fixed lifted
constant frame. Only the perturbed defects are required to
belong to the common stage.

We also use the elementary stability of finite-dimensional relations.
For a fixed finite-dimensional unital algebra $D$, a ucp map that is
sufficiently multiplicative on its matrix units is arbitrarily close,
on the unit ball of $D$, to a unital homomorphism. One proof first
corrects the diagonal almost-projections to orthogonal projections
summing to $1$. This step works for any fixed finite list of
selfadjoints whose projection, orthogonality and sum-to-one
errors tend to zero. Cut successively at $1/2$ in the complement
of the projections already chosen and take the last projection
to be the remainder. At each step orthogonality makes compression
change the next entry by $o(1)$, and the sum condition handles
the last entry. One then polarizes the images of the first-column
matrix units in their prescribed rectangular corners. The remaining
matrix units are their products. All estimates involve finitely many
fixed-size matrices and tend to zero with the multiplicativity error.
If the corrected projection class belongs to $\V(J)$, the projection
itself belongs to $J$, since an equivalence to an ideal projection
is supported in the ideal.

\begin{proposition}\label{af-middle-rr0}
Every middle algebra in $\mathscr C$ has real rank zero. For every
ideal $L$ of a real-rank-zero algebra $Q$, the map
$\Kone(L)\to \Kone(Q)$ is injective. In particular, for every projection
$p\in\M_n(Q)$, corner inclusion gives an injection
\[
 \Kone(p\M_n(Q)p)\longrightarrow \Kone(Q).
\]
If $Q$ is \AT{}, all these corners also have stable rank one.
\end{proposition}
\begin{proof}
For the first assertion we give a direct proof of the AF ideal
case of the extension criterion of \cite{LR}. For a selfadjoint $a$ in
the middle algebra, approximate $q(a)$ by a finite-spectrum
selfadjoint $b$. Lifting the small selfadjoint difference with
arbitrarily small excess in norm moves $a$ into
$q^{-1}(C^*(1,b))$, which is AF by Lemma~\ref{af-constant-preimage}.
A second approximation gives finite spectrum upstairs.

Real rank zero passes to ideals, quotients, matrices and hereditary
subalgebras. In particular projections over $Q/L$ lift over $Q$.
Indeed, in the given matrix size approximate a selfadjoint lift by
a finite-spectrum selfadjoint within $1/8$ and cut at $1/2$.
Its image is within
$1/4$ of the given projection, since the spectrum downstairs lies
within $1/8$ of $\{0,1\}$. The resulting connected unitary
conjugacy lifts as a product of exponentials, using unitizations
if needed. The exponential map $\Kzero(Q/L)\to\Kone(L)$ therefore
vanishes, since quotient projections generate $\Kzero(Q/L)$
by real rank zero. Exactness gives the asserted injection.

For a projection $p\in\M_n(Q)$, let $L\triangleleft Q$ be the
ideal generated by its matrix entries. The corner $p\M_n(Q)p$
is full in $\M_n(L)$. Morita invariance identifies its $\Kone$ group
with $\Kone(L)$, compatibly with the inclusion into $\Kone(Q)$.
This proves the corner injection. \AT{} algebras have stable rank one,
and stable rank one passes to matrix algebras and hereditary corners.
\end{proof}

\begin{remark}[Middle-corner support is already recorded]\label{middle-corner-support}
There is no additional independent $\Kone$ support datum for the
middle corners. For a projection $p\in\M_n(A)$, put $\bar p=q^{(n)}(p)$ and
$x=[\bar p]\in\V(Q)$. The quotient map followed by the corner
inclusion identifies
\[
 \Kone(p\M_n(A)p)\ \cong\ H_Q(x)\cap\ker\partial_A
 \quad\text{inside }\Kone(Q).
\]
Indeed $\Kone(p\M_n(I)p)=0$ since the ideal corner is AF.
Exactness therefore embeds the middle corner group into the quotient
corner group, with image the kernel of the corner index.
Proposition~\ref{af-middle-rr0} identifies the quotient corner group
with $H_Q(x)$. Naturality takes the corner index to $\partial_A$
under the injection $\Kzero(p\M_n(I)p)\to\Kzero(I)$.
This proves the assertion.
\end{remark}

\section{Approximate existence in the full target algebra}
\label{sec:global-intertwining}

We now assemble the lifts of Section~2 into a single map when
the source quotient is a finite sum of matrix circles. We can
prescribe the ideal map in the limit, even when it is degenerate,
and the quotient map at every coordinate up to one fixed inner
conjugacy. The following pullback description also clarifies when
one can prescribe the endpoint maps themselves.

\begin{lemma}[The multiplier--quotient pullback]
\label{gi-nonessential-pullback}
Let $0\to I\to E\overset{\pi}{\to}Q\to0$ be an extension,
$\lambda_E:E\to M(I)$ the multiplication representation and
$\tau_E:Q\to M(I)/I$ the Busby map. Then
\[
 E\cong\{(m,q)\in M(I)\oplus Q:m+I=\tau_E(q)\},
 \qquad a\longmapsto(\lambda_E(a),\pi(a)).
\]
The ideal need not be essential.
\end{lemma}
\begin{proof}
The kernel lies in $I$ and annihilates $I$, hence is zero. For a
compatible pair $(m,q)$ choose a lift $a$ of $q$. Then
$m-\lambda_E(a)=x\in I$, and $a+x$ has the required pair.
\end{proof}

Write $B_\infty=\prod_k B/\bigoplus_k B$ and denote constant
sequences by $\Delta$. We use the same notation for their classes.

\begin{theorem}[Existence with an arbitrary target quotient]
\label{thm:existence-full-target}
Let
\[
 0\longrightarrow I\longrightarrow E
   \overset{\pi}{\longrightarrow}\mathcal Q\longrightarrow0,
 \qquad
 0\longrightarrow J\longrightarrow B
   \overset{\rho}{\longrightarrow}R\longrightarrow0
\]
be separable unital extensions, with $I,J$ AF and
$\mathcal Q=\bigoplus_{i=1}^r\M_{n_i}(C(\T))$.
No \AT{} or real-rank assumption is imposed on $R$.
Let $\alpha:I\to J$ be a possibly degenerate homomorphism,
$\beta:\mathcal Q\to R$ a unital homomorphism and
$\Theta:\V(E)\to\V(B)$ a unit-preserving monoid map satisfying
\[
 \Theta\V(\iota_I)=\V(\iota_J)\V(\alpha),\qquad
 \V(\rho)\Theta=\V(\beta)\V(\pi),\qquad
 \alpha_*\partial_E=\partial_B\beta_* .
\]
There are $u\in\U(R)$, a unital homomorphism $\Phi:E\to B_\infty$
and ucp maps $\varphi_k:E\to B$ lifting $\Phi$ such that
\[
 \Phi(x)=\Delta\alpha(x)\quad(x\in I),\qquad
 \rho\varphi_k=\Ad(u)\beta\pi\quad\text{for every }k.
\]
In particular $\varphi_k(I)\subseteq J$, $\varphi_k(x)\to\alpha(x)$
for $x\in I$, and the maps are asymptotically multiplicative.
For each projection $p\in\M_l(E)$, eventually
\[
 (\varphi_k)_\#(p)=1_{(1/2,\infty)}(\varphi_k^{(l)}(p))
 \quad\text{is defined and}\quad
 [(\varphi_k)_\#(p)]=\Theta([p]).
\]

One can take $u=1$ if and only if some unital finite-dimensional
$D_0\subset E$ mapping onto the constant matrices admits a unital
homomorphism $\Gamma_0:D_0\to B$ inducing $\Theta$ on its projection
classes and satisfying $\rho\Gamma_0=\beta\pi|_{D_0}$.
\end{theorem}

\begin{proof}
If $E=0$, unit preservation forces $B=0$ and the result is immediate.
Assume $E\ne0$.

\emph{The constant matrices.}
Put $\mathcal F=\bigoplus_i\M_{n_i}\subset\mathcal Q$ and
$C=\pi^{-1}(\mathcal F)$. By Lemma~\ref{af-constant-preimage},
choose a unital finite-dimensional $D_0$ mapping onto $\mathcal F$
and an increasing unital finite-dimensional
exhaustion $(D_m)$ of $C$ starting at $D_0$. Write
$I_m=D_m\cap I$ and $e_m=1_{I_m}$, with $e_m=0$ if $I_m=0$.
Since $\pi(D_0)=\mathcal F$, we have $D_m=D_0+I_m$ and $(e_m)$ is an approximate unit for $I$
commuting with $D_0$. The summands of $D_0$ mapping onto
$\mathcal F$ have matrix units $f_{ab}^{(i)}$ lifting
$e_{ab}^{(i)}$. Their total support has complement in $D_0\cap I$.

Lemma~\ref{af-finite-frames} realizes $\Theta$ on $D_0$ by a unital
$\Gamma_0:D_0\to B$. In $R$, the maps $\rho\Gamma_0$ and
$\beta\pi|_{D_0}$ have equal projection data. The same lemma gives
$u\in\U(R)$ with $\rho\Gamma_0=\beta'\pi|_{D_0}$, where
$\beta'=\Ad(u)\beta$. If a compatible pair $D_0,\Gamma_0$ is given,
use it from the outset and take $u=1$.

For every $m$ realize $\Theta$ on $D_m$ by a unital
$\gamma_m:D_m\to B$. Conjugate first in $B$ to agree with $\Gamma_0$
on $D_0$. Since the quotient classes of the minimal projections of
$I_m$ vanish, $\gamma_m(I_m)\subseteq J$. The maps
$\gamma_m|_{I_m}$ and $\alpha|_{I_m}$ have equal projection data in
$J$ by injectivity of $\V(J)\to\V(B)$. A second conjugation, by a
unitary in $1+J$, therefore gives
\[
 \gamma_m|_{I_m}=\alpha|_{I_m},\qquad
 \rho\gamma_m=\beta'\pi|_{D_m}.
\]
The second equality uses $D_m=D_0+I_m$. Only the quotient of
the first frame is kept fixed.

\emph{The circle generators.}
By Lemmas~\ref{af-partial-unitary-lift} and~\ref{af-prepare-defects}
choose partial-isometry lifts $v_i$ of $ze_{11}^{(i)}$ in their
$f_{11}^{(i)}$ corners with both defects in a common $I_{k_0}$, where $k_0\ge1$.
Fix $i$ and abbreviate
\[
 f=f_{11}^{(i)},\quad v=v_i,\quad r=f-v^*v,\quad s=f-vv^*,
 \quad a=\beta'(ze_{11}^{(i)}).
\]
For $k\ge k_0$ put $h_k=f e_k-r$. This is a projection and
$v h_k=v e_k$ has initial projection $h_k$ and final projection
under $f-s$. Choose $m=m(k)\ge k$ and a partial isometry
\[
 c_k\in(f-s)I_m h_k,\qquad c_k^*c_k=h_k,\qquad
 \|c_k-v e_k\|<1/k .
\]
Indeed, approximate $v e_k$ in this rectangular space by density,
then take the polar part using the inverse in the $h_k$ corner.
Take $c_k=0$ if $h_k=0$. We may choose $m(k)$ increasing and
common to all $i$.

Set $P=\gamma_m(f)$. Under $P$ consider the two projections
\[
 r'=\alpha(r+h_k),\qquad s'=\alpha(s+c_kc_k^*).
\]
Both sums are orthogonal in $I_m$. Since $c_k^*c_k=h_k$,
the boundary hypothesis gives
\[
 [r']-[s']=[\alpha(r)]-[\alpha(s)]
          =\partial_B[a+1-\rho(P)].
\]
By Lemma~\ref{af-literal-defects} choose $W\in PBP$ with symbol
$a$, initial projection $P-r'$ and final projection $P-s'$.
Adding back the finite piece gives $V_{i,k}=W+\alpha(c_k)$.
Orthogonality on both sides gives
\[
 V_{i,k}^*V_{i,k}=P-\alpha(r),\quad
 V_{i,k}V_{i,k}^*=P-\alpha(s),\quad
 V_{i,k}\alpha(e_k)=\alpha(c_k).
\]
For the last equality use $P\alpha(e_k)=\alpha(f e_k)=r'$.
Also $\rho(V_{i,k})=a$.

\emph{The graph.}
Index the sequences by $k\ge k_0$. In $B_\infty$ put $F_{ab}^{(i)}=[(\gamma_{m(k)}(f_{ab}^{(i)}))_k]$,
$V_i=[(V_{i,k})_k]$ and $\delta=\Delta\alpha$. For $x\in I$,
\begin{equation}\label{gi-image-frame-action}
 F_{ab}^{(i)}\delta(x)=\delta(f_{ab}^{(i)}x),\qquad
 V_i\delta(x)=\delta(v_i x).
\end{equation}
The first identity is eventually exact for $x\in I_l$ at each
fixed $l$, hence holds by density. The second follows from
$e_k x\to x$ and $\|c_k-v_i e_k\|\to0$. The support identities give
\[
 V_i^*\delta(x)=V_i^*V_iV_i^*\delta(x)
 =V_i^*\delta(v_i v_i^*x)=V_i^*V_i\delta(v_i^*x)
 =\delta(v_i^*x).
\]
Taking adjoints gives the right actions.

Let $G\subset E\oplus B_\infty$ be generated by
\[
 L=\{(x,\delta(x)):x\in I\},\qquad
 (f_{ab}^{(i)},F_{ab}^{(i)}),\qquad (v_i,V_i).
\]
The action identities make $L$ a closed ideal of $G$. The complement
of the total frame is the pair in $L$ given by the residual
projection, so $G$ contains $(1,1)$. Modulo $L$ the pairs satisfy
the unital matrix-circle relations. Thus $\mathcal Q\to G/L$ is
surjective, and the first coordinate modulo $I$ is its left inverse.
The first coordinate $G\to E$ is an isomorphism on the ideals and
on the quotients, hence an isomorphism. Composing its inverse with
the second coordinate gives $\Phi$. This also covers $\alpha=0$.
For the empty sum $\mathcal Q=0$ the frame is empty and $G=L$.

\emph{Lifting with fixed quotient.}
Consider the unital algebra
\[
 A_\rho=\{(b_k)\in\textstyle\prod_k B:\rho(b_k)
                  \text{ is independent of }k\}.
\]
Its image in $B_\infty$ is $A_\rho/c_0(J)$, since a norm-null
sequence with constant quotient has zero quotient. The displayed
generators of $\Phi(E)$ have representatives in $A_\rho$, and
the common quotient on $\Phi(E)$ is $\beta'\pi$ on the source
generators, hence on $E$. The algebra $E$ is separable and nuclear,
as both $I$ and $\mathcal Q$ are separable and nuclear. Choi--Effros lifting \cite{CE} gives
a completely positive contraction $\psi:E\to A_\rho$ lifting $\Phi$.
Adding $x\mapsto\omega(x)(1-\psi(1))$ for a state $\omega$ of $E$
makes the lift unital without changing its class. Its coordinates
$\varphi_k$ have the asserted exact quotient. Multiplicativity
errors and differences from $\alpha$ on fixed ideal elements
tend to zero since their classes vanish.

\emph{Projection classes.}
On each fixed $D_l$ the map $\Phi$ is represented on a tail by
$\gamma_{m(k)}|_{D_l}$, since $D_l=D_0+I_l$. Thus $\varphi_k$ is
within $o(1)$ of that homomorphism on the unit ball of $D_l$
and in each fixed matrix size. Spectral correction therefore gives
the required classes on these stages.

Every projection $p\in\M_t(E)$ is unitarily conjugate to one in
some $\M_t(D_l)$. Indeed, triviality of bundles over $\T$ gives
a unitary $w$ carrying $\pi^{(t)}(p)$ to a constant projection $d$.
In each circle summand adjust the winding of $w$ by left
multiplication by a unitary commuting with $d$, using a nonzero
range or complementary block. The adjusted unitary has zero
$\Kone$ class and lifts by Lemma~\ref{af-partial-unitary-lift}.
This puts $p$ in $\M_t(C)$, where we can find a finite-stage projection at distance
strictly less than one, hence unitarily conjugate to it. Finally, $\varphi_k^{(t)}$
takes a fixed conjugating unitary to an asymptotic unitary. Its
polar unitary conjugates the two corrected projections up to $o(1)$,
so their classes agree eventually.

\emph{The choice of $u$.}
For necessity when $u=1$, apply finite-dimensional stability on
$D_0$ to obtain unital homomorphisms $\sigma_k$ close to
$\varphi_k|_{D_0}$. They eventually realize $\Theta$ on the
finitely many minimal-projection classes. The maps
$\lambda_k=\rho\sigma_k$ and $\mu=\beta\pi|_{D_0}$ are close.
For matrix units $d_{ab}^{(j)}$ of all summands of $D_0$, the
intertwiner $\sum_{j,a}\mu(d_{a1}^{(j)})\lambda_k(d_{1a}^{(j)})$
tends to $1$. Its polar unitary conjugates $\lambda_k$ to $\mu$
and lifts to $B$ by a selfadjoint logarithm. Conjugating
$\sigma_k$ by this lift gives the required $\Gamma_0$.
\end{proof}

\begin{remark}
The graph argument requires no extension $M(I)\to M(J)$ of $\alpha$.
Although the quotient is fixed at every coordinate, the maps
$\varphi_k$ need only be asymptotically multiplicative. Even for
an ideal isomorphism, the construction gives no Busby identity
$\dot\alpha\tau_E=\tau_B\beta'$ for an actual homomorphism to $B$.
\end{remark}

\begin{corollary}[Registered quotient classes in existence]
\label{gi-registered-existence}
In Theorem~\ref{thm:existence-full-target}, let $v\in pEp$ be a
partial isometry with $r=p-v^*v$ and $s=p-vv^*$ in $I$.
For the corrections $P_k,T_k$ below, eventually
\[
 [\rho(T_k)+1-\rho(P_k)]
 =\beta_*[\pi(v)+1-\pi(p)]\quad\text{in }\Kone(R).
\]
This holds simultaneously for any finite family, in each fixed
matrix size and after projection to any labelled summand of $R$.
\end{corollary}
\begin{proof}
Write $\beta'=\Ad(u)\beta$. Take $P_k=(\varphi_k)_\#(p)$ and $b_k=P_k\varphi_k(v)P_k$.
Then $b_k-\varphi_k(v)\to0$ and the spectra of $b_k^*b_k$
lie in shrinking neighbourhoods of $\{0,1\}$. For a continuous function $g$ zero near
zero and equal to $t^{-1/2}$ near one,
$T_k=b_k g(b_k^*b_k)$ is eventually a partial isometry within
$o(1)$ of $\varphi_k(v)$. Functional calculus gives
$\rho(P_k)=\beta'\pi(p)$ and $\rho(T_k)=\beta'\pi(v)$ exactly.

Alternatively, if $p,r,s$ belong to a fixed unital finite-dimensional
$D\subset E$, take a unital homomorphism $\sigma_k$ within $o(1)$
of $\varphi_k|_D$ by stability. Then $\sigma_k(D\cap I)\subseteq J$
eventually, since the quotient images of a fixed system of minimal
diagonal projections of $D\cap I$ tend to zero. Put
\[
 P_k=\sigma_k(p),\qquad E_k=\sigma_k(p-r),\qquad
 F_k=\sigma_k(p-s),\qquad X_k=F_k\varphi_k(v)E_k .
\]
Now $X_k-\varphi_k(v)$, $X_k^*X_k-E_k$ and $X_kX_k^*-F_k$
tend to zero. The rectangular polar part $T_k$ has supports
$E_k,F_k$ and is within $o(1)$ of $\varphi_k(v)$. If either
support is zero both are zero for large $k$, and we take $T_k=0$.
The quotient unitary is therefore within $o(1)$ of
$\beta'(\pi(v)+1-\pi(p))$. The claim follows since close unitaries
are homotopic and $(\beta')_*=\beta_*$. The same argument applies
in matrices, and one tail suffices for finitely many tests.
\end{proof}

\section{Comparison in sequence algebras}\label{sec-local-buffers}

For uniqueness we must compare two choices of the lifts in
Section~\ref{sec:global-intertwining} while keeping their common
ideal image fixed. We begin with one circle coordinate and
adjoin the nontrivial $N$th roots of unity. Modulo the common ideal image
both lifts are unitaries. We arrange that the comparison unitary
differs from the identity in an ideal orthogonal to that image.
On this ideal the quotient map is isometric, so the comparison
lifts with the same error and fixes the ideal image exactly.

\subsection{From a diagonal to a cycle}
For $x$ in a unital algebra and $N\ge2$ put
\begin{align}
 D_N(x)&=\diag(x,\zeta,\ldots,\zeta^{N-1}),
       &\zeta&=\exp(2\pi i/N),\label{local-D}\\
 C_N(x)&=\sum_{j=0}^{N-2} e_{j+1,j}\otimes1
                +e_{0,N-1}\otimes x .\label{local-C}
\end{align}
Matrix indices start at $0$. Scalars use the relative unit in a
corner. Write $d=2\pi/N$. Let $\theta:[0,2\pi]\to[0,2\pi]$ be
linear between the successive points
\[
 (0,0),\qquad (d,\pi),\qquad (2\pi-d,\pi),\qquad (2\pi,2\pi),
\]
omitting the repeated point if $N=2$. Then
$\chi(e^{it})=e^{i\theta(t)}$ is homotopic to the identity by
linear interpolation of the arguments.

\begin{lemma}[Circle-to-cycle conversion]\label{local-converter}
There is $R_N\in\U(\M_N(C(\T)))$ with
\begin{equation}\label{local-converter-bound}
 \sup_{z\in\T}\|R_N(z)D_N(z)R_N(z)^*-C_N(\chi(z))\|<\pi/N .
\end{equation}
In particular, for every unitary $u$ in a unital algebra,
\begin{equation}\label{local-converter-functional}
 \|R_N(u)D_N(u)R_N(u)^*-C_N(\chi(u))\|<\pi/N .
\end{equation}
\end{lemma}
\begin{proof}
Put $\lambda_j(t)=\exp(i(\theta(t)+2\pi j)/N)$,
$\Lambda(t)=\diag(\lambda_j(t))$ and
$F(t)_{rj}=N^{-1/2}\lambda_j(t)^{-r}$. The columns form an
orthonormal eigenbasis, since $\lambda_j(t)^N=\chi(e^{it})$
and $\lambda_j(t)/\lambda_k(t)$ is a nontrivial $N$th root of
unity for $j\ne k$. Thus
\begin{equation}\label{local-fourier}
 C_N(\chi(e^{it}))=F(t)\Lambda(t)F(t)^*.
\end{equation}
For the cyclic shift $Se_j=e_{j+1}$, with indices modulo $N$,
\begin{equation}\label{local-monodromy}
 F(2\pi)=F(0)S .
\end{equation}

On $kd\le t\le(k+1)d$ let $P_k$ move the first entry to position
$k$, shifting the intervening entries one place to the left.
Thus $P_0=1$, $P_{N-1}=S^*$, and the arguments of the entries of
$P_kD_N(e^{it})P_k^*$ are
\[
 d,\ldots,kd,\ t,\ (k+1)d,\ldots,(N-1)d.
\]
Compare with $jd+\theta(t)/N$ in position $j$. On the first
and last intervals the absolute differences are respectively
$t/2$ and $(2\pi-t)/2$. On every interior interval the comparison
points are the midpoints $jd+d/2$, so all differences are at most
$d/2$. Thus the norm error is at most $a=2\sin(\pi/(2N))<\pi/N$.

Put $b=(\pi/N-a)/2$. On $[kd-b,kd+b]$ for $1\le k<N$
join $P_{k-1}$ to $P_k$ by $\exp(i\pi s E_k)P_{k-1}$, with
$s$ increasing linearly from $0$ to $1$ and $E_k$ the projection
onto $\C(e_{k-1}-e_k)$. The endpoint exponential exchanges those
two coordinates. These intervals are disjoint. On each, only
$e^{it}$ and $\zeta^k$ mix. The change from either permuted
diagonal is bounded by $|e^{it}-\zeta^k|\le b$, since after
subtracting $\zeta^k1$ the change is $e^{it}-\zeta^k$ times
a difference of two projections, of norm at most one. Comparing with the appropriate endpoint
permutation at the same $t$ gives error at most $a+b<\pi/N$.
The resulting path $P(t)$ from $1$ to $S^*$ makes
$R_N(e^{it})=F(t)P(t)$ periodic by \eqref{local-monodromy}.
Now use \eqref{local-fourier} and continuous functional calculus.
\end{proof}

\subsection{Logarithms fixing the ideal image}
The two cycles to be compared differ only in their final
entries, say $y_0$ and $y_1$. We shall distribute a logarithm
of $y_1y_0^*$ around the cycle. The logarithm must annihilate
the common ideal image.

Let $B_\ell$ be unital, $J_\ell\triangleleft B_\ell$ AF, and
$\pi_\ell:B_\ell\to Q_\ell=B_\ell/J_\ell$ the quotient maps. Put
\[
 \mathcal B=\prod B_\ell\big/\bigoplus B_\ell,\qquad
 \mathcal J=\prod J_\ell\big/\bigoplus J_\ell,\qquad
 \mathcal Q=\prod Q_\ell\big/\bigoplus Q_\ell .
\]
Use bounded products and $c_0$-sums. The norm of $[(x_\ell)]$
is $\limsup_\ell\|x_\ell\|$. The coordinate quotient induces a
surjection $\Pi:\mathcal B\to\mathcal Q$ with kernel $\mathcal J$,
by lifting with arbitrarily small excess in norm and using
$\dist(x_\ell,J_\ell)=\|\pi_\ell(x_\ell)\|$. The same descriptions
hold in fixed matrix sizes and in corners cut out by sequences of
projections. Zero corners use the zero unit.

Representatives of unitaries have both squared moduli within
$o(1)$ of the unit. Polarize on a tail and use units initially.
Starting in $1+J_\ell$ gives representatives there for unitaries
in $1+\mathcal J$. Projections lift by spectral cuts at $1/2$.

\begin{lemma}[A logarithm vanishing on a common subalgebra]
\label{local-log}
Let $b\in\U(\mathcal B)$. Assume either
\begin{enumerate}[label=\textup{(\roman*)},leftmargin=*]
\item $\Pi(b)=1$, or
\item each $B_\ell$ has real rank zero and $\Pi(b)$ is represented
by unitaries of zero $\Kone(Q_\ell)$-class on a tail.
\end{enumerate}
Then $b=e^{ik}$ for some $k=k^*\in\mathcal B$ of norm at most $\pi$.
For any $\Cstar$-subalgebra $L\subseteq\mathcal B$ with $(b-1)L=0$
we have $kL=Lk=0$. In \textup{(i)} we have $k\in\mathcal J$.
\end{lemma}

\begin{proof}
Choose unitary representatives $b_\ell$. In (i) take
$b_\ell\in1+J_\ell$. Approximate $b_\ell-1$ in a finite-dimensional
subalgebra of $J_\ell$, add the unit back and polarize. The
resulting unitary is the identity off the support of that subalgebra.
By taking spectral arguments in $[-\pi,\pi]$ on the support we get
$k_\ell=k_\ell^*\in J_\ell$ with $\|k_\ell\|\le\pi$ and
$\|e^{ik_\ell}-b_\ell\|<1/\ell$.

In (ii), $\pi_\ell(b_\ell)$ has zero class eventually, since close
unitaries are homotopic. Exactness and $\Kone(J_\ell)=0$ give
$[b_\ell]=0$ in $\Kone(B_\ell)$ on that tail. By
\cite[Lemma~2.2]{LinKone} the unitary belongs to the identity
component, so by \cite{LinExp} it can be approximated by unitaries
with finite spectrum. Taking spectral arguments again gives the
same bounds with $k_\ell\in B_\ell$.

Set $k_\ell=0$ on any discarded initial segment. Then
$k=[(k_\ell)]$ has the required norm and exponential. Finally
\[
 k=h(k)(b-1),\qquad
 h(t)=\frac{t}{e^{it}-1}\quad(0<|t|\le\pi),\qquad h(0)=-i .
\]
Continuity of $h$ gives the identity, hence $kL=0$ and $Lk=0$ by adjoints.
\end{proof}

\subsection{Comparison of two partial isometries}
We say $g$ fixes $D$ by multiplication if $gx=xg=x$ for $x\in D$.

\begin{proposition}\label{local-marked-operator}
Let $E$ be unital with ideal $I$. Let $v\in E$ be a partial
isometry with $1-v^*v,1-vv^*\in I$. Suppose two unital
homomorphisms $\psi_0,\psi_1:E\to\mathcal B$ agree on $I$,
with common image $L=\psi_0(I)\subseteq\mathcal J$.
Put $T_i=\psi_i(v)$. Suppose either
\begin{enumerate}[label=\textup{(\roman*)},leftmargin=*]
\item $\Pi(T_0)=\Pi(T_1)$, or
\item each $B_\ell$ has real rank zero and $\Pi(T_i)$ are
represented by unitaries $u_{i,\ell}\in Q_\ell$ satisfying
$[u_{0,\ell}]=[u_{1,\ell}]$ in $\Kone(Q_\ell)$ on a tail.
\end{enumerate}
For every $N\ge2$ there is $g\in\U(\M_N(\mathcal B))$ fixing
$\M_N(L)$ by multiplication, with $g-1\in\M_N(\mathcal J)$
in case \textup{(i)}, such that
\begin{equation}\label{local-comparison}
 \|gD_N(T_1)g^*-D_N(T_0)\|<3\pi/N .
\end{equation}
\end{proposition}

\begin{proof}
Consider the idealizer of $L$ and the annihilator of $L$,
\[
 A=\{a\in\mathcal B:aL\subseteq L,\ La\subseteq L\},\qquad
 K=\{a\in A:aL=La=0\}.
\]
Both $L$ and $K$ are ideals of $A$. If $x\in K\cap L$ then
$xx^*=0$, so $K\cap L=0$.
For $x\in I$ we have $T_i\psi_0(x)=\psi_0(vx)$ and
$\psi_0(x)T_i=\psi_0(xv)$. Thus $T_i\in A$ and $T_1-T_0\in K$.

Write $q:A\to A/L$. Its restriction to $K$ is isometric onto
the ideal $q(K)$. In particular a unitary $Y\in1+q(K)$ lifts
uniquely to a unitary in $1+K$. Indeed, lift $Y-1$ in $K$ and
add $1$. Both unitarity defects lie in $K\cap L=0$.
The same argument applies in matrices. If $T_1=T_0$ we may
simply take $g=1$. This includes $L=A$.

The elements $t_i=q(T_i)$ are unitaries since both defects lie
in $L$. Put $y_i=\chi(t_i)$ with $\chi$ as in
Lemma~\ref{local-converter}. As $t_1-t_0\in q(K)$, the unitary
$y_1y_0^*$ is in $1+q(K)$. Lift it as above to $b\in1+K$.
Since $L\subseteq\ker\Pi$, the restriction of $\Pi$ to $A$
factors through $q$, giving
\[
 \Pi(b)=\chi(\Pi(T_1))\chi(\Pi(T_0))^* .
\]
In (i) this is $1$. In (ii) its representatives
$\chi(u_{1,\ell})\chi(u_{0,\ell})^*$ have zero class on a tail,
since $\chi$ is homotopic to the identity. By Lemma~\ref{local-log}
there is $k=k^*\in K$ of norm at most $\pi$ with $e^{ik}=b$.
In case (i) also $k\in\mathcal J$.

Put $c=q(k)$, so $e^{ic}y_0=y_1$, and set
\[
 H=\diag(H_0,\ldots,H_{N-1}),\qquad
 H_j=\exp\bigl(-i(N-1-j)c/N\bigr).
\]
Every forward weight $H_{j+1}H_j^*$ equals $e^{ic/N}$.
The closing weight is $H_0y_1H_{N-1}^*=e^{ic/N}y_0$. Hence
\[
 HC_N(y_1)H^*=(1_N\otimes e^{ic/N})C_N(y_0).
\]
The error relative to $C_N(y_0)$ is at most $\|c\|/N\le\pi/N$.
With $W_i=R_N(t_i)$ and
$G=W_0^*HW_1$, two applications of \eqref{local-converter-functional}
give $\|GD_N(t_1)G^*-D_N(t_0)\|<3\pi/N$.

Modulo $q(K)$ we have $W_0=W_1$ and $H=1$. Thus $G$ lifts
to a unitary $g\in1+\M_N(K)$, which fixes $\M_N(L)$ by
multiplication. Since $T_1-T_0\in K$, the difference in
\eqref{local-comparison} lies in $\M_N(K)$. Its norm is therefore
exactly the norm computed after applying $q$. In case (i), the
map induced by $\Pi$ sends $W_0,W_1$ to the same unitary and
$H$ to $1$. Thus $\Pi^{(N)}(g)=1$, as required.
\end{proof}

\subsection{A finite consequence}
We record a finite version of
Proposition~\ref{local-marked-operator}. In
Section~\ref{sec-eventual} we shall use the proposition itself
to compare several circle coordinates simultaneously.

For a ucp map, $\delta$-multiplicativity on $\mathcal H$ means
$\|\psi(xy)-\psi(x)\psi(y)\|<\delta$ for $x,y\in\mathcal H$.

\begin{corollary}[Finite comparison]\label{local-ucp}
Let $E$ be separable and unital, $I\triangleleft E$ AF, and
$v\in E$ a partial isometry with $1-v^*v,1-vv^*\in F_0$,
where $F_0\subset I$ is finite-dimensional with unit $h$.
For $N\ge2$ there are a finite-dimensional $F\supseteq F_0$
in $I$, a finite $\mathcal H\subset E$ and $\delta>0$ with
the following properties.

Let $B$ be unital, $J\triangleleft B$ AF and $\pi_B:B\to B/J$
the quotient map. Let $\psi_i:E\to B$ be ucp,
$\delta$-multiplicative on $\mathcal H$. Suppose a single,
possibly nonunital, homomorphism $\alpha:F\to J$ satisfies
\begin{equation}\label{local-ucp-AF}
 \|\psi_i|_F-\alpha\|<\delta\qquad(i=0,1)
\end{equation}
in operator norm.
\begin{enumerate}
\item If $\|\pi_B\psi_0(v)-\pi_B\psi_1(v)\|<\delta$, there is
$g\in\U(\M_N(B))$ with $g-1\in\M_N(J)$,
$g(1_N\otimes\alpha(h))=1_N\otimes\alpha(h)$ and
\begin{equation}\label{local-ucp-bound}
 \|gD_N(\psi_1(v))g^*-D_N(\psi_0(v))\|<3\pi/N .
\end{equation}
\item Suppose $B$ has real rank zero.
The quotient images $\pi_B\psi_i(v)$ are invertible for the
chosen tests. If their polar unitaries have the same class in
$\Kone(B/J)$, there is $g\in\U(\M_N(B))$ fixing
$1_N\otimes\alpha(h)$ by multiplication and satisfying
\eqref{local-ucp-bound}.
\end{enumerate}
No assumption $\psi_i(I)\subseteq J$ is required.
\end{corollary}
\begin{proof}
Take an increasing finite-dimensional exhaustion $F_\ell$ of $I$
starting at $F_0$, increasing finite sets with dense union in $E$
containing $v,v^*$, and tolerances $\delta_\ell\downarrow0$
below $1/2$. The two squared moduli of $\pi_B\psi_i(v)$ differ
from the unit by at most $2\delta_\ell$, by multiplicativity
and \eqref{local-ucp-AF} on the defects. This gives invertibility
and a polar correction of size $o(1)$.

If no stage works, pass to a sequence of counterexamples to one
fixed assertion. The maps give unital homomorphisms into
$\mathcal B$ by density and contractivity. By \eqref{local-ucp-AF}
they agree on $I$ and have common image $L\subseteq\mathcal J$
there. Apply
Proposition~\ref{local-marked-operator}, using the polar
representatives in the second case. Represent its unitary by
unitaries $g_\ell$, with $g_\ell-1\in\M_N(J_\ell)$ in the first
case. For $f_\ell=1_N\otimes\alpha_\ell(h)$ we have
$\|(g_\ell-1)f_\ell\|\to0$ since $[(f_\ell)]\in\M_N(L)$.

Replace $g_\ell$ on a tail by the polar unitary of
$f_\ell+(1-f_\ell)g_\ell(1-f_\ell)$. This element differs from
$g_\ell$ by at most $2\|(g_\ell-1)f_\ell\|$, since
$\|f_\ell(g_\ell-1)\|=\|(g_\ell-1)f_\ell\|$.
The polar unitary thus changes $g_\ell$ by $o(1)$, fixes
$f_\ell$ exactly and retains the symbol because $f_\ell$ is in
the ideal. The limsup of the errors is strictly below $3\pi/N$
by \eqref{local-comparison}. This contradicts the choice of
counterexamples.
\end{proof}

\section{A quotient model with evaluation reserves}
\label{sec:quotient-models}

The comparison in Proposition~\ref{local-marked-operator} takes
place in a matrix amplification. To carry it out inside the target
algebra, we build the required diagonal blocks into the connecting
maps of the source quotient. After telescoping we replace the maps
so that each variable copy has a prescribed set of companion
evaluations, even in composites. The evaluations ensure real rank
zero of the new limit and supply the corners used in
Section~\ref{sec-eventual}. We preserve the scaled graded ordered
$\mathrm K$-theory diagram and identify the two limits by
Proposition~\ref{elliott-quotient-realization}.

Let $R=\bigoplus_j\M_{r_j}(C(\T))$ be a circle algebra.
For $a=a^*\in R$ let $\lambda_{j,h}(x)$ be the $h$th eigenvalue
of $a_j(x)$ in increasing order, with multiplicities. Put
\[
 \operatorname{EV}_R(a)=\max_{j,h}\sup_{x,y\in\T}
             |\lambda_{j,h}(x)-\lambda_{j,h}(y)|.
\]
For a nonempty finite $\mathcal F\subset R$ put
\begin{align*}
 \omega_R(\mathcal F)
 &=\max_j\sup_{x,y\in\T}\inf_{u\in\U(\M_{r_j})}
             \max_{a\in\mathcal F}\|u a_j(x)u^*-a_j(y)\|,\\
 \Omega_{\mathcal F}(\delta)
 &=\max_{a\in\mathcal F,j}\ \sup_{|x-y|\le\delta}
             \|a_j(x)-a_j(y)\| \qquad (x,y\in\T).
\end{align*}
For empty families or empty direct sums take variation and modulus
to be zero. For selfadjoint $a$, the min--max principle and matching ordered
eigenbases give $\operatorname{EV}_R(a)=\omega_R(\{a\})$.

We use small eigenvalue variation as in \cite{BBEK,BE}.
If a unital system $Q=\varinjlim(S_t,\alpha_t)$ of circle
algebras has real-rank-zero limit, then
\begin{equation}\label{eq:qmod-small-eigenvalue-variation}
 \operatorname{EV}_{S_t}(\alpha_{s,t}(a))\longrightarrow0
 \qquad(t\to\infty,\ a=a^*\in S_s).
\end{equation}
See \cite[Corollary~1.3]{BE}. To see this directly, approximate
the limit image of $a$ within $\varepsilon$ by a finite-spectrum
selfadjoint. Approximate its spectral projections at a common stage
by selfadjoints. Pass farther until the errors in the projection,
orthogonality and sum relations are small in stage norm, and correct
to a partition by projections as in Section~2. With sufficiently
accurate approximations the resulting finite-spectrum element has
limit image within $2\varepsilon$ of that of $a$. At all sufficiently
late stages the distance is then less than $3\varepsilon$ by the
inductive-limit norm formula. Its ordered eigenvalues are constant
on each circle, so the min--max principle gives variation at most
$6\varepsilon$ for the image of $a$. This allows noninjective maps.

\begin{lemma}[A fibre matching estimate]\label{lem:qmod-fibre-matching}
With $D_N$ as in Section~\ref{sec-local-buffers}, for $N\ge2$ and $a,b\in\T$ there is a permutation unitary $u$ with
\[
 \|uD_N(a)u^*-D_N(b)\|\le 2\sin(\pi/N).
\]
In particular, writing $\zeta=e^{2\pi i/N}$, the map
\[
 f\longmapsto\diag(f(z^k),f(\zeta),\ldots,f(\zeta^{N-1}))
 \qquad(f\in\M_d(C(\T)))
\]
has weak variation at most $\Omega_{\mathcal F}(2\sin(\pi/N))$
on every finite family $\mathcal F$, uniformly in $k\in\Z$.
One may adjoin any fixed evaluations. The implementing unitaries
commute with the constant diagonal copy of $\M_d$.
\end{lemma}

\begin{proof}
Sort the arguments of each multiset in $[0,2\pi)$, starting at
index $0$. After inserting one argument into the list
$2\pi/N,\ldots,2\pi(N-1)/N$, the entry of index $j$ belongs to
$[2\pi j/N,2\pi(j+1)/N]$. Match equal indices, including repeated
points. The angular distance is at most $2\pi/N$, giving the
stated chordal bound. For fibres $x,y$ use $a=x^k,b=y^k$,
tensor the permutation with $1_d$ and fix the extra evaluations.
The same matching works for every member of $\mathcal F$.
\end{proof}

For a map between circle algebras let $m_{\ell j}$ and
$d_{\ell j}$ denote its $\Kzero$ and $\Kone$ entries with respect
to rank-one generators. The multiplicity $m_{\ell j}$ is the rank
of the image of a constant rank-one projection of summand $j$ in
each fibre of summand $\ell$. It counts copies of the source
matrix algebra there. In particular $m_{\ell j}=0$ implies
$d_{\ell j}=0$.

\begin{lemma}[Large multiplicity on nonzero $\Kone$ routes]
\label{lem:qmod-large-multiplicities}
\label{lem:qmod-nonzero-kone-rank}
Let $Q=\varinjlim(S_t,\alpha_t)$ be a unital circle-algebra system
with real-rank-zero limit. For every fixed $s$ and integer $H\ge2$,
all sufficiently late $\alpha_{s,t}$ satisfy
\[
 d_{\ell j}\ne0\quad\Longrightarrow\quad m_{\ell j}\ge H
 \qquad\text{for all } \ell,j.
\]
\end{lemma}

\begin{proof}
For summand $j$ let $e_j$ be a constant rank-one projection,
$x_j=1+(z-1)e_j$ and $a_j=(1-\operatorname{Re}x_j)/2$.
We claim that at any stage $t>s$,
\begin{equation}\label{eq:qmod-finite-phase-control}
 d_{\ell j}\ne0\quad\Longrightarrow\quad
 1\le m_{\ell j}\operatorname{EV}_{S_t}(\alpha_{s,t}(a_j)).
\end{equation}
Indeed $U=\alpha_{s,t}(x_j)_\ell$ has full circle spectrum if
$d_{\ell j}\ne0$, since a missing point would give a continuous
logarithm. Thus $(1-\operatorname{Re}U)/2$ has spectrum $[0,1]$.
It is positive and supported on the rank-$m_{\ell j}$ image of
$e_j$. Only its largest $m_{\ell j}$ ordered eigenvalues can be
nonzero. Their ranges cover $(0,1]$, and each is an interval of
length at most $\operatorname{EV}_{S_t}(\alpha_{s,t}(a_j))$.
This proves the claim. Apply \eqref{eq:qmod-small-eigenvalue-variation}
to the finitely many $a_j$ with tolerance $1/H$.
\end{proof}

\begin{lemma}[Eigenvalue variation and finite spectrum on a circle]
\label{lem:qmod-selfadjoint}
For every selfadjoint $a$ in a circle algebra $R$,
\[
 \inf\{\|a-b\|:b=b^*\in R,\ b\text{ has finite spectrum}\}
              =\tfrac12\operatorname{EV}_R(a).
\]
\end{lemma}

\begin{proof}
The ordered eigenvalues of $b$ are constant on each circle.
Hence $\operatorname{EV}_R(a)\le2\|a-b\|$ by min--max.

For the reverse inequality, approximate $a$ within $\eta>0$
by a selfadjoint $a'$ with simple spectrum at each point
\cite[p.~49]{BE}. Here is a direct justification. Approximate
each summand first by a polygonal Hermitian loop $c$. In size
$r\ge2$, a matrix with a repeated eigenvalue is specified by a
complex two-plane in an eigenspace, a real scalar on that plane
and a Hermitian matrix on its orthogonal complement. These data
have real dimension
\[
 4(r-2)+1+(r-2)^2=r^2-3 .
\]
In local orthonormal frames the parametrizations are smooth.
The constant perturbations causing a collision are obtained by
subtracting $c(t)$ from these matrices. On each segment this adds
at most one parameter, so the images have measure zero in real
dimension $r^2$. Thus an arbitrarily small constant perturbation
suffices. Size one needs no perturbation.

The ordered spectral projections of $a'$ are continuous. Keep
them and replace each eigenvalue function by the midpoint of
its range on its circle. This gives a finite-spectrum $b$ with
\[
 \|a-b\|\le\eta+\tfrac12\operatorname{EV}_R(a')
          \le\tfrac12\operatorname{EV}_R(a)+2\eta .
\]
Let $\eta$ tend to zero.
\end{proof}

\begin{proposition}[Replacement of an arbitrary RR0 \AT{} presentation]
\label{prop:qmod-replacement}
\label{qm-evaluation-model}
Let $Q$ be a separable unital real-rank-zero \AT{} algebra.
Given a unital circle-algebra presentation of $Q$, one can telescope
it to stages $R_n=\bigoplus_{j=1}^{s_n}\M_{r_{n,j}}(C(\T))$
and replace the connecting maps by unital maps
$\beta_n:R_n\to R_{n+1}$ with the following properties.
\begin{enumerate}
\item In each target summand the partial maps are assembled as
diagonal blocks up to a constant permutation of matrix positions.
Each nonzero block is a direct sum of evaluations or has the form
\begin{equation}\label{eq:qmod-canonical}
 f\longmapsto\diag\bigl(f(z^{d_{\ell j}}),
            f(\lambda_2),\ldots,f(\lambda_{m_{\ell j}})\bigr),
 \qquad d_{\ell j}\ne0 .
\end{equation}
Every composite therefore consists of evaluations and copies
$f(z^a)$ with $a\in\Z\setminus\{0\}$, called wrapping copies.
\item There are primes $P_n\ge\max(3,n)$ such that each
nonconstant partial map at step $n$ has $m_{\ell j}\ge P_n$
and contains evaluations at all nontrivial $P_n$th roots of unity.
Moreover $P_n>|a|$ for every wrapping exponent in every
$\beta_{s,n}$, $1\le s\le n$, including the identity exponent $1$.
\item The full finite-stage diagram of scaled graded ordered
$\mathrm K$-theory is unchanged. The new limit has real rank zero
and admits an isomorphism onto $Q$ implementing this identification.
\end{enumerate}
Such a unital circle-algebra presentation always exists. The
preservation in \textup{(3)} refers to the system after this
normalization and telescoping.
\end{proposition}

\begin{proof}
\emph{Normalization.}
In an initial \AT{} system the images of the stage units form an
approximate identity of $Q$. Since $Q$ is unital, some stage unit
maps to $1_Q$. Compress the later stages by its propagated images.
The corner maps are unital. The limit is unchanged since compression
does not change the limit images and the norms of propagated
corner elements are the same in the original stages. The corners
are sums of circle and matrix algebras by triviality of complex
vector bundles on $\T$.

Replace each matrix summand by a circle summand. Write $i_t$ for
the constant inclusion and $e_t$ for evaluation at $1$, using
the identity on unchanged summands. For the old maps $\alpha_t$
use $i_{t+1}\alpha_t e_t$ on the enlarged system. We have
$e_t i_t=\id$, and $i_t e_t$ becomes the identity after applying
the next map. Thus the induced limit maps are inverse. The extra
odd groups die after one step. For $Q=0$ one may use empty sums
throughout, with the prime choices below.

\emph{Choice of the telescope.}
After choosing $R_n$ and constructing $\beta_1,\ldots,\beta_{n-1}$,
choose a prime $P_n\ge\max(3,n)$ larger than the finitely many
absolute exponents in \textup{(2)}. Apply
Lemma~\ref{lem:qmod-large-multiplicities} in the normalized
\emph{original} system with source $R_n$ and $H=P_n$ to select
$R_{n+1}$. Write $M^{(n)}=(m_{\ell j})$ and
$D^{(n)}=(d_{\ell j})$ for the original multiplicity and winding
matrices between these two stages. For $d_{\ell j}\ne0$ put
$\zeta_n=e^{2\pi i/P_n}$ and use
\begin{equation}\label{eq:qmod-prime-step}
 f\longmapsto\diag\bigl(f(z^{d_{\ell j}}),
  f(\zeta_n),\ldots,f(\zeta_n^{P_n-1}),
  \underbrace{f(1),\ldots,f(1)}_{m_{\ell j}-P_n}\bigr).
\end{equation}
For $d_{\ell j}=0$ use $m_{\ell j}$ evaluations at $1$,
omitting a zero multiplicity. The equality
$r_{n+1,\ell}=\sum_j m_{\ell j}r_{n,j}$ makes $\beta_n$ unital.
Each copy contributes one to the multiplicity. The one power
copy supplies the entire winding, of either sign and any size.

\emph{Real rank of the replacement.}
We have established \textup{(1)} and \textup{(2)}. The packet
decomposition in Lemma~\ref{lem:qmod-reserves} below uses only
these two properties. Fix $s$ and a finite $\mathcal F\subset R_s$.
For $t>s$ group the copies in each summand of $R_t$ into the
disjoint packets of size $P_{t-1}$ and the remaining constant
evaluations. Taking the direct sum of the permutations from
Lemma~\ref{lem:qmod-fibre-matching} gives
\[
 \omega_{R_t}\bigl(\beta_{s,t}(\mathcal F)\bigr)
 \le\Omega_{\mathcal F}\bigl(2\sin(\pi/P_{t-1})\bigr)
 \longrightarrow0.
\]
The modulus is taken at the fixed source. Neither the number of
packets nor the exponents enter the bound. Apply this to each
selfadjoint singleton and use Lemma~\ref{lem:qmod-selfadjoint}.
The images of stage selfadjoints are dense in the selfadjoint part
of $Q'=\varinjlim(R_n,\beta_n)$, so $Q'$ has real rank zero.

\emph{Identification of the limits.}
In a circle algebra $\bigoplus_j\M_{r_j}(C(\T))$ the graded
positive cone consists exactly of the integer pairs $(v,k)$ with
\begin{equation}\label{eq:qmod-graded-cone}
 v_j\ge0,\qquad v_j=0\ \Longrightarrow\ k_j=0 .
\end{equation}
The graded dimension range adds $v_j\le r_j$. Indeed every
positive-rank corner supports a unitary of arbitrary winding,
using one trivial line, and the zero corner contributes zero.
These descriptions use projections of arbitrary matrix size for
the cone and projections in the algebra itself for the range.
Both systems induce
$(v,k)\mapsto(M^{(n)}v,D^{(n)}k)$ and preserve the unit.
If $(M^{(n)}v)_\ell=0$, every $j$ with $m_{\ell j}>0$ has
$v_j=k_j=0$, and $m_{\ell j}=0$ implies $d_{\ell j}=0$.
This verifies the support rule.

For clarity, each of the two graded sets in the limit is the
union of the corresponding stage images. Approximate a limit
projection in its given matrix size by a stage selfadjoint.
Pass farther until its idempotence error is small in stage norm,
then cut at $1/2$. The resulting image has distance strictly less than one from
the projection, so transport the corner unitary by the same
unitary conjugacy. Approximate it in the propagated stage corners
by compression. At a sufficiently late stage both squared moduli
are close to the corner unit, and polar correction gives a corner
unitary. With sufficiently accurate approximations the completed
unitaries in the limit differ in norm by less than two and have the same
$\Kone$ class. This argument keeps matrix size one for the graded
dimension range and works for noninjective maps.

Let $\iota_n:R_n\to Q$ and $\kappa_n:R_n\to Q'$ be the canonical
maps for the original telescope and the replacement, respectively.
Continuity of $\mathrm K$-theory gives the graded isomorphism
$\eta:\mathrm K_*(Q')\to\mathrm K_*(Q)$ with
$\eta\mathrm K_*(\kappa_n)=\mathrm K_*(\iota_n)$.
It preserves the two graded sets in both directions and carries
unit to unit. Proposition~\ref{elliott-quotient-realization} now
gives an isomorphism $\Gamma:Q'\to Q$ inducing $\eta$.
The maps $r_n=\Gamma\kappa_n$ satisfy $r_{n+1}\beta_n=r_n$
and $\mathrm K_*(r_n)=\mathrm K_*(\iota_n)$.
\end{proof}

\begin{lemma}[Labelled evaluation reserves]
\label{lem:qmod-reserves}
\label{qm-reserves}
Assume just \textup{(1)} and \textup{(2)} of
Proposition~\ref{prop:qmod-replacement}. Fix $s<t$ and set
$N=P_{t-1}$. Each wrapping copy in $\beta_{s,t}$ has $N-1$
associated copies of the same source summand in the same target
summand, evaluated at the distinct nontrivial $N$th roots of unity.
For this pair of stages all packets are disjoint and respect the
old matrix units. Every nonzero partial map has an evaluation copy.
\end{lemma}

\begin{proof}
Write $n=t-1$. Each wrapping copy comes from an old power $z^a$
in $\beta_{s,n}$ followed by the unique power $z^d$ in a nonconstant
last partial map. The resulting power is $z^{ad}$. In the $N-1$
specified evaluations of that last map the same old block gives
\begin{equation}\label{eq:qmod-old-roots}
 \zeta_n^{a q},\qquad 1\le q<P_n .
\end{equation}
Since $0<|a|<P_n$ and $P_n$ is prime, multiplication by $a$
permutes the nonzero residues. No coprimality with $d$ is needed.

Within a last partial map, different old copies use disjoint
internal blocks in each full evaluation. Different last partial
maps already occupy disjoint blocks. Reorder the evaluations for
each old copy by the same permutation on all its matrix rows.
This proves disjointness and compatibility with the old matrix
units. A nonzero partial map without a wrapping copy consists
entirely of evaluations.
\end{proof}

\begin{corollary}[Bounded multiplicities in the quotient model]
\label{cor:qmod-finite-components}
\label{cor:qmod-arbitrary-quotient}
In the replacement let $m_{s,t}(\ell,j)$ be the multiplicity from
$j$ to $\ell$ and $W_{s,t}(\ell,j)$ the number of actual wrapping
copies in that partial map. Then
\[
 P_{t-1}W_{s,t}(\ell,j)\le m_{s,t}(\ell,j)\qquad(s<t).
\]
Thus for every fixed multiplicity bound, all nonzero partial maps
within that bound are entirely evaluations once $t$ is large,
uniformly in $s<t$. This includes systems with finite-dimensional
subquotients and arbitrary ideal lattices.
\end{corollary}
\begin{proof}
Count the disjoint copies in Lemma~\ref{lem:qmod-reserves}
and use $P_{t-1}\to\infty$. Copies of opposite winding count
separately even if their total winding is zero.
\end{proof}

\begin{remark}[Order of the finite choices]
\label{rem:qmod-choice-order}
In constructing the system we choose the prime from the old
exponents before seeing the new winding matrix. For comparison
at a fixed old stage we may then take any sufficiently late target
stage to obtain packets of the desired minimum size. Only after
this choice do we prepare the lifts, ideal corrections and finite
AF data. For a matrix algebra $\M_r$ one may use repeated
evaluation at $1$ on $\M_r(C(\T))$. The packet list is then empty.
\end{remark}

\begin{remark}[From quotient rows to actual corners]
\label{rem:qmod-actual-corners}
For a unital extension $0\to I\to E_t\xrightarrow{q_t}R_t\to0$
with $I$ AF, put $\overline D_t=\bigoplus_\ell\M_{r_{t,\ell}}$.
By Lemma~\ref{af-constant-preimage} its preimage is AF and its
matrix units lift together with total support $p\le1$ and
$1-p\in I$. Within each target summand the lifted diagonal
matrix units are equivalent in $pE_tp$. In particular every packet
gives equivalent corners with the required ordering of the old
matrix rows. A lift of the constant matrices with unit $1_{E_t}$
is unnecessary.
\end{remark}

\section{From evaluation packets to eventual uniqueness}
\label{sec-eventual}

The evaluation packets of Section~\ref{sec:quotient-models}
allow us to compare maps on a finite set from an earlier stage. We choose the later stage and the tests before specifying the
target or the maps. We use one quotient
$\Kone$ test for each
summand containing wrapping copies. We compare the copies
individually, so the norm estimate is independent of their degrees.

Let $(A,I)\in\mathscr C$. Choose the presentation of $A/I$ from
Proposition~\ref{qm-evaluation-model} and the pullbacks
$(A_n,a_{n,m})$ of Lemma~\ref{lem:pullback-stage-model}.
Thus $\varinjlim A_n=A$, the maps are the identity on $I$ and
induce $\beta_{n,m}$ on the quotients. Write $q_n:A_n\to R_n$
and put
\[
 \overline D_n=\bigoplus_b\M_{r_{n,b}}\subset R_n,\qquad
 C_n=q_n^{-1}(\overline D_n).
\]
Then $C_n$ is AF by Lemma~\ref{af-constant-preimage}. For zero
quotient take $R_n=0$, $A_n=C_n=I$ and any increasing sequence
of primes. The lists of circle generators are then empty.

\medskip
\noindent\textbf{Finite certificates.}
Let $B$ be unital, $J\triangleleft B$ and $\pi_B:B\to B/J$.
For a ucp map $\rho:A_m\to B$ use a unital finite-dimensional
$D\subset C_m$ with $q_m(D)=\overline D_m$ and a unital
homomorphism $\sigma:D\to B$ satisfying
\[
 \|\rho|_D-\sigma\|<\delta,\qquad \sigma(D\cap I)\subset J .
\]
The projection tests record $[\sigma(e)]\in\V(B)$ for one minimal
projection in each summand of $D$.

For a projection $p\in D$ and a partial isometry $t\in pA_mp$
with $r=p-t^*t$ and $s=p-tt^*$ in $D\cap I$, set
$\widehat t=t+1-p$. Require $\delta$-multiplicativity on
$\{\widehat t,\widehat t^*\}$, with $\delta<1/4$. For
$y=\pi_B\rho(\widehat t)$ we have
\[
 \max\{\|y^*y-1\|,\|yy^*-1\|\}<2\delta ,
\]
since $\widehat t^*\widehat t=1-r$, $\widehat t\widehat t^*=1-s$
and both defects have quotient images under $\rho$ of norm less
than $\delta$. Thus $y$ is invertible. Register
\begin{equation}\label{eu-registered-class}
 \kappa_\rho(t)=[y(y^*y)^{-1/2}]\in\Kone(B/J).
\end{equation}
Since $y$ is a contraction and $|y|\ge\sqrt{1-2\delta}\,1$,
the polar correction costs at most $2\delta$. The formula is
independent of $\sigma$. Two such references give equivalent
projections since their values on $e$ are within $2\delta$.
For asymptotically multiplicative maps with reference errors
tending to zero, the completed quotient unitary from the rectangular
correction in Corollary~\ref{gi-registered-existence} also differs
from $y$ by $o(1)$. Hence it gives the same class eventually.

\subsection{Models for the old generators}

Lift the constant matrix units of $R_n$ to a frame
$e^{(b)}_{rs}$ in $C_n$ by Lemma~\ref{af-constant-preimage}.
In each first diagonal corner choose a partial-isometry lift $v_b$
of $zq_n(e^{(b)}_{11})$ by Lemma~\ref{af-partial-unitary-lift}.
These lifts and $C_n$ generate $A_n$ since $I\subset C_n$ and
their symbols generate $R_n$.

Fix $m>n$ and $N=P_{m-1}$. Use the packets of
Lemma~\ref{qm-reserves} in $\beta_{n,m}$. Index them by $a$,
write $k_a\ne0$ for the exponent of the wrapping copy and $h(a)$
for its summand in $R_m$. For each summand $h$ containing packets put
\[
 c_h=\gcd\{|k_a|:h(a)=h\}.
\]

\begin{lemma}\label{eu-models}
At stage $m$ one can lift the constant matrix frame and choose
the following partial isometries in its diagonal corners. For each
packet $a$ choose $t_a$ lifting $z^{k_a}$ in the first row of its
wrapping copy. For each summand $h$ containing packets choose
$w_h$ lifting $z^{c_h}$ in one row of $h$.

There is an increasing unital finite-dimensional exhaustion
$(D_\ell)$ of $C_m$ such that $D_1$ contains the frame and maps
onto $\overline D_m$. The relative defects of all $t_a,w_h$ lie
in $D_1\cap I$, and the union of the $D_\ell\cap I$ is dense in $I$.

Each $a_{n,m}(e^{(b)}_{rs})$ is the sum of the corresponding frame
entries on the copies of $b$, up to an element of $I$. Moreover
\begin{equation}\label{eu-generator-model}
 a_{n,m}(v_b)=Y_b+j_b,\qquad j_b\in I,
\end{equation}
where $Y_b$ consists of the blocks $D_N(t_a)$ on the first rows
of the packets for $b$ and the scalar evaluations on the remaining
first rows for $b$. Each packet has the same ordering on every
matrix row of the old summand.
\end{lemma}

\begin{proof}
For an old summand of size $d$, each packet occupies $dN$ rows
in one summand of $R_m$. Order its copies by the power followed by
the evaluations at $\zeta,\ldots,\zeta^{N-1}$, where
$\zeta=e^{2\pi i/N}$. Lift the entire frame at once and choose
the exhaustion of Lemma~\ref{af-constant-preimage}. The residual
projection lies in $I$. Lift the indicated powers separately in
their corners by Lemma~\ref{af-partial-unitary-lift}. By
Lemma~\ref{af-prepare-defects} perturb these finitely many lifts,
preserving their symbols, and discard an initial segment of the
exhaustion so that the defects lie in $D_1\cap I$.

In $Y_b$ put $t_a$ on the first row of its wrapping copy and
the evaluation scalars times the corresponding diagonal projections
on the other first rows. The assertions about $v_b$ and the matrix
units follow by applying $q_m$ and using
$q_ma_{n,m}=\beta_{n,m}q_n$.
\end{proof}

\subsection{Comparison on the prepared stage}

We apply Proposition~\ref{local-marked-operator}\textup{(ii)} to
each packet of Lemma~\ref{eu-models}. Working in the sequence
algebra allows us to make all comparisons relative to the same
image of $I$.

Use the sequence algebras $\mathcal B,\mathcal J,\mathcal Q$
and the map $\Pi$ of Section~\ref{sec-local-buffers}. Here the
$B_\ell$ may be any unital real-rank-zero algebras with ideals
$J_\ell$ satisfying $\Kone(J_\ell)=0$. Indeed, in case \textup{(ii)}
of Lemma~\ref{local-log} the only property of $J_\ell$ used is
$\Kone(J_\ell)=0$, to deduce $[b_\ell]=0$ by exactness. The proof
of Proposition~\ref{local-marked-operator}\textup{(ii)} therefore
applies unchanged. This also works in projection corners, since
$J_\ell$ has real rank zero and
$\Kone(P_\ell J_\ell P_\ell)\to\Kone(J_\ell)$ is injective by
Proposition~\ref{af-middle-rr0}.

\begin{lemma}\label{eu-compare}
With the data of Lemma~\ref{eu-models}, suppose unital
homomorphisms $\psi_i:A_m\to\mathcal B$ agree on $C_m$ and
$L=\psi_0(I)\subseteq\mathcal J$. For each $h$ as above suppose
the unitaries $\Pi\psi_i(\widehat w_h)$ have representatives by
unitaries in $Q_\ell=B_\ell/J_\ell$ with equal $\Kone(Q_\ell)$
classes on a tail. There is a unitary $g\in\mathcal B$ fixing $L$
by multiplication such that $\Ad(g)\psi_1a_{n,m}$ and
$\psi_0a_{n,m}$ agree on $C_n$ and differ on each $v_b$ by
less than $3\pi/N$.
\end{lemma}

\begin{proof}
\emph{From summands to packets.}
Both $\Pi\psi_i$ factor through $R_m$. For $h=h(a)$ a constant
permutation unitary $U_a$ in $R_m$ moves the chosen row for $h$
to that of $t_a$. Thus
\[
 q_m(\widehat t_a)
    =U_a\,q_m(\widehat w_h)^{k_a/c_h}U_a^* .
\]
Represent the images of $U_a$ under the two factorizations by
unitaries. The displayed formula gives representatives for
$\Pi\psi_i(\widehat t_a)$ whose classes on a tail are $k_a/c_h$
times the corresponding classes for $\widehat w_h$. Any other
unitary representatives give the same classes eventually, since
their differences tend to zero in norm. This uses powers only
in the quotient and requires no division in $\Kone(Q_\ell)$.
Conversely, equality for all the completed packet classes in $h$
implies equality for $\widehat w_h$ by B\'ezout's identity, since
the integers $k_a/c_h$ have greatest common divisor one.

\emph{Comparison in one row.}
Let $p_a$ be the frame projection for $t_a$ and write
$P=\psi_0(p_a)=[(P_\ell)]$ with projection representatives.
If $P=0$ the entire packet has zero image by the matrix unit
relations and can be omitted. Otherwise restrict the maps to
$p_aA_mp_a$ with common ideal image $PLP$. Put
$\bar P_\ell=\pi_\ell(P_\ell)$. Represent the corner unitaries
$\Pi\psi_i(t_a)$ by unitaries $u_{i,\ell}$ in
$\bar P_\ell Q_\ell\bar P_\ell$, using the zero unit in zero
corners. Their completions $u_{i,\ell}+1-\bar P_\ell$ represent
$\Pi\psi_i(\widehat t_a)$. Hence their completed classes agree on
a tail. Since $Q_\ell$ has real rank zero,
Proposition~\ref{af-middle-rr0} gives equality in the corner
$\Kone$ group.

Apply Proposition~\ref{local-marked-operator}\textup{(ii)} in
$P\mathcal B P$, the sequence algebra of the $P_\ell B_\ell P_\ell$.
It gives $g_a=(g_{jk})\in\U(\M_N(P\mathcal B P))$ fixing
$\M_N(PLP)$ by multiplication with
\[
 \|g_aD_N(\psi_1(t_a))g_a^*-D_N(\psi_0(t_a))\|<3\pi/N .
\]
We compare each lift separately to keep this estimate uniform in $k_a$.

\emph{Placement in the target.}
Write $f_{\alpha,\beta}$ for the common images of the frame entries
of this packet, indexed by $(r,j)$ with $1\le r\le d$, $0\le j<N$.
Let $o=(1,0)$, so $f_{o,o}=P$, and let $S_a$ be the sum of the
diagonal entries. Under the matrix-unit identification
$S_a\mathcal B S_a\cong\M_{dN}(P\mathcal B P)$ use $1_d\otimes g_a$,
that is,
\[
 G_a=\sum_{r=1}^d\sum_{j,k=0}^{N-1}
       f_{(r,j),o}\,g_{jk}\,f_{o,(r,k)} .
\]
This unitary in the packet corner commutes with every
$\sum_j f_{(r,j),(s,j)}$ and gives the desired comparison on
the first rows. Multiplication by the frame preserves $L$ on
both sides, so $S_aLS_a$ corresponds to $\M_{dN}(PLP)$.
Thus $Z=G_a-S_a$ annihilates $S_aLS_a$. For $x\in L$,
\[
 (Zx)(Zx)^*=Z(S_axx^*S_a)Z^*=0 .
\]
Applying the same argument to $Z^*$ and $x^*$ gives $xZ=0$.
This includes elements joining different packets.

Now $g=1+\sum_a(G_a-S_a)$ is unitary by orthogonality and
fixes $L$ by multiplication. It acts identically on the remaining
evaluations. It commutes with the old matrix unit sums and fixes
all ideal corrections. This gives agreement on $C_n$, which is
spanned by $I$ and the old matrix units. For each $Y_b$ the
error is the maximum of finitely many packet errors, or zero
if there are no packets. Apply \eqref{eu-generator-model}.
\end{proof}

\Needspace{10\baselineskip}
\subsection{Return to finite tests}

\begin{theorem}[Source-first eventual uniqueness]\label{eventual-uniqueness}
Fix $(A,I)\in\mathscr C$, $n$, a finite $\mathcal F\subset A_n$
and $\varepsilon>0$. There are $m>n$, a unital finite-dimensional
$D\subset C_m$ mapping onto $\overline D_m$, a finite
$\mathcal H\subset A_m$, $0<\delta<1/4$ and the lifts $w_h$ of
Lemma~\ref{eu-models} with frame projections in $D$ and defects
in $D\cap I$, with the following property. The set $\mathcal H$
contains every $\widehat w_h$ and its adjoint.

Let $B$ be unital of real rank zero and let $J\triangleleft B$
satisfy $\Kone(J)=0$. Suppose $\rho_i:A_m\to B$ are ucp,
$\delta$-multiplicative on $\mathcal H$, with unital reference
homomorphisms $\sigma_i:D\to B$ satisfying
\[
 \|\rho_i|_D-\sigma_i\|<\delta,\qquad
 \sigma_i(D\cap I)\subseteq J .
\]
Assume the references have equal $\V(B)$-classes on one minimal
projection of each summand of $D$ and
\begin{equation}\label{eu-kone-test}
 \kappa_{\rho_0}(w_h)=\kappa_{\rho_1}(w_h)
 \quad\text{in }\Kone(B/J)
 \quad\text{for every summand $h$ containing packets}.
\end{equation}
Then some $u\in\U(B)$ satisfies
\begin{equation}\label{eu-conclusion}
 \|\Ad(u)\rho_1(a_{n,m}(x))-\rho_0(a_{n,m}(x))\|<\varepsilon
 \qquad(x\in\mathcal F).
\end{equation}
All tests are chosen before the target and the maps.
\end{theorem}

\begin{proof}
Choose $0<2\gamma<\varepsilon$. Approximate $\mathcal F$ within
$\gamma$ by $*$-polynomials in the $v_b$ and finitely many
contractions from $C_n$. Telescoping words gives a common
Lipschitz constant $M$ on contraction tuples in the maximum norm.
Choose $m>n$ so that $N=P_{m-1}$ satisfies
\begin{equation}\label{eu-generator-bound}
 2\gamma+3\pi M/N<\varepsilon.
\end{equation}
Fix all the data of Lemma~\ref{eu-models} at this $m$.

Take increasing finite sets $\mathcal H_\ell\subset A_m$ with
dense union, each containing every $\widehat w_h$ and its adjoint.
Let $\delta_\ell\downarrow0$ with $\delta_\ell<1/4$.
If no triple $D_\ell,\mathcal H_\ell,\delta_\ell$ works, take
counterexamples $\rho_{i,\ell}:A_m\to B_\ell$ with references
$\sigma_{i,\ell}$ for these triples. By Lemma~\ref{af-finite-frames}
there is $v_\ell\in\U(B_\ell)$ with
$\Ad(v_\ell)\sigma_{1,\ell}=\sigma_{0,\ell}$.
Conjugate the second map and its reference by $v_\ell$.
This preserves the registered classes.

The maps induce unital homomorphisms $\psi_i:A_m\to\mathcal B$
by contractivity and multiplicativity in the limit on a dense set.
On the unit ball of each fixed $D_j$ their representatives differ
by at most $2\delta_\ell$ for $\ell\ge j$. Thus $\psi_0=\psi_1$
on $C_m$. Density of $\bigcup_j(D_j\cap I)$ gives
$\psi_0(I)\subseteq\mathcal J$. The polar corrections in
\eqref{eu-registered-class} tend to zero, so the corrected
unitaries represent $\Pi\psi_i(\widehat w_h)$ and have equal
classes by \eqref{eu-kone-test}.

For the unitary $g$ of Lemma~\ref{eu-compare} the polynomial
estimate now gives, for $x\in\mathcal F$,
\[
 \|\Ad(g)\psi_1 a_{n,m}(x)-\psi_0a_{n,m}(x)\|
 \le 2\gamma+3\pi M/N<\varepsilon .
\]
Represent $g$ by unitaries $g_\ell\in B_\ell$. The sequence norm
is the limsup and $\mathcal F$ is finite. Thus $g_\ell v_\ell$
satisfies \eqref{eu-conclusion} for the original maps on a common
tail, a contradiction.
\end{proof}

\begin{remark}\label{eu-source-order}
In particular the theorem applies to every $(B,J)\in\mathscr C$
by Proposition~\ref{af-middle-rr0}. Fixing $m$ before increasing
the tests keeps the ideal corrections in \eqref{eu-generator-model}
fixed. For maps on later stages we retain the tests by precomposition
as in Lemma~\ref{lem:ucp-finite-stage}.
\end{remark}

\section{Finite control and the global intertwining}
\label{sec:finite-control-intertwining}

We first justify the pullback model used in
Section~\ref{sec-eventual}. Uniqueness and a two-sided intertwining
then reduce isomorphism classification to the existence of
homomorphisms. We prove existence independently in
Section~\ref{subsec-homomorphism-classification}.

\begin{lemma}[Pullback-stage models]
\label{gi-pullbacks}
\label{lem:pullback-stage-model}
Let $Q=\varinjlim(R_n,\beta_n)$ be a unital system with canonical
maps $r_n:R_n\to Q$, and let $0\to I\to A\overset{q}{\to}Q\to0$
be a unital extension. Put
\[
 A_n=\{(a,x)\in A\oplus R_n:q(a)=r_n(x)\},\qquad
 a_{n,m}(a,x)=(a,\beta_{n,m}(x)).
\]
Then $0\to I\to A_n\overset{q_n}{\to}R_n\to0$ is an extension,
where $q_n(a,x)=x$, and $A\cong\varinjlim A_n$ via
$j_n(a,x)=a$. The stage maps need not be injective.
\end{lemma}
\begin{proof}
Surjectivity of $q$ gives surjectivity of $q_n$ with kernel
$I\oplus0$. The maps $j_n$ are compatible and
\[
 \lim_m\|a_{n,m}(a,x)\|
 =\max\{\|a\|,\|r_n(x)\|\}=\|a\|.
\]
Thus their limit map is isometric. To approximate $a\in A$, choose
$r_n(x)$ close to $q(a)$ and lift $q(a)-r_n(x)$ with arbitrarily
small excess in norm. Subtracting this lift from $a$ gives an
element of $j_n(A_n)$ close to $a$. This proves surjectivity.
\end{proof}

The next lemma connects the maps of
Theorem~\ref{thm:existence-full-target} with the tests of
Theorem~\ref{eventual-uniqueness}. We may construct the maps
at a later stage while keeping the tests fixed.

\begin{lemma}[Retaining finite tests on a later source stage]
\label{lem:ucp-finite-stage}
Fix $n\le m$ and suppose the data of
Theorem~\ref{thm:existence-full-target} are given on $A_m$, with
middle map $\Theta_m$ and quotient map $\lambda_m:R_m\to B/J$.
Let $f_k:A_m\to B$ be its ucp maps. On precomposing with $a_{n,m}$
one can meet any fixed finite list of the multiplicativity and
reference requirements of Section~\ref{sec-eventual} to arbitrary
accuracy for all large $k$. The projection tests have the values
of $\Theta_m\V(a_{n,m})$ and the registered quotient tests those
of $(\lambda_m\beta_{n,m})_{*1}$.
\end{lemma}
\begin{proof}
Write $\pi_B:B\to B/J$ and $F_k=f_k a_{n,m}$. At every $k$,
for the unitary $u$ of Theorem~\ref{thm:existence-full-target},
\[
 \pi_B F_k=\Ad(u)\lambda_m\beta_{n,m}q_n .
\]
Thus $F_k(I)\subseteq J$. For a test $t\in pA_np$ the image of
$\widehat t=t+1-p$ in this formula is already unitary, so
\eqref{eu-registered-class} gives the stated class.

Precomposition preserves asymptotic multiplicativity. For each
matrix projection apply the spectral-cut conclusion to its actual
image under $a_{n,m}$ in the same matrix size. On the original
finite-dimensional algebra $D\subset C_n$, stability gives a
unital homomorphism $\sigma_k$ within $o(1)$ of $F_k|_D$ on its
unit ball. The minimal projections have the prescribed classes by
closeness to the spectral cuts. For a projection in $D\cap I$ the
quotient image under $\sigma_k$ is a projection of norm $o(1)$.
Using one minimal projection per ideal block gives
$\sigma_k(D\cap I)\subseteq J$ eventually. One tail suffices for
finitely many tests and earlier stages.
\end{proof}

\begin{remark}[Recovery of endpoint projection maps]
\label{rem:finite-control-transfer}
For a unital middle monoid map $\Theta:\V(A)\to\V(B)$ carrying
$\V(I)$ into $\V(J)$, both endpoint maps are forced and exist.
Indeed $\V(J)\to\V(B)$ is injective by ideal support, giving
$\theta_I$. The map $\V(q)$ is onto since a matrix projection
$e$ in the quotient lifts by applying Lemma~\ref{af-constant-preimage}
to $C^*(1,e)$ in the amplified extension. If two projections
have equivalent quotient images, lift a partial isometry between
them by the rectangular construction in
Lemma~\ref{af-partial-unitary-lift}. Writing $a,b\in\V(I)$ for
its two defects gives $[P]+b=[P']+a$. Hence
$\V(\pi_B)\Theta$ has equal values on $[P]$ and $[P']$, defining
$\theta_Q$ on $\V(Q)$. The two unital maps preserve their scales,
and $\Sigma(I)=\V(I)\cap[0,[1_A]]$ by ideal support, so
$\theta_I$ preserves the ideal scale as well. This argument
uses only the AF hypothesis on the source ideal.
\end{remark}

\begin{lemma}[Uniqueness for homomorphisms]
\label{lem:finite-composition}
Let $(A,I)\in\mathscr C$ and let $B$ be unital of real rank zero
with an ideal $J$ satisfying $\Kone(J)=0$. Two unital homomorphisms
$\varphi_i:A\to B$ carrying $I$ into $J$ are approximately unitarily
equivalent in $B$ if and only if their middle $\V$-maps and
quotient $\Kone$-maps agree.
\end{lemma}
\begin{proof}
For $A=I$ use Lemma~\ref{af-finite-frames} on unital AF stages.
Otherwise use Section~\ref{sec-eventual}. For a finite family
in $A_n$ choose $m$ and the tests of Theorem~\ref{eventual-uniqueness}.
Apply it to $\rho_i=\varphi_i j_m$ with references $\rho_i|_D$.
The projection tests agree by hypothesis. For each $w_h$, the
registered class is the image of $[q_m(\widehat w_h)]$ under
$(\overline\varphi_i r_m)_{*1}$, where $\overline\varphi_i$ is the
induced quotient map. Thus the odd tests agree. The conclusion
compares the two maps on the given family in $j_n(A_n)$.
Approximate finite families in $A$ at a common stage and use
separability. Conversely, approximate unitary equivalence passes
to matrices and quotients. Close projections are equivalent and
close unitaries are homotopic, giving both equalities.
\end{proof}

\begin{proposition}[Intertwining homomorphisms]
\label{prop:source-first-intertwining}
Let $f:A\to B$ and $g:B\to A$ be unital ideal-preserving
homomorphisms between pairs in $\mathscr C$, inducing mutually
inverse invariant maps. There exists an isomorphism carrying
$I$ onto $J$ that is a point-norm limit of inner conjugates of $f$
and induces the same invariant map as $f$.
\end{proposition}
\begin{proof}
Fix summable positive $\epsilon_l$ and dense sequences in the unit
balls of $A,B$. Set $f_1=f$. Choose increasing finite sets $F_l,E_l$
in these balls containing the first $l$ terms of their respective
sequences. At step $l$ include $g_{l-1}(E_{l-1})$ in $F_l$ if
$l>1$ and $f_l(F_l)$ in $E_l$. Since $gf_l$ induces the identity
invariant map, Lemma~\ref{lem:finite-composition} gives an inner
conjugate $g_l$ of $g$ with
$\|g_l f_l(x)-x\|<\epsilon_l$ for $x\in F_l$. Applying the same
lemma to $fg_l$ gives an inner conjugate $f_{l+1}$ of $f$ with
$\|f_{l+1}g_l(y)-y\|<\epsilon_l$ for $y\in E_l$.
Then
\[
 \begin{aligned}
 \|f_{l+1}(x)-f_l(x)\|&<2\epsilon_l &&(x\in F_l),\\
 \|g_{l+1}(y)-g_l(y)\|&<\epsilon_l+\epsilon_{l+1} &&(y\in E_l).
 \end{aligned}
\]
For the first bound insert $f_{l+1}g_l f_l(x)$, and for the second
insert $g_{l+1} f_{l+1}g_l(y)$. Contractivity and summability give
point-norm limits. The two estimates for compositions pass to the
limit by contractivity, so these limits are inverse homomorphisms.
Each preserves the marked ideal, giving equality of ideals under
the isomorphism. The invariant of $f$ is preserved by
Lemma~\ref{lem:finite-composition} and
Remark~\ref{rem:finite-control-transfer}.
\end{proof}

\begin{remark}[Scope of the conclusion]
A prescribed pair of isomorphisms $\alpha:I\to J$ and
$\beta:Q_A\to Q_B$ extends to an isomorphism of extensions
precisely when the Busby identity
\[
 \dot\alpha\tau_A=\tau_B\beta
\]
holds, by Lemma~\ref{gi-nonessential-pullback}. Inner corrections
in the intertwining may change the ideal and quotient maps while
preserving the maps they induce on the invariant.
\end{remark}

\Needspace{12\baselineskip}
\begin{theorem}[Classification]
\label{main-classification}
Let $(A,I),(B,J)\in\mathscr C$.  Every isomorphism
\[
 \operatorname{Inv}(A,I)\cong\operatorname{Inv}(B,J)
\]
in the sense of Definition~\ref{def-invariant} is realized by a
unital isomorphism $\Psi:A\to B$ with $\Psi(I)=J$.  In particular,
the given map $\Theta:\V(A)\to \V(B)$, the scaled ideal map, the
quotient projection map, and Elliott's graded dimension-range map
$\kappa$ are all realized. On each quotient corner the induced $\Kone$ map is the
specified restriction of $\eta$ under the injections of
Proposition~\ref{af-middle-rr0}, where $\eta$ is the odd part of $\kappa$.
Consequently these marked extensions
are isomorphic if and only if their invariants are isomorphic.
\end{theorem}
\begin{proof}
Apply the existence assertion of
Theorem~\ref{thm-homomorphism-classification}, proved independently
below, to the prescribed isomorphism and its inverse. The two
homomorphisms thus obtained satisfy the hypotheses of
Proposition~\ref{prop:source-first-intertwining}, which gives the
required isomorphism. The converse follows by functoriality.
\end{proof}

\subsection{Ordered six-term data and their limitation}
\label{subsec-ordered-six-term-classification}

We next ask when the ordered six-term sequence suffices for
Theorem~\ref{main-classification}. The first question is whether
the middle $\Kzero$ class distinguishes projections
over one quotient class. We use the positive cones on all three
$\Kzero$ groups, allowing a preorder in the middle.

\begin{lemma}[Projection fibres and the native ideal scale]
\label{lem-sixterm-full-support-scale}
Let $0\to I\to E\overset{q}{\to}Q\to0$ belong to $\mathscr C$,
and put $G=\Kzero(I)$, $K=\Kzero(E)$ and $u=[1_E]$.
Write $i_*:G\to K$ for the ideal map. For $y\in\V(Q)$ the map
$\V(E)\to K$ is injective on the fibre over $y$ if and only if
\[
                  \partial(H_Q(y))=\operatorname{im}\partial .
\]
In particular this holds when $H_Q(y)=\Kone(Q)$. Moreover
\begin{equation}\label{eq-sixterm-native-ideal-scale}
 \Sigma(I)=\{g\in G^+:u-i_*(g)\in K^+\}.
\end{equation}
\end{lemma}
\begin{proof}
We may cancel ideal classes in $\V(E)$. Indeed, if
$[P]+[e]=[R]+[e]$ with $e$ over $I$, take a partial isometry
from $P\oplus e$ to $R\oplus e$. In the AF ideal corner under
$R\oplus e$ the transported copy of $e$ is equivalent to
$0\oplus e$. By Lemma~\ref{af-finite-frames} applied to maps from
$\C$ they are conjugate by a unitary in the unitized ideal corner.
After this adjustment, restriction to the complements gives $P\sim R$.

Fix $m=[P]$ over $y$ and use $\V(I)=G^+$. For $a,b\in G^+$ we claim
\[
             m+a=m+b\quad\Longleftrightarrow\quad
             a-b\in\partial(H_Q(y)).
\]
For the forward implication represent $a,b$ by orthogonal ideal
projections $e,f$ in a separate matrix block. Choose a partial
isometry from $P\oplus f$ to $P\oplus e$ and add
$(1-P)\oplus(1-e-f)$. This lifts a completed quotient corner
unitary with initial defect $0\oplus e$ and final defect
$0\oplus f$. Its index is $a-b$.

Conversely, by stable rank one of the quotient corner take a
unitary there whose completion has index $a-b$. Lift it in the
$P$ corner by Lemma~\ref{af-partial-unitary-lift}, with relative
defect classes $r,s\in G^+$. Then $r-s=a-b$ and $m+r=m+s$ by
equivalence of the complements in $P$. Since $a+s=b+r$,
adding $m$ and cancelling $s$ gives $m+a=m+b$.

For $m,n$ over $y$ write $m+a=n+b$ as in
Remark~\ref{rem:finite-control-transfer}. Their images in $K$
agree precisely when $a-b\in\ker i_*=\operatorname{im}\partial$.
By cancellation and the claim, $m=n$ precisely when
$a-b\in\partial(H_Q(y))$. This proves sufficiency. For necessity
choose any lift $m$ of $y$ and write an arbitrary element of
$\operatorname{im}\partial$ as $a-b$. The classes $m+a,m+b$
have equal images in $K$, so injectivity and the claim give the
desired inclusion.

Finally $g\in\Sigma(I)$ gives $u-i_*(g)\in K^+$. Conversely, for
$g\in G^+$ represent this positive difference by $r\in\V(E)$.
Cancellation in $Q$ gives $\V(q)(r)=[1_Q]$. Thus $r+g$ and
$[1_E]$ lie over $[1_Q]$ and have the same class in $K$. Since
$H_Q([1_Q])=\Kone(Q)$, they agree in $\V(E)$, proving
\eqref{eq-sixterm-native-ideal-scale}.
\end{proof}

\begin{corollary}[Ordered six-term classification]
\label{cor-simple-quotient-ordered-sixterm}
For the subclass of $\mathscr C$ with simple quotient, the six-term
exact sequence with the positive cones on the three $\Kzero$ groups
and the middle unit is a complete invariant. Every isomorphism of
these pointed ordered sequences is realized by a unital isomorphism
of the marked extensions.

The same holds if $H_Q(y)=\Kone(Q)$ for every nonzero $y\in\V(Q)$.
More generally, if $\partial(H_Q(y))=\operatorname{im}\partial$
for every such $y$, it suffices to include the subgroups $H_Q(y)$
and require their preservation under the quotient maps.
\end{corollary}
\begin{proof}
In the last setting, Lemma~\ref{lem-sixterm-full-support-scale}
gives a disjoint union
\begin{equation}\label{eq-sixterm-simple-quotient-monoid}
 \V(E)\cong G^+\ \sqcup\
       \{z\in K^+:q_*(z)\ne0\}.
\end{equation}
Indeed $\V(Q)=\Kzero(Q)^+$ by cancellation, so a projection
has zero quotient $\Kzero$ class precisely when it belongs to
the ideal. Every $z$ in the second set is represented, fixes
its quotient class and hence determines the projection class.

Addition in $G^+$ is unchanged. Compute every sum involving
the second set in $K$, applying $i_*$ to an ideal term.
The quotient sum remains nonzero by conicality of $\V(Q)$.
For $Q\ne0$ the unit belongs to the second set and is given by
$u$. If $Q=0$ the unit is $i_*^{-1}(u)$ in $G^+$.
This recovers the full monoid diagram and its scales.

The subgroups $H_Q(y)$ recover the graded quotient data by
Lemma~\ref{quotient-graded-range}. For a simple quotient every
nonzero corner is full, so these groups are automatically
$\Kone(Q)$ at nonzero $y$ and zero at zero.
Theorem~\ref{main-classification} realizes the resulting invariant
isomorphism. Its middle $\Kzero$ map agrees on every projection
class with the prescribed map. Its middle $\Kone$ map is forced
by naturality since $\Kone(E)\to\Kone(Q)$ is injective.
\end{proof}

\begin{remark}[The ordered six-term sequence does not suffice in general]
\label{rem-sixterm-fixed-endpoint-counterexample}
There are nonisomorphic unital extensions with identical pointed
ordered six-term data even with the AF ideal and the RR0 \AT{}
quotient, including all its support subgroups, fixed.

We first construct a unital essential extension of a simple unital
RR0 \AT{} algebra $D$ by $\mathcal K$ with index
$1:\Z\to\Z$. Let $\mathcal T=C^*(S)$ for the unilateral shift and
use the symbol map $\nu:\mathcal T\to C(\T)$ with $\nu(S^*)=z$.
Indeed $1-SS^*$ generates the compact operators as an ideal, and
the image of $S^*$ modulo the compacts is a unitary with full
spectrum by rotation invariance. Use strictly increasing primes $P_n\ge3$,
$\zeta_n=e^{2\pi i/P_n}$, $r_1=1$ and $r_{n+1}=P_nr_n$. Applying $\nu$ entrywise, define maps
$\M_{r_n}(\mathcal T)\to\M_{r_{n+1}}(\mathcal T)$ given by
\[
 x\longmapsto\diag\bigl(x,\nu(x)(\zeta_n)\otimes1,\ldots,
                      \nu(x)(\zeta_n^{P_n-1})\otimes1\bigr).
\]
On the ideals these are first-corner embeddings, with limit
$\mathcal K$. The quotient maps are the degree-one maps in
\eqref{eq:qmod-prime-step}. Thus their limit $D$ has real rank
zero by the packet estimate in Proposition~\ref{prop:qmod-replacement}
and $\Kone(D)=\Z$. It is simple. A nonzero ideal meets some stage
nontrivially, since otherwise the quotient map would be isometric
on a dense union. A nonzero stage function has a nonzero constant
evaluation block at a later stage by the increasingly fine root
sets, so its image is full. The limit extension is essential since
multiplication on the stage compacts detects the norm of every
stage element. Naturality gives index $+1$ from the initial defect
of $S^*$ at the first stage.

Write $T$ for this middle algebra and
$\tau:D\to\mathcal Q(H)=\mathcal B(H)/\mathcal K(H)$ for its
injective Busby map. Let $\sigma$ be the split Busby map of an
infinite amplification of a faithful unital representation of $D$
on a separable infinite-dimensional Hilbert space. It is injective
since the amplified image contains no nonzero compacts.
Set $I=\mathcal K\oplus\mathcal K$ and $Q=D\oplus D$. Using
$H\oplus H\cong H$ for the orthogonal sum $\boxplus$, put
\begin{align*}
 \tau_A(a,b)&=(\tau(a),\tau(b)),\\
 \tau_B(a,b)&=(\tau(a),\sigma(a)\boxplus\tau(b)).
\end{align*}
Both maps are unital and injective. The split block contributes
zero index, and each inclusion of a compact-operator block preserves
rank-one classes. Both index maps are therefore the identity on
$\Z^2$. For either pullback $E$ exactness gives
\[
 \Kone(E)=0,\qquad i_{*0}=0,\qquad
 q_{*0}:\Kzero(E)\overset{\cong}{\longrightarrow}\Kzero(Q).
\]
Projections lift in every matrix size by
Remark~\ref{rem:finite-control-transfer}, so $q_{*0}$ preserves
the unit, cone and $\Kzero$ scale in both directions.
The pointed ordered sequences agree with identity maps at the
endpoints.

Yet $E_A=T\oplus T$ has center $\C^2$ and $E_B$ has center $\C$.
Indeed essentiality embeds the middle algebras in $M(I)$.
Commuting with $I$ forces the multiplier coordinates to be
$(\lambda1,\mu1)$. In $E_A$ both scalars are free. In $E_B$ the
first Busby coordinate forces $a=\lambda1_D$, and the $\sigma(a)$
block in the second forces $\lambda=\mu$. This distinguishes the
algebras even without the markings.

The difference is visible over $y=[(1_D,0)]$. For a lift
$m=[P]$ over $y$, let $\Gamma_m=\{g\in\V(I):g\le m\}$.
A pair of finite ranks belongs to $\Gamma_m$ precisely when it is
bounded by the ranks of the two multiplier projections. Necessity
follows from subequivalence. Conversely choose subprojections of
these ranks in the two coordinates of $P$. They belong to the ideal. In $E_A$ the first rank is infinite and
the second is some finite $r$, giving
$\Gamma_m=\Z_+\times\{0,\ldots,r\}$. In $E_B$ both symbols are
nonzero, so $\Gamma_m=\Z_+^2$. The local index subgroup is
$\Z\oplus0$ in both cases.

For the canonical extension of a Cantor system with finitely many
minimal components, the sum of the component implementing-unitary
classes lifts to the global implementing unitary. It is nonzero
since each component class maps to the unit up to sign in the
Pimsner--Voiculescu sequence. Hence the injective index here
precludes such a realization. See also \cite[Proposition~3.7]{ENII}.
\end{remark}

\subsection{Homomorphisms and their invariant maps}
\label{subsec-homomorphism-classification}

We return to the existence assertion used in
Theorem~\ref{main-classification}. To apply
Theorem~\ref{thm:existence-full-target} at a circle stage we
must realize the prescribed odd classes by unitaries in the
corresponding corners of the target quotient $R$. For
$y=[P]\in\Sigma(R)$, with $P\in R$, put
\[
 H_R^{\mathrm u}(y)=
   \{[u+1-P]\in\Kone(R):u\in\U(PRP)\}.
\]
This subgroup depends only on $y$. If $v^*v=P$, $vv^*=P'$,
conjugation by the unitary
$\left(\begin{smallmatrix}v&1-P'\\1-P&-v^*\end{smallmatrix}\right)$
carries $\diag(u+1-P,1)$ to $\diag(vuv^*+1-P',1)$.
For $P=0$ the group is zero. When $R$ has stable rank one
we have $H_R^{\mathrm u}(y)=H_R(y)$ by stable rank one of the
corner and \cite[Theorem~2.10]{RieffelU}.

\begin{lemma}[Realizing finite circle quotient maps]
\label{lem-hom-finite-circle-quotient}
Let $C=\bigoplus_b\M_{d_b}(C(\T))$ and let $R$ be unital.
Suppose $\lambda_0:\V(C)\to\V(R)$ is a unit-preserving monoid map
and $\lambda_1:\Kone(C)\to\Kone(R)$ a group homomorphism.
For a rank-one constant projection $e_b$ of each summand assume
\[
 \lambda_1([ze_b+1-e_b])\in H_R^{\mathrm u}(\lambda_0([e_b])) .
\]
Then a unital homomorphism $\lambda:C\to R$ realizes both maps.
Matrix summands are allowed with no odd test.
\end{lemma}
\begin{proof}
Apply Lemma~\ref{af-finite-frames} on the constant matrices,
using $\sum_b d_b\lambda_0([e_b])=[1_R]$. Write $P_b$ for the
image of $e_b$. A zero $P_b$ kills the entire summand and the
test forces its odd image to vanish. Otherwise choose a unitary in
$P_bRP_b$ representing the specified class upon completion.
Use its functional calculus in this corner and transport by
the matrix units to define the summand map. These maps have
orthogonal supports summing to $1_R$. The classes $[e_b]$
generate $\V(C)$ by triviality of vector bundles over $\T$,
and the completed circle generators generate $\Kone(C)$.
\end{proof}

\Needspace{12\baselineskip}
\begin{theorem}[Classification of unital homomorphisms]
\label{thm-homomorphism-classification}
Let $(A,I),(B,J)\in\mathscr C$. Every unital morphism
$\Inv(A,I)\to\Inv(B,J)$ is induced by a unital homomorphism
$\varphi:A\to B$ carrying $I$ into $J$. Two such homomorphisms
induce the same morphism if and only if they are approximately
unitarily equivalent by unitaries in $B$.

More generally, keep $(A,I)\in\mathscr C$ and let $B$ be a
separable unital real-rank-zero algebra with an AF ideal $J$.
Put $Q=A/I$ and $R=B/J$. The approximate unitary equivalence
classes of these homomorphisms correspond bijectively to pairs
\[
 \Theta:\V(A)\to\V(B),\qquad \eta:\Kone(Q)\to\Kone(R)
\]
where $\Theta$ is a unit-preserving monoid map carrying $\V(I)$
into $\V(J)$ and $\eta$ is a group homomorphism satisfying
\[
 G(\theta_I)\partial_A=\partial_B\eta,\qquad
 \eta(H_Q(x))\subseteq H_R^{\mathrm u}(\theta_Q(x))
         \quad(x\in\Sigma(Q)).
\]
Here $\theta_I,\theta_Q$ are the endpoint maps determined by
$\Theta$ as in Remark~\ref{rem:finite-control-transfer}.
\end{theorem}
\begin{proof}
The conditions are necessary by naturality and
$H_Q^{\mathrm u}(x)=H_Q(x)$ on the native scale. For $(B,J)\in
\mathscr C$ the middle algebra has real rank zero by
Proposition~\ref{af-middle-rr0}, and $R$ has stable rank one.
Lemma~\ref{quotient-graded-range} and
Remark~\ref{rem:finite-control-transfer} then identify the stated
pairs with the morphisms of Definition~\ref{def-invariant}.
Uniqueness in both cases follows from Lemma~\ref{lem:finite-composition}.
We prove existence without cancellation in $R$. Write $\pi_B:B\to R$.

\emph{Stage maps.}
Realize $\theta_I$ by a homomorphism $\alpha:I\to J$.
Indeed, for each stage $F$ of an increasing finite-dimensional
exhaustion of $I$ choose $e\in J$ representing
$\theta_I([1_F])$ by scale preservation. The matrix-frame
construction of Lemma~\ref{af-finite-frames} realizes the stage
map with support $e$, by transporting the prescribed matrix
blocks onto $e$ in a matrix algebra over $J$. Align successive
restrictions exactly by the second part of that lemma and take
the limit. This permits kernels and degenerate maps. If $I=A$,
then $[1_B]\in\V(J)$ forces $J=B$, and AF cancellation makes
$\alpha$ unital. This settles that case.

Choose the presentation of $Q$ in
Proposition~\ref{qm-evaluation-model} and the pullbacks of
Lemma~\ref{gi-pullbacks}. For each $n$ choose
$\lambda_n:R_n\to R$ realizing
\[
 \theta_Q\V(r_n),\qquad \eta(r_n)_{*1}.
\]
Indeed $r_n$ sends each completed generator to a unitary
supported, before completion, on the image of its rank-one
projection. The hypothesis on $\Sigma(Q)$ therefore gives
exactly the test in Lemma~\ref{lem-hom-finite-circle-quotient}.
We need compatibility of the induced maps on the invariant only.

The data $\alpha,\lambda_n,\Theta_n=\Theta\V(j_n)$ satisfy
Theorem~\ref{thm:existence-full-target}. The projection identities
follow from the marked diagram, and naturality gives
\[
 \alpha_{*0}\partial_{A_n}
 =G(\theta_I)\partial_A(r_n)_{*1}
 =\partial_B\eta(r_n)_{*1}
 =\partial_B(\lambda_n)_{*1}.
\]
For fixed $n$ we thus obtain asymptotically multiplicative ucp
maps $f:A_n\to B$ eventually meeting each projection test, with
\[
 \pi_B f=\Ad(u)\lambda_n q_n
 \quad\text{for some }u\in\U(R).
\]
An inner conjugation by $v\in\U(B)$ replaces $u$ by $\pi_B(v)u$.
In particular every such map sends $I$ into $J$ exactly.
By Lemma~\ref{lem:ucp-finite-stage} we may impose finitely many
earlier tests as well. Their values agree because
$j_na_{s,n}=j_s$ and $r_n\beta_{s,n}=r_s$.

\emph{Successive comparisons.}
Choose summable positive $\varepsilon_l$ and set $n_1=1$.
For each $A_s$ fix a countable dense set and a list of matrix
projections representing $\V(A_s)$. Such a list exists by
separability and equivalence of projections at distance less
than one.

At step $l$ let $\mathcal F_l\subset A_{n_l}$ contain the images
of the first $l$ dense elements from each $A_s$, $s\le l$,
and, for $l>1$, the image of $\mathcal F_{l-1}$.
Apply Theorem~\ref{eventual-uniqueness} to this finite set with
tolerance $\varepsilon_l$. This fixes $n_{l+1}>n_l$ and the
comparison tests on $A_{n_{l+1}}$ before we choose
\[
                         f_l:A_{n_{l+1}}\to B .
\]
Choose $f_l$ by the preceding stage construction. Require the
current comparison tests and, for $l>1$, the preceding tests
after precomposition with $a_{n_l,n_{l+1}}$. Require also
$\varepsilon_l$-multiplicativity on
$a_{n_l,n_{l+1}}(\mathcal F_l)$ and the prescribed spectral-cut
classes on the images of the first $l$ listed projections from
each $A_s$, $s\le l$. All these requirements are finite.

For $l>1$, $f_{l-1}$ and $f_la_{n_l,n_{l+1}}$ on $A_{n_l}$
now meet the preceding tests with equal classes. Conjugate $f_l$
by the unitary supplied by Theorem~\ref{eventual-uniqueness}.
This preserves all its tests and gives
\[
 \|f_l a_{n_{l-1},n_{l+1}}(x)
       - f_{l-1}a_{n_{l-1},n_l}(x)\|<\varepsilon_{l-1}
        \qquad(x\in\mathcal F_{l-1}).
\]

\emph{The limit and its invariant.}
For fixed $s$ put
\[
 \varphi_s(x)=\lim_{l\to\infty} f_l a_{s,n_{l+1}}(x)
                       \qquad(x\in A_s).
\]
The comparison estimates are summable on each chosen dense set
because its elements are eventually retained at every step.
Contractivity gives convergence everywhere. The multiplicativity
tests on pairs from each dense set make $\varphi_s$ a unital
homomorphism. These maps satisfy $\varphi_t a_{s,t}=\varphi_s$
for $s\le t$, so they induce $\varphi:A\to B$ even for
noninjective systems. In particular
$\|\varphi_s(x)\|\le\lim_t\|a_{s,t}(x)\|=\|j_s(x)\|$.
We have $\varphi(I)\subseteq J$ since each $f_l(I)\subseteq J$.

For any listed projection $p$ over $A_s$, convergence holds in
its fixed matrix size. The spectral cuts eventually have class
$\Theta\V(j_s)([p])$ and converge to the image of $p$ under
$\varphi_s$. Every matrix projection over $A$ is equivalent to
one from a stage, by selfadjoint approximation, passage to a
stage with small idempotence error and a cut at $1/2$.
Thus $\V(\varphi)=\Theta$.

Write $\pi_B f_l=\Ad(u_l)\lambda_{n_{l+1}}q_{n_{l+1}}$ after
conjugation. Lifting any element of $R_s$ through $q_s$ shows that
\[
 \Ad(u_l)\lambda_{n_{l+1}}\beta_{s,n_{l+1}}
                  \longrightarrow \overline\varphi r_s
                    \qquad\text{pointwise in norm}.
\]
Each map on the left induces $\eta(r_s)_{*1}$. Apply the convergence
to matrix unitaries and use homotopy of close unitaries. This gives
$\overline\varphi_{*1}(r_s)_{*1}=\eta(r_s)_{*1}$ for every $s$.
Continuity of $\Kone$ gives $\overline\varphi_{*1}=\eta$.
\end{proof}

\begin{corollary}[Recognizing embeddings]
\label{cor-homomorphism-embedding}
The data of Theorem~\ref{thm-homomorphism-classification} are
realized by an injective homomorphism if and only if
\[
 \Theta(x)=0\quad\Longrightarrow\quad x=0
                       \qquad(x\in\Sigma(A)).
\]
In this case every realizing homomorphism is injective.
\end{corollary}
\begin{proof}
An injection preserves nonzero projections. Conversely every nonzero
kernel ideal contains a nonzero projection in $A$ by real rank zero.
Its class belongs to $\Sigma(A)$ and is killed by $\Theta$.
\end{proof}

\begin{remark}[Endpoint maps and the scope of the conclusion]
Inner corrections can change the concrete endpoint maps while
preserving the invariant. For pairs in $\mathscr C$ an invariant
isomorphism has an isomorphic realization by
Theorem~\ref{main-classification}. Surjectivity of every realization
does not follow. For instance the shift $x\mapsto 1_2\otimes x$
on the infinite tensor product of copies of $\M_2$ with zero
marked ideal has the identity invariant and proper range.
\end{remark}

We can now combine the two classification statements. When
$\Kone(B)=0$, even the odd map on the quotient is determined
by the middle monoid map.

\begin{theorem}[Classification of marked extensions and their maps]
\label{thm-marked-classification}
Let $(A,I)\in\mathscr C$. For $(B,J)\in\mathscr C$, passage to
the invariant gives a bijection from unital homomorphisms
$A\to B$ carrying $I$ into $J$, up to approximate unitary
equivalence in $B$, to unital morphisms
$\Inv(A,I)\to\Inv(B,J)$. Each invariant isomorphism is induced
by a unital isomorphism carrying $I$ onto $J$.

Let $B$ now be any separable unital RR0 algebra with an AF
ideal $J$ and $\Kone(B)=0$. Then $\varphi\mapsto\V(\varphi)$
gives a bijection from the approximate unitary equivalence classes
of unital homomorphisms $\varphi:A\to B$ with $\varphi(I)\subseteq J$
onto the set of unit-preserving monoid maps
$\Theta:\V(A)\to\V(B)$ carrying $\V(I)$ into $\V(J)$.

In particular, for pairs in $\mathscr C$ with vanishing middle
$\Kone$, every isomorphism of the triples
$(\V(A),[1_A],\V(I))$ and $(\V(B),[1_B],\V(J))$ is induced by
an isomorphism of the marked extensions.
\end{theorem}
\begin{proof}
The first paragraph follows from
Theorems~\ref{thm-homomorphism-classification} and~\ref{main-classification}.
For the second, set $Q=A/I$ and
$R=B/J$. Let $\theta_I,\theta_Q$ be the endpoint maps determined
by $\Theta$ in Remark~\ref{rem:finite-control-transfer}. We first show
\[
 G(\theta_I)\partial_A(H_Q(y))
 \subseteq \partial_B\bigl(H_R^{\mathrm u}(\theta_Q(y))\bigr)
                      \qquad(y\in\Sigma(Q)).
\]
Lift a projection of class $y$ to $P\in A$ and choose a projection
$T\in B$ with $[T]=\Theta([P])$. For $g\in H_Q(y)$ write
$\partial_A g=a-b$ with $a,b\in\V(I)$. Applying $\Theta$ to
the equality $[P]+a=[P]+b$ of
Lemma~\ref{lem-sixterm-full-support-scale} gives
\[
 [T]+\theta_I(a)=[T]+\theta_I(b).
\]
Represent $\theta_I(a),\theta_I(b)$ by orthogonal projections
$e,f$ in an auxiliary matrix block over $J$. After enlarging
that block, choose $v$ with $v^*v=T\oplus f$ and $vv^*=T\oplus e$.
The partial isometry
\[
 w=v+\bigl((1-T)\oplus(1-e-f)\bigr)
\]
has initial defect $0\oplus e$ and final defect $0\oplus f$.
Modulo $J$, both supports of $v$ are $\bar T\oplus0$, so
$\bar w=(u+1-\bar T)\oplus1$ for a unitary $u$ in the
corner $\bar T R\bar T$. Its index
is $[e]-[f]=G(\theta_I)\partial_A g$, proving the inclusion.

Exactness and $\Kone(B)=0$ make $\partial_B$ injective. The
inclusion at $[1_Q]$ therefore defines a unique homomorphism
\[
 \eta=\partial_B^{-1}G(\theta_I)\partial_A:\Kone(Q)\to\Kone(R).
\]
At every $y\in\Sigma(Q)$ the same inclusion and injectivity
give $\eta(H_Q(y))\subseteq H_R^{\mathrm u}(\theta_Q(y))$.
Theorem~\ref{thm-homomorphism-classification} gives the second
assertion.

For the last assertion apply this construction to a triple
isomorphism and its inverse. The two odd maps are inverse by uniqueness applied to the
identity monoid maps. Theorem~\ref{main-classification} realizes
the resulting invariant isomorphism.
\end{proof}

\section{Pointed range and order for stable AF ideals}
\label{sec-stable-pointed-range}

We turn from classification to the range of the invariant.
We start with a nonzero stable AF ideal and a nonzero unital
RR0 \AT{} quotient. For now we prescribe only the six-term
sequence and the middle unit, leaving the middle cone unspecified.
Theorem~\ref{thm-stable-pointed-range} gives a full realization
of every such pointed sequence and determines the cone in every
full realization. Here \emph{full} means that the Busby image of
each nonzero positive element generates the corona as a closed ideal.

For abelian groups $C,B$ and $c\in C$, write
$\operatorname{Ext}^1_{\Z}((C,c),B)$ for the group of classes of
pointed extensions
\[
 0\longrightarrow B\longrightarrow G\overset{r}{\longrightarrow}C
 \longrightarrow0,\qquad u\in G,\quad r(u)=c.
\]
Equivalences fix the endpoints and preserve $u$. Baer addition uses
the pair of distinguished lifts in the fibre product, followed by
pushout along addition on the kernels.

\begin{lemma}[Lifting pointed group extensions]
\label{lem-lift-pointed-group-extension}
For a surjection $\pi:A\to B$ of abelian groups and any $(C,c)$,
pushout gives a surjection
\[
 \pi_*:\operatorname{Ext}^1_{\Z}((C,c),A)
 \longrightarrow\operatorname{Ext}^1_{\Z}((C,c),B).
\]
\end{lemma}
\begin{proof}
The unpointed map is onto since
$\operatorname{Ext}^2_{\Z}(C,\ker\pi)=0$.
Lift the extension and identify its pushout with the given one.
The resulting map of middle groups is onto, since it is onto on the
kernels and induces the identity on $C$. Lift $u$ through this map.
\end{proof}

\Needspace{12\baselineskip}
\begin{theorem}[Stable-ideal pointed six-term range]
\label{thm-stable-pointed-range}
Let $I$ be a nonzero separable stable AF algebra and $Q$ a nonzero
separable unital RR0 \AT{} algebra. Write
\[
 A=\Kzero(I),\quad C=\Kzero(Q),\quad D=\Kone(Q),\quad c=[1_Q].
\]
Given any homomorphism $\delta:D\to A$, put $H=\operatorname{im}\delta$
and let $\pi:A\to B=A/H$ be the quotient map. For every pointed extension
\begin{equation}\label{eq-prescribed-pointed-extension}
 \xi:\quad 0\longrightarrow B\overset{j}{\longrightarrow}G
 \overset{r}{\longrightarrow}C\longrightarrow0,\qquad r(u)=c,
\end{equation}
there is a separable unital full essential extension
\begin{equation}\label{eq-realizing-stable-extension}
 e:\quad 0\longrightarrow I\overset{\iota}{\longrightarrow}E
 \overset{q}{\longrightarrow}Q\longrightarrow0
\end{equation}
with $\rr(E)=0$, index $\delta$ and an isomorphism
$\theta:\Kzero(E)\to G$ satisfying
\[
 \theta\iota_*=j\pi,\qquad r\theta=q_*,\qquad\theta([1_E])=u.
\]
Also $q_*$ identifies $\Kone(E)$ with $\ker\delta$.

In every full realization each projection class with nonzero quotient
dominates all of $\V(I)$. The middle cone and the image of the native
scale in $G$ are respectively
\[
 G^+_{\max}=j\pi(A^+)\ \cup\ r^{-1}(C^+\setminus\{0\}),
 \qquad G^+_{\max}\cap(u-G^+_{\max}).
\]
\end{theorem}

\begin{proof}
\emph{Realizing the pointed sequence.}
The algebra $Q$ is nuclear and satisfies the UCT. Since $I$ is
stable and $\Kone(I)=0$, the strong unital UCT
\cite[Remark~4.5 and Theorem~4.14]{GabeRuiz} gives
\begin{equation}\label{eq-specialized-unital-UCT}
 0\longrightarrow\operatorname{Ext}^1_{\Z}((C,c),A)
 \longrightarrow\operatorname{Ext}^{-1}_{\mathrm{us}}(Q,I)
 \overset{\gamma}{\longrightarrow}\operatorname{Hom}_{\Z}(D,A)
 \longrightarrow0.
\end{equation}
The middle group uses strong stable unitary equivalence of unital
extensions. We take $\gamma$ to be the index in
\eqref{index-convention}, reversing the sign in
\cite[(3.1)]{GabeRuiz}. This leaves the kernel identification
unchanged. The inverse on the kernel assigns to each class the
pointed $\Kzero$ sequence of the extension.

Choose $e_0$ with index $\delta$. By exactness its pointed
$\Kzero$ sequence has kernel $B$ and defines a class $\xi_0$.
By Lemma~\ref{lem-lift-pointed-group-extension} lift $\xi-\xi_0$
to a pointed class $\eta$ with kernel $A$. By
\eqref{eq-specialized-unital-UCT} realize $\eta$ by a unital
extension $f$ with zero index. Denote the two middle algebras by
$E_0,F$ and the ideal maps on $\Kzero$ by $i_0,i_f$.

The Cuntz sum formula of \cite[Proposition~3.7]{GabeRuiz} applies
because both boundary maps of $f$ vanish, even when $\delta\ne0$.
Indeed the pullback has index $(\delta,0)$ and the coordinate maps give
\begin{equation}\label{eq-pullback-K0}
 \Kzero(E_0\times_Q F)\ \cong\
 \Kzero(E_0)\times_C\Kzero(F),
\end{equation}
inducing the identity on the kernel $B\oplus A$ and quotient $C$.
The Cuntz sum has index $\delta$ and middle $\Kzero$ group
\begin{equation}\label{eq-stable-range-pushout}
 \frac{\Kzero(E_0)\times_C\Kzero(F)}
      {\{(i_0(a),-i_f(a)):a\in A\}},
 \qquad \text{pointed by the image of }([1_{E_0}],[1_F]).
\end{equation}
The induced map on kernels is $(b,a)\mapsto b+\pi(a)$.
Indeed the relations on $B\oplus A$ are exactly
$(\pi(a),-a)$ for $a\in A$. Thus the resulting class is
$\xi_0+\pi_*\eta=\xi$.

\emph{Fullness.}
Add a unital split summand by Cuntz sum. This preserves all the
pointed data by \cite[Lemma~3.3]{GabeRuiz}. In stable coordinates
$I\cong I\otimes\mathcal K(\mathcal H)$ take the split lift
$a\mapsto1\otimes\rho(a)$, where $\rho$ is an infinite amplification
of a faithful unital representation on a separable Hilbert space.
For $0\ne a\in Q_+$ a spectral subspace of $\rho(a)$ above some
$\varepsilon>0$ is infinite dimensional. For an isometry $v$ onto
it, $T=v(v^*\rho(a)v)^{-1/2}$ satisfies $T^*\rho(a)T=1$.
Compression to the split summand and then by $1\otimes T$ gives
the corona unit. Hence the sum is full and its Busby map injective.
The middle algebra is separable by separability of the endpoints,
has real rank zero by Proposition~\ref{af-middle-rr0}, and has the
asserted $\Kone$ by exactness.

\emph{Order in any full realization.}
Compare \cite[Proposition~3.13]{ERRfull} for the group order.
We prove the assertion about individual projection classes.
For a projection $P\in\M_n(E)$ with $q^{(n)}(P)\ne0$ put $J=\M_n(I)$.
View $P$ in $M(J)$ by essentiality. Its image is full in $M(J)/J$
since a nonzero diagonal entry of $q^{(n)}(P)$ has full image. Thus $P$ is full in $M(J)$,
since otherwise the quotient by the ideal it generates would be a
nonzero unital quotient of the stable algebra $J$.
Hence $1$ is subequivalent to $P^{\oplus k}$ for some $k$.
Indeed choose a row $Y$ and column $X$ with
$\|1-YP^{\oplus k}X\|<1$. Normalize the left invertible column
$P^{\oplus k}X$ to an isometry.

For $a\in A^+$ represent $ka$ by a projection in $J$ using
stability. Transport it under this subequivalence to a projection
$p\le P^{\oplus k}$ in $\M_k(J)$. Take a projection $d$ from an
approximate unit of the AF corner $PJP$ such that
$\|(1-d^{\oplus k})p\|<1$.
This is possible since $p\in\M_k(PJP)$. Polar decomposition of $d^{\oplus k}p$
gives $ka\le k[d]$ in $A$. Unperforation gives $a\le[d]$,
hence $a\le[P]$ in $\V(E)$.

Now let $r(g)\in C^+\setminus\{0\}$. Lift a projection of this class
to $P$ by Remark~\ref{rem:finite-control-transfer}. Write
$g-\theta[P]=j\pi(b-a)$ with $a,b\in A^+$. Remove a subprojection
of class $a$ from $P$ and add $b$. This gives $g$.
For any realization a projection with zero quotient group class
lies in the ideal by cancellation in $Q$. This proves both the
formula for the cone and its maximality.

Finally if $g,u-g$ are positive, choose projection classes
representing them. Their sum lies over $[1_Q]$ by cancellation and
equals $[1_E]$ by Lemma~\ref{lem-sixterm-full-support-scale}.
Thus $g$ is represented in $E$. The converse follows by taking
complements.
\end{proof}

\begin{corollary}[Finiteness and the index]
\label{cor-stable-range-finite}
For a unital extension with AF ideal $I$, stably finite quotient $Q$
and index $\delta$, one has
\[
 E\text{ is stably finite}\quad\Longleftrightarrow\quad
 \operatorname{im}\delta\cap\Kzero(I)^+=\{0\}.
\]
If $Q$ has stable rank one, these conditions are also equivalent to
finiteness of $E$, and $\sr(E)=1$ if and only if $\delta=0$.
In particular these tests in Theorem~\ref{thm-stable-pointed-range}
are independent of the pointed extension
\eqref{eq-prescribed-pointed-extension}.
\end{corollary}
\begin{proof}
The first assertion is Spielberg's criterion
\cite[Lemma~1.5]{Spielberg}. More precisely, let
$D_1$ be the image of $\U(Q)$ in $\Kone(Q)$. Then
\[
 \{[1-vv^*]:v\in E,\ v^*v=1\}
       =\delta(D_1)\cap\Kzero(I)^+.
\]
Indeed $q(v)$ is unitary and the defect has class
$-\delta[q(v)]$. Conversely, for $h\ge0$ with $\delta[w]=-h$,
$w\in\U(Q)$, lift $w$ by Lemma~\ref{af-partial-unitary-lift}
with initial and final defects $e,f$. Then $[f]=[e]+h$.
AF comparison gives $z\in I$ with $z^*z=e$ and $zz^*\le f$.
Adding $z$ to the lift gives an isometry of defect class $h$.
Nonzero ideal projections have nonzero class. Applying the formula
in every matrix size gives the stable criterion. If $\sr(Q)=1$,
then $D_1=\Kone(Q)$ by \cite[Theorem~2.10]{RieffelU},
giving the assertion about finiteness.

Still assuming $\sr(Q)=1$, if $\sr(E)=1$ then $\delta=0$ by
approximating lifts of unitaries by invertibles. Conversely assume
$\delta=0$. By openness of $q$ it suffices to approximate $x$ with
$q(x)$ invertible. Lift its polar unitary by Lemma~\ref{af-partial-unitary-lift}
and its modulus via the logarithm. Their product $y$ lifts $q(x)$.
Approximate $y^{-1}x$ by invertibles in the AF algebra $\C1+I$
and multiply by $y$.
\end{proof}

\Needspace{8\baselineskip}
\begin{remark}[Simple quotients and the limit of the classification]
\label{rem-stable-range-scope}
For simple $Q$ in Theorem~\ref{thm-stable-pointed-range} every
unital Busby map is full. The middle cone is therefore forced.
By Corollary~\ref{cor-simple-quotient-ordered-sixterm} the pointed
six-term sequence with the two endpoint orders alone classifies
these extensions and every such isomorphism is realized.

For nonsimple quotients even the pointed ordered sequence can fail
to classify full extensions by $\mathcal K$. Take $D$ and its
index-one extension from Remark~\ref{rem-sixterm-fixed-endpoint-counterexample}.
For the $2^\infty$ UHF algebra $U$ use
Theorem~\ref{thm-stable-pointed-range} with two extensions of
$\Z[1/2]$ by $\Z$, one split and one nonsplit, pointed at any lift
of $1$.

For the latter group take the direct limit of free abelian groups
with bases $e,h_n$ for $n\ge0$ and embeddings
\[
 e\mapsto e,\quad h_n\mapsto 2h_{n+1}-b_ne,\qquad
 b_{2k}=1,\quad b_{2k+1}=0.
\]
Send $h_n$ to $2^{-n}$ and $e$ to zero. The kernel is $\Z e$.
A splitting would send $2^{-n}$ to $h_n+t_ne$ with
$t_n=b_n+2t_{n+1}$. Then $3t_0\equiv-1\pmod{4^k}$ for every
$k$, an impossibility.

For each choice take the block diagonal Busby map
$(d,a)\mapsto\tau_D(d)\boxplus\tau_U(a)$ into one Calkin algebra.
It is injective and hence full by simplicity of the Calkin algebra.
Both global indices are isomorphisms. Thus the middle $\Kone$
vanishes and the quotient induces a pointed order isomorphism on
$\Kzero$. All the pointed ordered six-term data agree.

Nevertheless any isomorphism must preserve the compact ideal,
which is simple and essential, and the quotient summand $U$,
distinguished by $\Kone$. The preimage of $0\oplus U$ recovers the
chosen group extension. Indeed the second block embedding into this
preimage induces the identity on $U$ and a rank-preserving inclusion
on $\mathcal K$. Naturality identifies the short exact $\Kzero$
sequences. Splitting distinguishes the two cases.
\end{remark}

\section{Scale restrictions and pointed range}
\label{sec-nonstable-range}

Without stability the scale of the ideal can obstruct realization.
For a single circle it determines the index range.
Matrix circles also require room for the constant matrix units.
For RR0 \AT{} quotients we shall prescribe the entire pointed six-term
sequence when the AF ideal has no nonzero unital quotient.

\begin{proposition}[Multiplier obstruction]\label{prop-multiplier-range}
For any unital extension with AF ideal $I$, its index map satisfies
\[
 \operatorname{im}\partial\subseteq
 \ker\bigl(\Kzero(I)\longrightarrow \Kzero(M(I))\bigr).
\]
Every bounded trace on $I$ annihilates this image. If $I$ is unital,
the extension is the direct sum $I\oplus Q$.
\end{proposition}
\begin{proof}
The canonical map from the extension to $M(I)$ induces the Busby map
$\tau:Q\to M(I)/I$. Naturality gives
$\partial=\partial_{M(I)/I}\tau_{*1}$, and exactness gives the asserted
inclusion. The normal extension of a bounded trace to $I^{**}$ restricts
to a trace on $M(I)$, so its pairing vanishes on the kernel. If $e$ is
the unit of $I$, then $ae=ea=eae$ for every element $a$ of the middle
algebra. Thus $e$ is central and the complementary summand is $Q$.
\end{proof}

\subsection{The scale and the circle index}

Let $I$ be separable AF, $G=\Kzero(I)$ and $\Sigma=\Sigma(I)\subseteq
\V(I)=G^+$. An interval in $G^+$ is a nonempty hereditary upward
directed subset. It has an increasing cofinal sequence by countability,
and is principal if it has a largest element. Interval sums are pointwise
sums, hereditary by Riesz decomposition. Write $n\Gamma$ for the sum of
$n$ copies. For an interval $\Gamma$ put
\[
 \Gamma-a=\{b\in G^+:a+b\in\Gamma\}\quad(a\in\Gamma),\qquad
 D_\Gamma=G^+-\Gamma,
\]
where the first difference denotes a residual interval and the second
the set of actual differences. Then
\[
 \mathcal R_\Gamma
 =\{a-b:a,b\in\Gamma,\ \Gamma-a=\Gamma-b\}
 =\{x\in G:D_\Gamma+x=D_\Gamma\}.
\]
Indeed, for $x=a-b$ as on the left and $g-d\in D_\Gamma$, choose
$t\in\Gamma$ dominating $a,b,d$. Residual equality gives $t\pm x\in\Gamma$,
so $(g-d)\pm x=(g+t-d)-(t\mp x)\in D_\Gamma$. Conversely, if $x$ is
a period, write $x=a-b$ with $a\ge0$, $b\in\Gamma$. Then
$-a=-b-x\in D_\Gamma$. For $s\ge0$, $-s\in D_\Gamma$ exactly when
$s\in\Gamma$. Applying this to $a$ and to $a+g,b+g$ for $g\ge0$ gives
$a\in\Gamma$ and residual equality. Equivalently, $x$ is a period if and only if for
each $d\in\Gamma$ some $t\in\Gamma$ dominates both $d+x$ and $d-x$.

In particular $\mathcal R_\Gamma$ is a subgroup, and
\[
 \mathcal R_\Gamma\subseteq\mathcal R_{\Gamma+\Lambda},\qquad
 \mathcal R_{[0,r]+n\Gamma}=\mathcal R_{n\Gamma}=\mathcal R_\Gamma
 \quad(r\in G^+,\ n\ge1).
\]
Indeed $D_{\Gamma+\Lambda}=D_\Gamma+D_\Lambda$ and
$D_{[0,r]+\Gamma}=D_\Gamma-r$. Also $z\in D_\Gamma$ if and only if
$nz\in D_{n\Gamma}$. For the reverse implication take $t\in\Gamma$
dominating all $n$ subtracted terms. Then $n(z+t)\ge0$, so $z+t\ge0$
by unperforation. Thus any period $x$ of $D_{n\Gamma}$, by translation
there by $\pm nx$, is a period of $D_\Gamma$.

\begin{lemma}[Matching multiplier projections]
\label{lem:af-residual-scale-complements}
Projections $P,Q\in M(I)$ are equivalent in $M(I)$ if and only if
$PIP$ and $QIQ$ have the same scale in $G^+$. In particular, for
$p,q\in I$ projections, $1-p\sim1-q$ if and only if
$\Sigma-[p]=\Sigma-[q]$.
\end{lemma}
\begin{proof}
Equivalence transports the corner projections. Conversely, increasing
projection approximate units $(e_i)$ and $(f_i)$ of the two corners
converge strictly to $P,Q$. For example,
$\|(P-e_i)x\|^2=\|(P-e_i)Pxx^*P(P-e_i)\|\to0$ for $x\in I$.
Their classes are cofinal in the respective scales by projection
comparison. If these agree, pass to subsequences with
$[e_i]\le[f_i]\le[e_{i+1}]$. Cut $[f_i]-[e_i]$ out of $e_{i+1}-e_i$
to obtain $e_i\le g_i\le e_{i+1}$ of class $[f_i]$. With $g_0=f_0=0$,
AF cancellation gives partial isometries from $g_i-g_{i-1}$ to
$f_i-f_{i-1}$. They sum strictly to an equivalence since the initial
and final projections sum strictly to $P$ and $Q$.

The scale of $(1-p)I(1-p)$ is $\Sigma-[p]$. Indeed if $[p]+a=[t]$
with $t\in I$ a projection, cut out a copy of $p$ in $t$ and move it
onto $p$ by unitary conjugacy in the unitization, using AF cancellation.
The remainder represents $a$. The converse follows by adding $p$.
\end{proof}

\begin{theorem}[Circle index range]\label{thm:nonstable-circle-index-range}
Let $I$ be nonzero, nonunital and separable AF. The possible values
of $\partial[z]$ for unital essential extensions with ideal $I$ and quotient $C(\T)$ form
the group
\[
 \mathcal R_\Sigma=\mathcal R_{n\Sigma}
 =\ker\bigl(\Kzero(I)\longrightarrow\Kzero(M(I))\bigr)
 \qquad(n\ge1).
\]
The same group is obtained if essentialness is dropped.
\end{theorem}
\begin{proof}
Write $\pi:M(I)\to M(I)/I$. By Lemma~\ref{af-partial-unitary-lift}
a corona unitary lifts to a partial isometry with initial and final
defects $p,q\in I$. Its index is $[p]-[q]$ by \eqref{index-convention},
and $1-p\sim1-q$. Conversely Lemma~\ref{lem:af-residual-scale-complements}
realizes any difference with equal residual intervals in this way.
This computes the indices of ordinary unitaries. Diagonal amplification
of a projection approximate unit gives the scale $n\Sigma$ of $\M_n(I)$
by Riesz decomposition. Its corona is $\M_n(M(I)/I)$. Since
$\mathcal R_{n\Sigma}=\mathcal R_\Sigma$, matrix unitaries give no
further indices. Exactness gives the kernel formula.

A corona unitary of nonzero index has spectrum $\T$, since otherwise
it has a continuous logarithm. For zero index take nonzero increments
$d_i$ of an increasing projection approximate unit starting at zero.
The strict diagonal sum $(\lambda_i)\mapsto\sum_i\lambda_i d_i$ embeds
$\ell^\infty$ unitally in $M(I)$, with inverse image of $I$ equal to
$c_0$, as is seen by taking tail norms. Choose $\lambda_i\in\T$ visiting
each open arc infinitely often. The diagonal unitary then has full
corona spectrum and zero index. In either case functional calculus gives
an injective unital Busby map, and the pullback is separable, generated
by $I$ and a lift of $z$. Necessity follows from
Proposition~\ref{prop-multiplier-range}.
\end{proof}

\begin{remark}[Extreme scales]
For stable $I$, $\Sigma=G^+$ and $\mathcal R_\Sigma=G$.
For unital $I$ the scale is principal and $\mathcal R_\Sigma=0$.
In both cases the kernel formula holds. The circle extensions are
elementary building blocks. Their quotient precludes real rank zero.
\end{remark}

\begin{example}[A finite scale supporting nonzero index]
For $r\ge1$ and $0<L<\infty$ take
\[
 G=\Z[1/2]\oplus\Z^r,\quad G^+=\{0\}\cup\{(t,z):t>0\},\quad
 \Sigma_L=\{0\}\cup\{(t,z):0<t<L\}.
\]
This is a simple dimension group. In an interpolation problem, either
a lower bound equals an upper bound or density gives a strictly
intermediate first coordinate. The generating interval $\Sigma_L$
is nonprincipal, so the AF range theorem \cite{EHS,ElliottAF} gives
a simple nonunital example. Residual intervals agree exactly for equal
first coordinates, whence $\mathcal R_{\Sigma_L}=\{0\}\oplus\Z^r$.

Bounded traces alone do not suffice in general. Give the same group
order unit $(1,0)$ and let $A$ be the corresponding unital AF algebra.
In $A\oplus\mathcal K$ every bounded trace kills the infinitesimals of
$A$, since all their multiples lie between the two signed unit classes.
They survive in $\Kzero(M(A\oplus\mathcal K))$ by projection onto $A$.
\end{example}

\subsection{Finite circle sums with lifted matrix units}

\begin{proposition}[Frame capacity and the index]
\label{prop:matrix-circle-scale-range}
Let $I$ be nonzero, nonunital and separable AF. Fix
$B=\bigoplus_{j=1}^m\M_{n_j}(C(\T))$, $r\in\Sigma$ and $x_j\in G$.
The following are equivalent.
\begin{enumerate}
\item There is a unital essential extension with ideal $I$, quotient $B$, indices
$x_j$ on the Morita generators and a lift of the constant matrix
algebra with support $1-h$, where $h\in I$ is a projection of class $r$.
\item There are nonprincipal intervals $\Gamma_j\subseteq G^+$ with
\[
 \Sigma=[0,r]+\sum_j n_j\Gamma_j,\qquad
 x_j\in\mathcal R_{\Gamma_j}\quad(1\le j\le m).
\]
\item The scale identity in (2) holds for some nonprincipal intervals,
and $x_j\in\mathcal R_\Sigma$ for all $j$.
\end{enumerate}
For prescribed rank-one corner scales $\Gamma_j$ the exact test is (2).
The generator is $\diag(z,1,\ldots,1)$ completed by identities in the
other summands. The central circle in that block gives $n_jx_j$.
\end{proposition}

\begin{proof}
View an essential extension in $M(I)$. For a lifted frame let $P_j$
be its first diagonal projection in block $j$. Take $\Gamma_j$ to be
the scale of $P_jIP_j$ in $G^+$. Adding corresponding projection
approximate units in the equivalent corners and $h$ gives the scale
identity by Riesz decomposition. Each $P_j$ has nonzero corona image.
Its interval is therefore nonprincipal, since a largest class would
force the approximate unit eventually to be constant by cancellation.
Lift the rank-one circle unitary in the $P_j$ corner by
Lemma~\ref{af-partial-unitary-lift}. The defects belong to $P_jIP_j$.
The complement argument of Lemma~\ref{lem:af-residual-scale-complements}
inside that corner gives (2). The inclusion of periods under interval
addition gives (3).

Conversely, first fix the intervals in (2). Choose increasing cofinal
sequences $g_{j,k}\in\Gamma_j$ starting with $g_{j,0}=0$. Then
$s_k=r+\sum_j n_j g_{j,k}$ is cofinal in $\Sigma$. Interleave these
classes with a projection approximate unit of $I$ as in
Lemma~\ref{lem:af-residual-scale-complements}. After a subsequence
there are increasing projections of classes $s_k$ tending strictly
to $1$. Cut $h$ of class $r$ from the first projection. Split the
remainder and successive differences into $n_j$ copies of the
corresponding increments of $g_{j,k}$ for each $j$. AF comparison
and cancellation give matrix units on the copies, with zero allowed
for a zero increment. The sums converge strictly,
since both supports of each finite tail lie under the corresponding
tail of the total projection sum. The resulting frame has support
$1-h$ and the diagonal partial sums have classes cofinal in the
respective $\Gamma_j$. Compare the Hilbert-module isomorphism theorem
of Coward--Elliott--Ivanescu \cite[Theorem~3]{CEI}.

The proof of Theorem~\ref{thm:nonstable-circle-index-range} works
inside $P_jM(I)P_j$ with ideal $P_jIP_j$. Indeed residual equality
matches the two complementary multiplier projections by
Lemma~\ref{lem:af-residual-scale-complements} in $M(I)$, and the
implementer is supported in the corner. For zero index the diagonal
sum converges strictly there. Thus full-spectrum unitaries of indices
$x_j$ exist in the corresponding corona corners. Transport their
functional calculi by the frame and sum over $j$. This gives an
injective unital Busby map. In the pullback the lifted matrix units
are paired with the constant matrix units of $B$.

It remains to pass from (3) to (2), allowing the intervals to change.
Use $g_{j,k},s_k$ as above and put $N=\sum_j n_j$. If some $x_j\ne0$,
list the nonzero prescribed indices repeatedly, each infinitely often.
Starting at $k=0$, for the next index $x$ choose $l>k$ with
$s_l-s_k\ge\pm N^2x$ by the period criterion. At a common simplicial
stage represent $g_{j,l}-g_{j,k}$ and $x$ by vectors whose entries in
each coordinate satisfy
\[
 a_j\ge0,\qquad \sum_j n_j a_j\ge N^2|z|,
\]
where $z$ is the entry of $x$. This is possible by passage to a later
stage for finitely many inequalities. In each coordinate choose $b$
with $a_b\ge N|z|$. For every $j\ne b$ transfer $n_j|z|$ out of
$a_b$ and add $n_b|z|$ to $a_j$. The weighted sum is unchanged and
all entries are now at least $|z|$.

Map the new increments to $G$ and continue from $k=l$. Their partial
sums for each $j$ generate nonprincipal intervals, since each increment
dominates both signs of a nonzero element. The weighted sums with $r$
are the selected $s_l$, so the scale identity persists. Both signs of each prescribed
index are dominated by arbitrarily late increments in every sequence,
giving the period condition in each interval. If all indices are zero
the original intervals work.
\end{proof}

\begin{example}[A matrix-capacity obstruction]
For $I=c_0$, one has
\[
 G=\bigoplus_{n\geq1}\mathbb Z,
 \qquad
 \Sigma=\{a\in G^+:a_n\in\{0,1\}\text{ for every }n\}.
\]
There are no $r\in\Sigma$ and nonzero interval $\Gamma$ with
$[0,r]+2\Gamma=\Sigma$:
if $0\ne a\in\Gamma$, then $2a\in2\Gamma$ has a coordinate
at least two.  Accordingly the lifted-frame criterion fails for
$\M_2(C(\mathbb T))$.  In fact no unital extension of
$\M_2(C(\mathbb T))$ by $c_0$ exists, even without a lifted-frame
assumption, because its unital Busby map would send the constant
$\M_2(\mathbb C)$ unitally into the commutative corona
$\ell^\infty/c_0$.  This is an obstruction independent of
the index homomorphism.
\end{example}

\begin{remark}[Scope of the frame criterion]
Lemma~\ref{af-constant-preimage} always gives a frame for some residual
class. A unital lift requires $r=0$. Section~\ref{sec-middle-elementary-range}
keeps the intervals fixed, computes the middle projection semigroup
and also allows principal intervals for nonessential extensions.
\end{remark}

\subsection{AF ideals without nonzero unital quotients}

We return to the pointed sequence of Section~\ref{sec-stable-pointed-range}.
For AF ideals with no nonzero unital quotient the trace
obstruction of Proposition~\ref{prop-multiplier-range} is sufficient.

\begin{theorem}[Pointed six-term range]\label{prop-continuous-scale-index-range}
Let $I$ be a nonzero separable AF algebra with no nonzero unital
quotient, and $Q$ a nonzero separable unital RR0 \AT{} algebra. Put
$G=\Kzero(I)$, $C=\Kzero(Q)$ and $c=[1_Q]$. Fix a homomorphism
$\delta:\Kone(Q)\to G$, put $H=\operatorname{im}\delta$, and prescribe
a pointed abelian group extension
\[
 0\longrightarrow G/H\longrightarrow K\longrightarrow C
 \longrightarrow0,\qquad u\in K,\quad u\longmapsto c.
\]
There is a separable unital essential extension with ideal $I$, quotient
$Q$, index $\delta$ and this pointed $\Kzero$ sequence if and only if every
bounded trace on $I$ annihilates $H$, equivalently $H\subseteq
\mathcal R_\Sigma$. The middle algebra $E$ has real rank zero,
$\Kone(E)\cong\ker\delta$, and $E$ is stably finite exactly when
$H\cap G^+=\{0\}$.
\end{theorem}

\begin{proof}
Necessity follows from Proposition~\ref{prop-multiplier-range}.
We construct an ordered group lifting the given sequence, impose
the local index relations and apply the intrinsic range theorem
(Theorem~\ref{thm-intrinsic-af-at-range} below). Its proof is
independent of the present result.

\emph{Growth of ranks.}
Exhaust $I$ by increasing nonzero finite-dimensional subalgebras
$F_k$ with units $e_k$, and set $a_k=[e_k]$. For each fixed $k$ and
integer $T\ge1$, at every sufficiently late stage $m$ one has
\[
 \operatorname{rank}_v(e_m-e_k)\ge T
 \quad\text{in each block }v\text{ of }F_m
 \text{ where }\operatorname{rank}_v(e_k)>0.
\]
Indeed the projections $e_l-e_k$, $l>k$, generate $I$ as an ideal,
since otherwise $e_k$ would give a unit in the nonzero quotient.
Thus $a_k\le N(a_l-a_k)$ for some $l,N$. To see this, approximate
$e_k$ within distance less than one by a finite sum of terms
$x(e_l-e_k)y$ and compress by $e_k$. The resulting invertible corner
element factors through finitely many copies of $e_l-e_k$, giving the
comparison. Repeat from $l$ to get $T$ successive differences.
At sufficiently late stages the finitely many comparisons hold
coordinatewise, so each difference has rank at least one wherever
$e_k$ is nonzero.

\emph{Detection by traces.}
If $x\notin\mathcal R_\Sigma$, cofinality of $(a_k)$ and the period
criterion give, after changing sign, $a_k+x\not\le a_m$ for all $m$
and some fixed $k$. Enlarge $k$ so that $x$ is represented at $F_k$.
Choose $l,N$ as above. At every sufficiently late stage some block
$v$ has
\[
 x_v>\operatorname{rank}_v(e_m-e_k)
       \ge \operatorname{rank}_v(e_m)/(N+1).
\]
Here $x_v$ denotes the propagated coordinate. Normalized traces of
these blocks have a subsequence converging on each earlier stage by
a diagonal selection. The limit extends to a bounded trace on $I$
taking value at least $1/(N+1)$ on $x$. The reverse implication
follows from the multiplier obstruction and the circle theorem.

\emph{Retractions with prescribed growth.}
Suppose $H\subseteq\mathcal R_\Sigma$. By
Lemma~\ref{lem-lift-pointed-group-extension} lift the sequence to
\[
 0\longrightarrow G\longrightarrow L\overset{s}{\longrightarrow}C
 \longrightarrow0,\qquad s(\widetilde u)=c,
\]
with $(L/H,\widetilde u+H)\cong(K,u)$ over the endpoints.
List $C^+\setminus\{0\}$ as $y_1=c,y_2,\ldots$ and $H$ as
$x_1,x_2,\ldots$, allowing repetitions. Write
$C_n=\sum_{i\le n}\Z y_i$ and $P_n=s^{-1}(C_n)$.
These $C_n$ are free abelian of finite rank since $C$ is a dimension
group. We construct retractions $r_n:P_n\to G$ fixing $G$, with
$b_n=r_n(\widetilde u)$ increasing and cofinal in $\Sigma$, such that
\[
 r_{n+1}|_{P_n}-r_n=\alpha_n s,\qquad
 \alpha_n(y_i)>0,\quad \alpha_n(y_i)\ge\pm x_j
 \quad(i,j\le n).
\]

Start with $b_1=0$, possible since $c$ has infinite order. Given
$r_n$, take any retraction $t:P_{n+1}\to G$ and write
$t|_{P_n}-r_n=D s$. Choose a real functional $\lambda$ on
$C_n\otimes\mathbb R$ with $\lambda(c)=1$ and
$\mu=\min_{i\le n}\lambda(y_i)>0$. Indeed the convex hull of the
first $n$ vectors misses zero, since otherwise rationality would
give a nontrivial nonnegative integral relation in the proper cone.
Fix a basis of $C_{n+1}$. Rounding real values on this basis to the
nearest integers changes the values on $y_1,\ldots,y_n$ by at most
some integer $R\ge1$, for example the maximum of their coordinate
$\ell^1$ norms.

Take an integer $M\ge1/\mu$. Choose $k\ge n$ representing $b_n$,
$x_j$ for $j\le n$ and $D$ on a basis of $C_n$, with
$a_k\ge b_n$ and $a_k\ge b_n\pm Mx_j$ for all $j\le n$. This uses
$b_n\in\Sigma$ and the period criterion. Pass to $F_m$ where these
inequalities and $b_n\ge0$ hold coordinatewise and the rank bound
holds with $T\ge R+(R+1)/\mu$. In a block $v$ carrying $e_k$, put
$d_v=\operatorname{rank}_v(e_m)$. Extend the real functional
\[
 z\longmapsto \bigl(d_v-(b_n)_v-R\bigr)\lambda(z)-D_v(z)
\]
from $C_n\otimes\mathbb R$ to $C_{n+1}\otimes\mathbb R$ and round
on the chosen basis, obtaining $\beta_v:C_{n+1}\to\Z$. Use zero in
the other blocks, where all the data from $F_k$ vanish. Assemble these
coordinates and map to $G$ to obtain $\beta$. Put
$r_{n+1}=t+\beta s$ and $\alpha_n=D+\beta|_{C_n}$. In the chosen
representatives on each block carrying $e_k$,
\[
 \begin{split}
 \alpha_n(y_i)_v&\ge\mu\bigl(d_v-(b_n)_v-R\bigr)-R
                      \ge |(x_j)_v|+1,\\
 d_v-2R&\le (b_{n+1})_v\le d_v .
 \end{split}
\]
Indeed $d_v-(b_n)_v\ge T+M|(x_j)_v|$, and $\lambda(c)=1$.
Since $\mu\le1$, $T\ge2R$. Thus $a_n\le a_k\le b_{n+1}\le a_m$.
Some block carries $e_k$, and nonzero positive elements of
$\Kzero(F_m)$ stay nonzero in $G$. This proves the induction.

\emph{The order on the lift.}
Put
\[
 L^+=\{z\in L:s(z)\in C^+,\ r_n(z)\ge0
                      \text{ for all sufficiently large }n\}.
\]
Here $L=\bigcup_n P_n$. For a fixed positive quotient value the
retractions of a lift are eventually nondecreasing, and for value zero
they are constant. The cone is additive, proper and unperforated,
with $G$ an order ideal. It maps onto $C^+$ since one can adjust a
lift by an element of $G$ once its quotient value is listed.

The element $\widetilde u$ is an order unit. Given $z$, choose $k$
with $kc\pm s(z)\ge0$. The two sequences
$r_n(k\widetilde u\pm z)$ eventually have a common lower bound $-g$
with $g\in G^+$. Since $\Sigma$ generates $G^+$ and $(b_n)$ is
cofinal, some $d\ge1$ satisfies $db_n\ge g$ eventually. Replace $k$ by $k+d$. Also $[0,\widetilde u]\cap G^+=\Sigma$ by
cofinality. To interpolate $z_i\le w_j$ $(i,j=1,2)$, interpolate
their images in $C$ by $y$ and lift $y$ to $z$. Take $n$ so large
that all elements lie in $P_n$, the four comparisons hold under
$r_n$, and all nonzero differences $y-s(z_i),s(w_j)-y$ have been
listed. Adjust $z$ by an element of $G$ so that $r_n(z)$ interpolates
in $G$. Subsequent increments preserve these inequalities. Thus $L$
is a dimension group.

If $z\in L^+$ lies over $y_i$, fix $x_j\in H$ and take $n\ge i,j$
large enough that $r_n(z)\ge0$. Then
$r_{n+1}(z)=r_n(z)+\alpha_n(y_i)>0$ dominates $\pm x_j$.
All subsequent values dominate $r_{n+1}(z)$. Thus $z\pm x_j\in L^+$
and $z$ dominates a nonzero element of $G^+$.

\emph{Local relations and realization.}
Put $H_y=\delta(H_Q(y))$ for $y\in C^+=\V(Q)$. Then
$H_0=0$, $H_c=H$ and $H_{y+w}=H_y+H_w$. Indeed the supporting
ideals satisfy $L_{y+w}=L_y+L_w$ in the notation following
\eqref{corner-support-subgroup}. The quotient $L_w\to (L_y+L_w)/L_y$ induces a map from $\Kone(L_w)$ to
$\Kone((L_y+L_w)/L_y)$ which is surjective by stable rank one of $L_w$,
inherited from $Q$ (approximate a lift by an invertible in matrices
over the unitization). Exactness gives the asserted sum.

In $L^+$ identify two elements over the same $y$ precisely when
their difference belongs to $H_y$. Additivity of these subgroups
gives a congruence. The quotient monoid $M$ is countable and conical,
with order unit $[\widetilde u]$. Its zero fibre is the order ideal
$G^+$, and $M/G^+\cong C^+$ since any two lifts of the same value
differ by a difference of positive ideal elements. If $a\in G^+$
lies below $[\widetilde u]$, then $\widetilde u-a$ differs by an
element of $H$ from a positive lift of $c$ and hence is positive.
Thus the inherited scale is still $\Sigma$.

To refine an equality of two sums, lift the four terms to $L^+$.
The discrepancy belongs to $H_{y+w}$, where $y,w$ are the two left
quotient values. Split it in $H_y+H_w$ and correct the left terms.
They remain positive by the translation property above and $H_0=0$.
Refine in $L^+$ and descend to $M$. The stabilizer over $y$ is
exactly $H_y$ by construction, since $G=G^+-G^+$. Theorem~\ref{thm-intrinsic-af-at-range}
now realizes $M$ with the given endpoints and index.

The group completion is $L/H$, since the relations kill only elements
of $H$ and identify $\widetilde u+x$ with $\widetilde u$ for all
$x\in H$. This gives the prescribed pointed sequence. Every nonzero
projection class dominates a nonzero ideal class. As $E$ has real
rank zero, every nonzero ideal contains a nonzero projection and
therefore meets $I$. Finally exactness identifies $\Kone(E)$, and
Corollary~\ref{cor-stable-range-finite} gives the finiteness test.
\end{proof}

The same rank bound removes the frame obstruction in
Proposition~\ref{prop:matrix-circle-scale-range} for these ideals.
For $r\in\Sigma$ and $N=\sum_j n_j$, take $k$ with $a_k\ge r$.
At a later stage where $0\le r\le a_k$ holds coordinatewise and
the rank bound holds with $T=N$, round $(a_k-r)/N$ up in each
coordinate. The resulting $g\in G^+$ satisfies
$a_k\le r+Ng\le a_m$. Repeating with $k$ increasing beyond the
previous $m$ gives increasing $g$ by unperforation. They generate
a nonprincipal interval $\Gamma$ with $\Sigma=[0,r]+N\Gamma$.
Then $\mathcal R_\Gamma=\mathcal R_\Sigma$, so all blocks may use
this same interval.

In particular a nonunital nonelementary simple AF ideal with continuous
scale satisfies the hypothesis and has a faithful bounded trace.
Indeed for a nonzero projection $p$ choose an increasing approximate
unit $(u_i)$ of positive contractions witnessing continuous scale.
Fix $j$ with $u_l-u_j\precsim p$ for $l>j$ and choose $n$ with
$\|(1-e_n)u_j\|<1/4$ for the projections above. For $m>n$ take $l>j$
so large that $\|(1-u_l)e_m\|<1/4$. Then $d=e_m-e_n$ satisfies
$d(u_l-u_j)d\ge d/2$, so $d\precsim p$. A normalized trace on the
full corner $pIp$ gives a positive functional on $G$ bounded on
$\Sigma$ by this comparison. The compatible finite-stage traces
therefore give a bounded trace on $I$, faithful by simplicity. Every allowed index
then gives a stably finite middle algebra. For the index alone in this
case one can also use the corona computations and the unital existence
theorem of Gabe--Lin--Ng
\cite[Theorems~4.5, 5.7 and 5.9, Proposition~5.8]{GLN}.

\subsection{Reduction to a marked stable corner}

\begin{proposition}[Reduction of nonstable range to a marked corner]
\label{prop:nonstable-range-corner}
Let $0\to I\to E\to Q\to0$ be a unital extension with separable AF
ideal and unital RR0 \AT{} quotient. Put $J=I\otimes\mathcal K$.
There is a unital extension
$0\to J\to F\to Q\oplus\C\to0$ and a projection $p$ lifting
$(1_Q,0)$ such that
\[
 pFp\cong E,\qquad pJp\cong I,\qquad
 \Sigma(I)=\{a\in\V(J):a\le[p]\text{ in }\V(F)\}.
\]
Here $\V(I)\cong\V(J)$ by stabilization. The index maps agree under
the canonical identifications. For $E\ne0$ the new extension is
essential if and only if the original one is.
\end{proposition}
\begin{proof}
Adjoin a new unit to $E\otimes\mathcal K$ and put
\[
 p=1_E\otimes e_{11},\qquad F=J+(E\otimes e_{11})+\C(1-p).
\]
Modulo $J$ the last two summands give the orthogonal direct sum
$Q\oplus\C$, since $1-p$ maps to $1$ in the scalar quotient.
This also proves closedness. Compression gives the stated corners.
Any equivalence from an ideal projection to a subprojection of $p$
is implemented in matrices over $J$ by its initial support, so its
range is in $pJp$. This proves the scale formula. Naturality for
the corner inclusion gives the index assertion since $\Kone(\C)=0$.

For $E\ne0$, essentialness of $I$ implies that of $J$ in
$E\otimes\mathcal K$ by testing matrix entries of an annihilator.
This stabilization is nonunital and hence essential in its unitization.
Thus $J$ is essential in $F$. Conversely a nonzero annihilator of $I$
in $E$ gives one of $J$ in $F$ by tensoring with $e_{11}$.
\end{proof}

\begin{remark}
The marked interval carries information lost on passage to groups.
Under the canonical action $F\to M(J)$ the image of $p$ in $M(J)/J$ has zero $\Kzero$ class,
since in $M(J)$ its countably many orthogonal equivalent diagonal
copies sum strictly to $1$, with the tail equivalent to $1$.
Yet the interval recovers the entire AF scale. In fact if $Q\ne0$
and $\Sigma(I)\ne G^+$, no full extension as in
Theorem~\ref{thm-stable-pointed-range} can supply this marking.
A projection lifting $(1_Q,0)$ in a full extension dominates all ideal projection
classes by the comparison argument of that theorem.
\end{remark}

\begin{remark}[From elementary range to the full criterion]\label{rem-full-range-open}
The marked corner explains why one must keep track of the ideal
classes below a lift. We next compute these intervals for finite
sums of matrix circles and assemble them along a presentation of
the quotient. The resulting range criterion in
Theorem~\ref{thm-intrinsic-af-at-range} uses the index on each
quotient support. Global exactness alone does not impose this
condition.
\end{remark}

\section{The middle projection semigroup and elementary range}
\label{sec-middle-elementary-range}

Throughout this section $0\to I\to E\overset q\to B\to0$ is a
separable unital extension with $I$ AF, possibly zero, unital or
nonessential. Write $G=\Kzero(I)$, $G^+=\V(I)$, $\Sigma=\Sigma(I)$
and $\partial=\partial_E$. We first compute $\V(E)$ using an AF
subalgebra of the quotient. For finite sums of matrix circles this
gives both an explicit model and an intrinsic range criterion.

\subsection{Relative index and the AF preimage}

\begin{lemma}[Rectangular AF correction]\label{lem-rectangular-af-index}
Let $A$ be unital, $J\triangleleft A$ AF and $P,Q\in A$ projections.
If $T\in QAP$ is unitary modulo $J$ from $\overline P$ to $\overline Q$,
there is a partial isometry $v\in QAP$ with the same image and defects
\[
 e=P-v^*v\in PJP,\qquad f=Q-vv^*\in QJQ.
\]
If $[e]=[f]$ in $\Kzero(J)$, one may fill both defects without
changing the image.
\end{lemma}
\begin{proof}
This is the rectangular construction in the proof of
Lemma~\ref{af-partial-unitary-lift}. AF cancellation supplies the
last summand in $fJe$, including when both quotient supports vanish.
\end{proof}

Let $D\subseteq B$ be a unital AF subalgebra and $F=q^{-1}(D)$.
Then $F$ is AF by closure under extensions, and $\Kzero(I)\to\Kzero(F)$
is injective since $\Kone(D)=0$. For projections $P,Q$ over $F$ with
equal quotient classes in $\V(D)$ put $d(P,Q)=[P]-[Q]$ in
$G\subseteq\Kzero(F)$.

\begin{lemma}[Relative index formula]\label{lem-circle-relative-index}
Suppose $P,Q\in\M_N(F)$ have the same image $p\in\M_N(D)$.
For a unitary $w$ in $p\M_N(B)p$, lift $w$ to a partial isometry
$v\in Q\M_N(E)P$ as above. Then
\[
 [P-v^*v]-[Q-vv^*]=d(P,Q)+\partial[w+1-p].
\]
In particular $w$ lifts to an equivalence from $P$ to $Q$ exactly
when the right side vanishes.
\end{lemma}
\begin{proof}
Compressing any lift gives a rectangular lift to which
Lemma~\ref{lem-rectangular-af-index} applies. Correct $(1-Q)(1-P)$
inside $\M_N(F)$ to a partial isometry $v'$ between subprojections
of the complements. Its defect difference in $G$ is
$[1-P]-[1-Q]=-d(P,Q)$ by injectivity. The orthogonal sum $v+v'$
lifts $w+1-p$. Apply \eqref{index-convention} and fill equal defects
by the preceding lemma.
\end{proof}

\begin{theorem}[Projection classes from the AF preimage]
\label{thm-middle-circle-V}
Suppose $B$ has stable rank one and $\V(D)\to\V(B)$ is an isomorphism.
Identify the two quotient monoids and put $H_y=\partial(H_B(y))$
as in \eqref{corner-support-subgroup}. Inclusion induces a surjection
$j:\V(F)\to\V(E)$. Its only identifications are
\[
 j(s)=j(t)\quad\Longleftrightarrow\quad
 q_*s=q_*t\quad\text{and}\quad s-t\in H_{q_*s} .
\]
For every $t\in\V(F)$,
\[
 j([0,t])=[0,j(t)],\qquad
 G^+\cap[0,t]=G^+\cap[0,j(t)] .
\]
In particular $\V(E)$ has refinement and $j$ maps the native scale
onto the native scale.
\end{theorem}
\begin{proof}
Given a projection $P$ over $E$, choose a projection over $D$
equivalent to $q(P)$ and lift it to a projection $Q$ over $F$ by
Lemma~\ref{af-constant-preimage} applied to the algebra generated
by that projection and the unit. Lift the quotient equivalence by
Lemma~\ref{lem-rectangular-af-index}. With defects $e,f$ we have
$[P]=[e]+[Q-f]$ in $\V(E)$, proving surjectivity.

For two projections over $F$ with the same quotient class, align
their quotient projections by a unitary over $D$ after adjoining
zeros. AF cancellation matches the complements. The unitary lifts
over $F$ by Lemma~\ref{af-partial-unitary-lift} since $\Kone(D)=0$.
Each supported class in $H_B(y)$ is represented by a unitary in
the resulting quotient corner completed by the identity, by stable
rank one as in Section~\ref{subsec-homomorphism-classification}.
Thus Lemma~\ref{lem-circle-relative-index} gives exactly the stated
criterion, using an implementing partial isometry for necessity.
At $y=0$ it gives equality in the ideal.

For $s=[P]$ over $y$ and $h\in H_y$, lift a corresponding corner
unitary to a partial isometry in the $P$ corner. Its defects satisfy
$h=[e]-[f]$, so $s+h=[P-f]+[e]\in\V(F)$. Also $H_{y+z}=H_y+H_z$.
Indeed $L_{y+z}=L_y+L_z$, and $\Kone(L_z)\to\Kone((L_y+L_z)/L_y)$
is onto by stable rank one of $L_z$ (approximate a matrix lift in
the unitization by an invertible). Subtract a lift from $L_z$ and
use exactness for $L_y\triangleleft L_y+L_z$.

If $j(s_1)+j(s_2)=j(t)$, split $s_1+s_2-t=h_1+h_2$ with
$h_i\in H_{q_*s_i}$. Replacing $s_i$ by $s_i-h_i$ gives equality in
the AF cone, preserving both images and fixing any ideal term.
This proves both interval assertions. To refine an equality of two
sums in $\V(E)$, lift the four terms, adjust the left sum in this
way to agree with the right, refine in $\V(F)$ and descend.
\end{proof}

\begin{corollary}[A single circle]\label{cor-middle-circle-explicit}
Let $B=C(\T)$, $D=\C1$ and $H=\Z\partial[z]$. In rank-first
coordinates $\Kzero(F)=\Z\oplus G$ with unit $(1,0)$,
\[
 \V(E)=G^+\ \sqcup\
 \coprod_{k\ge1}\{(k,g+H):g\in G^+-k\Sigma\},\qquad
 [1_E]=(1,H).
\]
Addition adds ranks and offsets, reducing modulo $H$ at positive
rank. The native scale is $\Sigma\sqcup\{(1,-a+H):a\in\Sigma\}$.
\end{corollary}
\begin{proof}
Triviality of complex bundles over $\T$ identifies both quotient
monoids with $\mathbb N$. At positive rank the corner supports the
whole odd group. The AF preimage $F=I+\C1_E$ adjoins a new unit
even for unital $I$. Compare a projection of rank $k$ to $1_k$
by Lemma~\ref{lem-rectangular-af-index} inside matrices over $F$.
Its offset is the initial defect class minus the final one, the
latter in $k\Sigma$. Conversely $(1_k-p)\oplus e$ realizes every
such offset. Each projection of $F$ itself lies in $I$ or is the
complement of an ideal projection. Apply
Theorem~\ref{thm-middle-circle-V}.
\end{proof}

\subsection{Finite sums of matrix circles}

Henceforth take
\[
 B=\bigoplus_{j=1}^m\M_{n_j}(C(\T)),\quad
 D=D_0=\bigoplus_{j=1}^m\M_{n_j}(\C),\quad
 \mathbf n=(n_1,\ldots,n_m),\quad A_0=q^{-1}(D_0).
\]
Identify $\V(D_0)=\V(B)=\mathbb N^m$ by ordinary ranks, with basis
$\mathbf e_j$. Write $x_j$ for the index of $\diag(z,1,\ldots,1)$
in summand $j$, completed by identities elsewhere. Set
\[
 S(\mathbf k)=\{j:k_j>0\},\qquad H_S=\sum_{j\in S}\Z x_j,
 \qquad H_\varnothing=0,\qquad H=H_{\{1,\ldots,m\}}.
\]

\begin{lemma}[The constant frame]\label{lem-automatic-finite-residual-frame}
For $I$ AF there is a possibly nonunital section $\varphi:D_0\to A_0$
with $\varphi(1)=1-h$, $h$ a projection in $I$. For any such section
put $p_j=\varphi(e^{(j)}_{11})$, $r=[h]$, and let $\Gamma_j$ be the
scale of $p_jIp_j$ in $G^+$. Then
\begin{equation}\label{eq-intrinsic-frame-capacity}
 \Sigma=[0,r]+\sum_j n_j\Gamma_j,\qquad
 x_j\in R_{\Gamma_j}.
\end{equation}
Here $R_\Gamma=\mathcal R_\Gamma$ and $\Gamma_a=\Gamma-a$ for
$a\in\Gamma$, in the notation of Section~\ref{sec-nonstable-range}.
\end{lemma}
\begin{proof}
Apply Lemma~\ref{af-constant-preimage}. Transport projection
approximate units of the $p_jIp_j$ along the frame and sum with $h$.
The result is an approximate unit of $I$, as one sees by testing
the finitely many rows and columns. Cofinality and Riesz decomposition
give the scale formula. The $p_j$ corner has quotient $C(\T)$ and its
index maps to $x_j$ by naturality. AF comparison identifies its ideal
group with the order ideal generated by $\Gamma_j$, so residual
intervals agree. Apply Theorem~\ref{thm:nonstable-circle-index-range}
when $p_jIp_j$ is nonzero and nonunital. Otherwise $\Gamma_j$ is
principal and both the index and period group vanish.
\end{proof}

\begin{theorem}[Finite circle sums]\label{thm-middle-finite-circle-V}
Put $\Gamma_{\mathbf k}=\sum_j k_j\Gamma_j$,
$\Gamma_{\mathbf0}=\{0\}$ and $D_{\mathbf k}=G^+-\Gamma_{\mathbf k}$.
The frame gives
\[
 \Kzero(A_0)=\Z^m\oplus G,\qquad
 \V(A_0)=\{(\mathbf k,g):\mathbf k\in\mathbb N^m,\ g\in D_{\mathbf k}\},
 \qquad [1_{A_0}]=(\mathbf n,r).
\]
The middle monoid, with addition of ranks and offsets, is
\begin{equation}\label{eq-intrinsic-middle-monoid}
 \mathcal M(G,\Gamma,x)=
 \coprod_{\mathbf k\in\mathbb N^m}\{\mathbf k\}\times
       \{g+H_{S(\mathbf k)}:g\in D_{\mathbf k}\}.
\end{equation}
The maps are inclusion $a\mapsto(\mathbf0,a)$ and projection onto
the rank vector. The unit is $u=(\mathbf n,r+H)$ and the scale is
\begin{equation}\label{eq-intrinsic-middle-scale}
 \mathcal S=\{(\mathbf k,g+H_{S(\mathbf k)}):
    0\le\mathbf k\le\mathbf n,\quad
    g\in D_{\mathbf k},\quad r-g\in D_{\mathbf n-\mathbf k}\}.
\end{equation}
Membership requires a representative satisfying both offset conditions.
\end{theorem}
\begin{proof}
The section splits the group sequence with $[p_j]=(\mathbf e_j,0)$.
Use a reference sum $P_{\mathbf k}$ of $k_j$ copies of $p_j$ for
each $j$. The scale in its ideal corner is $\Gamma_{\mathbf k}$ by
the same approximate-unit argument as above. Compare any projection
of rank $\mathbf k$ to $P_{\mathbf k}$ over $A_0$ by lifting a
partial isometry over $D_0$ and applying
Lemma~\ref{lem-rectangular-af-index}. With initial and final defects
$e,f$ its class is $[e]+[P_{\mathbf k}-f]$. Conversely $f$ ranges
over the reference corner projections and $e$ can be any matrix
projection over $I$. This proves the cone formula.

A quotient projection $d\in\M_N(B)$ of rank $\mathbf k$ has corner
\[
 d\M_N(B)d\cong\bigoplus_{j\in S(\mathbf k)}\M_{k_j}(C(\T)).
\]
Each displayed summand permits arbitrary winding, and completion adds
zero winding elsewhere. Thus $\partial(H_B(\mathbf k))=H_{S(\mathbf k)}$.
Apply Theorem~\ref{thm-middle-circle-V} and take the image of the
AF unit interval.
\end{proof}

\subsection{An intrinsic elementary range theorem}
\label{subsec-intrinsic-middle-range}

Now start with arbitrary intervals $\Gamma_j\subseteq G^+$, allowing
$\{0\}$, a class $r\in\Sigma$ and indices $x_j\in G$ satisfying
\eqref{eq-intrinsic-frame-capacity}. Use the same notation for the
resulting model.

\begin{lemma}[Order and ideal intervals]
\label{lem-intrinsic-period-consistency}
Addition in \eqref{eq-intrinsic-middle-monoid} is well defined and
$D_{\mathbf k}+H_{S(\mathbf k)}=D_{\mathbf k}$. In the algebraic
preorder, writing $\bar g$ for the coset at its indicated rank,
\[
 (\mathbf k,\bar g)\le(\mathbf l,\bar f)
 \quad\Longleftrightarrow\quad
 \mathbf k\le\mathbf l,\quad
 f-g\in D_{\mathbf l-\mathbf k}+H_{S(\mathbf k)} .
\]
The quotient from the cone of pairs before taking cosets maps each
interval $[0,t]$ onto $[0,\bar t]$ and preserves the ideal elements
below $t$. In particular $\mathcal S=[0,u]$ and
$G^+\cap[0,u]=\Sigma$.
\end{lemma}
\begin{proof}
By the period calculation in Section~\ref{sec-nonstable-range},
$D_{\mathbf k}+D_{\mathbf l}=D_{\mathbf k+\mathbf l}$ and
$R_{\Gamma_j}\subseteq R_{\Gamma_{\mathbf k}}$ when $k_j>0$.
This gives the invariance. The subgroup for a sum is the sum of
the two subgroups, so addition descends. When $\mathbf k\le\mathbf l$,
a complement exists exactly when
$f-g\in D_{\mathbf l-\mathbf k}+H_{S(\mathbf l)}$.
The part from $H_{S(\mathbf l-\mathbf k)}$ is absorbed by the first
set, giving the formula. One may therefore change $g$ within its
coset to have $f-g\in D_{\mathbf l-\mathbf k}$ for the given $f$.
At rank zero no change is possible. Thus $a\in G^+$ lies below
$u$ exactly when $r-a\in D_{\mathbf n}$, or equivalently
$a\le r+b$ for some $b\in\Gamma_{\mathbf n}$. Apply
\eqref{eq-intrinsic-frame-capacity}.
\end{proof}

\begin{theorem}[Complete elementary scaled projection range]
\label{thm-intrinsic-elementary-middle-range}
Fix $I,B$ and the index values $x_j$. The scaled diagrams with these
endpoints and indices are precisely the models
\eqref{eq-intrinsic-middle-monoid}--\eqref{eq-intrinsic-middle-scale}
subject to \eqref{eq-intrinsic-frame-capacity}.

Equivalently, let $M$ be a countable conical commutative monoid with
order unit $u$, scale $[0,u]$ and order ideal $G^+$, with
$G^+\cap[0,u]=\Sigma$. Suppose $\pi:M\to\mathbb N^m$ identifies
the algebraic ideal quotient $M/G^+$ with $\mathbb N^m$ and
$\pi(u)=\mathbf n$. Such a diagram is realizable exactly when $M$
has refinement and
\[
 \{a-b:a,b\in G^+,\ v+a=v+b\}=H_{S(\pi(v))}
 \qquad(v\in M).
\]
A realizable diagram admits an essential realization exactly when
every nonzero element of $M$ dominates a nonzero ideal element.
In the model this means that every $\Gamma_j$ is nonprincipal.
\end{theorem}

\begin{proof}
\emph{Realizing the parameters.}
For $I=0$ take $E=B$. Otherwise use the projection construction of
Proposition~\ref{prop:matrix-circle-scale-range}, which needs only
the scale equality to produce the multiplier frame $(f_{ab}^{(j)})$
with residual $h$ of class $r$. For a principal interval use a
cofinal sequence eventually equal to its maximum, possibly zero.
The associated diagonal sums then terminate in $I$.

Use the full-spectrum corner unitaries of that proof on nonprincipal
blocks and the zero Busby map on principal blocks, where $x_j=0$.
The sum is unital since the omitted supports and $h$ lie in $I$.
In the pullback the pairs $(f_{ab}^{(j)},e_{ab}^{(j)})$ lift the
constants even on zero blocks, with residual $(h,0)$ and the prescribed
corner scales. For unital $I$ this gives $I\oplus B$. Apply
Theorem~\ref{thm-middle-finite-circle-V} for the diagram and
Lemma~\ref{lem-automatic-finite-residual-frame} for the converse.

\emph{Intrinsic criterion.}
In every model refinement follows from Theorem~\ref{thm-middle-circle-V}
and the realization just proved. The zero fibre is $G^+$, and two
elements have the same rank exactly when they become equal after
possibly different ideal additions, since $G=G^+-G^+$. The local
identity follows by adding ideal classes to the offset. The scale
condition is Lemma~\ref{lem-intrinsic-period-consistency}.

For sufficiency use the algebraic arguments of
Lemmas~\ref{lem-ideal-cancellation-fibers} and
\ref{lem-algebraic-residual-frame} below. They use only refinement,
the cancellative ideal and the algebraic ideal quotient, independently
of the quotient algebra and of the present theorem. Decompose
\[
 u=r+\sum_j n_j m_j,\qquad r\in G^+,\quad \pi(m_j)=\mathbf e_j .
\]
Put $\Gamma_j=G^+\cap[0,m_j]$ and $m_{\mathbf k}=\sum_jk_jm_j$.
The interval addition and stabilizer assertions of the first lemma
give $r\in\Sigma$, $\Gamma_{\mathbf k}=G^+\cap[0,m_{\mathbf k}]$
and \eqref{eq-intrinsic-frame-capacity}. Its fibre formula gives
the bijection
\[
 (\mathbf k,b-a+H_{S(\mathbf k)})\longmapsto(m_{\mathbf k}-a)+b,
 \qquad a\in\Gamma_{\mathbf k},\quad b\in G^+ .
\]
Indeed subtraction of ideal elements is unique and equality of two
such expressions is exactly the prescribed stabilizer relation.
Uniqueness of subtraction makes the map additive. It fixes the ideal,
induces the given quotient identification and carries the unit to $u$.

\emph{Essential realizability.}
For an essential ideal, a nonzero matrix projection $P$ has nonzero
ideal corner, since $P\M_N(I)P=0$ would give $P\M_N(I)=0$.
This AF corner contains a nonzero projection. Conversely if
$\Gamma_j=[0,t]$, then $D_{\mathbf e_j}=G^+-t$ and $x_j=0$.
By Lemma~\ref{lem-intrinsic-period-consistency} the nonzero class
$(\mathbf e_j,-t)$ dominates no nonzero ideal element.
If all intervals are nonprincipal, the constructed Busby map is
injective, giving essentialness.
\end{proof}

One can also prescribe the kernel of the Busby map on each block.
Write it as the functions vanishing on a closed set $K_j\subseteq\T$.
Let $P_j$ be the image of $p_j$ under the action of $E$ on $I$.
If $\Gamma_j$ is principal, an increasing projection approximate
unit of $P_jIP_j$ is eventually constant by AF cancellation. Its
strict limit $P_j$ belongs to $I$, so $K_j=\varnothing$.
Conversely a zero Busby block has $P_j\in I$, giving the maximum
$[P_j]$. For $x_j\ne0$ one must have $K_j=\T$, by the logarithm
argument in Theorem~\ref{thm:nonstable-circle-index-range}.
For a nonprincipal interval with $x_j=0$, any nonempty closed $K_j$
is possible. Take diagonal values in $K_j$ visiting each nonempty
relatively open subset infinitely often in the zero-index construction.
The corona spectrum is then $K_j$, and the matrix frame transports
the same kernel to the whole block.

For example, with $I=\mathcal K$, $B=C(\T)$ and zero index, a
full-spectrum liftable unitary and evaluation at $1$ times the
corona unit give the same diagram. In the first algebra every nonzero
ideal contains a nonzero projection by essentialness. In the second
the kernel of the multiplier action is a nonzero projectionless ideal
isomorphic to $C_0(\T\setminus\{1\})$. Thus even the unmarked middle
algebras can differ.

\begin{corollary}[Group completion and cancellation]
\label{cor-intrinsic-middle-group-completion}
In rank-first coordinates,
\[
 G(\mathcal M)=\Z^m\oplus(G/H),\qquad [u]=(\mathbf n,r+H).
\]
The monoid is cancellative exactly when every $x_j=0$.
\end{corollary}
\begin{proof}
The split group of $A_0$ is generated by the frame classes and $G$.
Passing to the middle monoid kills only differences in $H$, and
kills all of $H$ at the unit by the local identity. If $H=0$ the
monoid embeds in the displayed group. Otherwise choose $a,b\in G^+$
with $0\ne a-b\in H$. Then $u+a=u+b$ and $a\ne b$.
\end{proof}

\subsection{Changes of frame and the prescribed quotient map}

The coordinates above depend on a choice of lifts of the constant
matrix units. We describe the effect of changing these lifts and
its relation to the inner conjugacy in
Theorem~\ref{thm:existence-full-target}.

\begin{proposition}[Change of parameters]
Consider extensions $E,E'$ with the same $I,B,x_j$, using primes for
the second frame. The unit-preserving maps of the scaled diagrams
fixing both endpoints are the translations
\[
 (\mathbf k,\bar g)\longmapsto
 \left(\mathbf k,\overline{g+\sum_j k_j t_j}\right),
 \qquad t_j\in G,
\]
subject to
\[
 D_{\mathbf e_j}+t_j\subseteq D'_{\mathbf e_j},\qquad
 \Delta:=r'-r-\sum_jn_jt_j\in H .
\]
Each $t_j$ is determined modulo $\Z x_j$. These maps are injective
and are isomorphisms exactly when all inclusions are equalities.

For such a map $\Theta$ and identity endpoint maps in
Theorem~\ref{thm:existence-full-target}, the quotient conjugation
$\Ad(v):b\mapsto vbv^*$, $v\in\U(B)$, is possible exactly when
\[
            \Delta-\partial_{E'}[v]\in\sum_j n_j\Z x_j .
\]
\end{proposition}
\begin{proof}
Write $\Theta(\mathbf e_j,\bar0)=(\mathbf e_j,\bar t_j)$.
Adding $a$ to an offset $b-a$ gives the reference sum plus $b$.
Ideal additions are injective on each rank fibre, forcing the
translation. Period invariance gives the indicated inclusions from
the basis fibres. Conversely they add to the required inclusions at
all nonzero ranks. Translation is injective, surjectivity amounts
to equality on the basis fibres and $\Delta\in H$ expresses unit
preservation.

Take $C=\varphi(D_0)+\C h\subset E$. By
Theorem~\ref{thm:existence-full-target} applied with quotient map
$\Ad(v)$, we need precisely a unital homomorphism $\gamma:C\to E'$ inducing
$\Theta$ on $C$ with $q'\gamma=\Ad(v)q|_C$. The necessity proof
there applies to this particular $C$, by restricting the approximating
maps and correcting the close quotient maps by a lifted near-identity
unitary.

Given $\gamma$, lift $ve^{(j)}_{11}$ to a partial isometry $w_j$
from a subprojection of $p'_j$ to one of $\gamma(p_j)$ by
Lemma~\ref{lem-rectangular-af-index}. Write $a_j,b_j$ for its initial
and final defect classes. Since
$[\gamma(p_j)]+a_j=[p'_j]+b_j$, we have $b_j-a_j\in t_j+\Z x_j$.
The partial isometry
\[
 W=\sum_{j,i}\gamma(\varphi(e^{(j)}_{i1}))\,w_j\,
                         \varphi'(e^{(j)}_{1i})
\]
lifts $v$. Its defect classes are $r'+\sum_j n_j a_j$ and
$r+\sum_j n_j b_j$, since $[\gamma(h)]=r$. Subtraction proves
necessity.

Conversely some $v_0$ is possible by Theorem~\ref{thm:existence-full-target}.
Under the stated congruence the difference
$\partial_{E'}[v]-\partial_{E'}[v_0]$ is the index of a central
unitary $z_0=\bigoplus_j z^{l_j}1_{n_j}$, since the central circle
in block $j$ has index $n_jx_j$. Thus $vz_0^*v_0^*$ lifts to a
unitary of $E'$ by Lemma~\ref{af-partial-unitary-lift}.
Conjugate the finite-dimensional map for $v_0$ by this lift and
apply the criterion for $C$. This keeps the prescribed ideal map
in Theorem~\ref{thm:existence-full-target}.
\end{proof}

For $I=\mathcal K$ and $B=\M_2(C(\T))$ take $x_1=1$,
$\Gamma_1=\mathbb N$ and residuals $r=0$, $r'=1$.
Proposition~\ref{prop:matrix-circle-scale-range} gives essential
realizations. The diagrams agree with $t_1=0$ since $H=\Z$.
But $\Delta=1$, so precisely the unitaries with odd determinant
winding are possible. In particular the quotient conjugation
in Theorem~\ref{thm:existence-full-target} cannot in general be
omitted, even for asymptotically multiplicative lifts.

Section~\ref{sec-compatible-range-presentations} assembles the models
\eqref{eq-intrinsic-middle-monoid} over one fixed AF ideal, keeping
track of the index relations supported on each projection.

\section{Compatible presentations of the range data}
\label{sec-compatible-range-presentations}

In Sections~\ref{sec-compatible-range-presentations}--\ref{sec-intrinsic-af-at-range}
we fix a separable AF algebra $I$, possibly zero or unital, and
a nonzero separable unital \AT{} algebra $Q$ of arbitrary real
rank, unless otherwise specified. Write
\[
 G=\Kzero(I),\qquad J=G^+=\V(I),\qquad \Sigma=\Sigma(I),
 \qquad P=\V(Q).
\]
For a candidate middle monoid with refinement, additivity of
stabilizers reduces the local index condition to tests on rank-one
classes. We use these classes to assemble the elementary models
and construct an ordered cover before imposing the index relations.
Section~\ref{sec-intrinsic-af-at-range} will show how to weaken
the refinement hypothesis when testing all classes.

For a commutative monoid $M$ with order ideal $J$, put
\begin{equation}\label{eq-intrinsic-local-stabilizer}
 \operatorname{Stab}_M(m)=\{a-b:a,b\in J,\ m+a=m+b\}\subseteq G.
\end{equation}
We use the algebraic ideal quotient $M/J$. Two elements have the
same image exactly when they become equal after possibly different
additions from $J$.

\begin{proposition}[Local compatibility of an extension]
\label{prop-necessary-intrinsic-af-at-range}
Let $0\to I\to E\overset q\to Q\to0$ be a separable unital extension
with index map $\partial$. Then $M=\V(E)$ is a countable conical
refinement monoid with order unit $u=[1_E]$. Inclusion identifies
$J$ with an order ideal of $M$, and
\[
 M/J\cong P,\qquad J\cap[0,u]=\Sigma .
\]
With the corner subgroups of \eqref{corner-support-subgroup} one has
\begin{equation}\label{eq-necessary-local-stabilizer}
 \operatorname{Stab}_M(m)=\partial(H_Q(q_*m))\qquad(m\in M).
\end{equation}
\end{proposition}
\begin{proof}
Separability gives countability, since projections at distance less
than one are equivalent. Conicality and the order unit are immediate.
Ideal support and Remark~\ref{rem:finite-control-transfer} give the
ideal, quotient and scale assertions. For RR0 quotients, refinement
follows from Proposition~\ref{af-middle-rr0} and
\cite[Lemma~2.3]{AraPardo}. In general use the pullbacks of
Lemma~\ref{gi-pullbacks} along a unital circle presentation.
Theorem~\ref{thm-middle-circle-V} gives refinement at each stage.
It passes to the limit by continuity of $\V$, since any finite
equality holds at a common later stage.

For $m=[p]$ and $a=[e],b=[f]$ in $J$, compare $p\oplus f$ with
$p\oplus e$ in a common matrix algebra. Apply
Lemma~\ref{lem-circle-relative-index} with the finite-dimensional
algebra generated by the common quotient projection and the unit.
The relative difference is $b-a$. Thus the projections are equivalent
exactly when a quotient corner unitary has index $a-b$ after completion
by the identity. Stable rank one of the corner supplies representatives
of all supported classes, as in Theorem~\ref{thm-middle-circle-V}.
This proves \eqref{eq-necessary-local-stabilizer}.
\end{proof}

For an RR0 quotient, the given extension is essential precisely when
every nonzero element of $M$ dominates a nonzero element of $J$.
Necessity is the corner argument of
Theorem~\ref{thm-intrinsic-elementary-middle-range}. Conversely, a
nonzero ideal disjoint from $I$ would contain a nonzero projection
by Proposition~\ref{af-middle-rr0}. No nonzero ideal projection
could be subequivalent to it.

\subsection{Fibre coordinates and local exactness}
\label{subsec-compatible-monoid-presentation}

Now let $M$ be a countable conical refinement monoid with order
unit $u$ and order ideal $J$, with $J\cap[0,u]=\Sigma$. Let
$\pi:M\to P$ identify $M/J$ with $P$ and carry $u$ to $[1_Q]$.
For $m\in M$ write $\Gamma_m=J\cap[0,m]$.
The condition on a proposed index homomorphism $\delta:\Kone(Q)\to G$ is
\begin{equation}\label{eq-local-index-stabilizer}
 \operatorname{Stab}_M(m)=\delta(H_Q(\pi(m)))\qquad(m\in M).
\end{equation}
The next two lemmas do not assume this condition. They use only
refinement, the cancellative ideal and the algebraic quotient, with
cancellation in $P$ for the sum formula.

\begin{lemma}[Ideal cancellation and fibre coordinates]
\label{lem-ideal-cancellation-fibers}
The following statements hold.
\begin{enumerate}
\item If $a\in J$ and $v+a=w+a$, then $v=w$.
\item Each $\Gamma_m$ is a countably generated interval and
$\Gamma_{m+n}=\Gamma_m+\Gamma_n$. For $a\in\Gamma_m$ the complement
$m-a$ is unique and $\Gamma_{m-a}=\Gamma_m-a$.
\item The stabilizer is a subgroup depending only on $y=\pi(m)$.
Write it as $S_y$.
\item The fibre over $y$ consists of the expressions $(m-a)+b$ with
$a\in\Gamma_m$, $b\in J$. Two expressions agree precisely when their
offsets $b-a$ differ by an element of $S_y$.
\item $S_y\subseteq R_{\Gamma_m}$, with the notation of
Section~\ref{sec-nonstable-range}.
\item $S_{y+z}=S_y+S_z$ for $y,z\in P$.
\end{enumerate}
\end{lemma}
\begin{proof}
Refine $v+a=w+a$ as
\[
 v=p+q,\qquad a=r+s,\qquad w=p+r,\qquad a=q+s .
\]
Since $q,r,s\in J$, cancellation gives $q=r$. For $a,b\in\Gamma_m$
refine $m=a+v=b+w$. The sum of the three entries meeting the $a$
row or the $b$ column belongs to $\Gamma_m$ and dominates both.
Heredity is immediate and countability gives a cofinal sequence.
Refining an ideal subelement of $m+n$ gives the sum formula for
intervals. Cancellation gives unique subtraction and the residual
interval formula.

If $a-b=c-d$ in $G$, then $a+d=c+b$ in $J$. By (1),
$m+a=m+b$ is equivalent to $m+c=m+d$. Subgroup closure is
immediate. If $\pi(v)=\pi(m)$, write $v+i=m+j$ with $i,j\in J$.
Adding and cancelling $i,j$ shows that the stabilizers agree.
Refining the same equality gives $v=p+b$, $m=p+a$ with $a,b\in J$.
For two such expressions add $a+a'$ to both. This gives
$m+b+a'$ and $m+b'+a$, proving (4) by (1).

Refining $m+a=m+b$ gives $m=p+c=p+d$, $a=d+e$, $b=c+e$
with $c,d,e\in J$. Thus $a-b=d-c$ and
$\Gamma_m-c=\Gamma_p=\Gamma_m-d$, proving (5). In fact
\[
 S_y=\{d-c:c,d\in J,\ m=p+c=p+d\text{ for some }p\in M\},
\]
since every such equality gives $m+c=m+d$.

For (6) the inclusion $S_y+S_z\subseteq S_{y+z}$ follows by addition.
Choose lifts $m,n$ of $y,z$ and refine $m+n+a=m+n+b$ as
\[
\begin{array}{c|ccc}
 &m&n&b\\ \hline
 m&p&x&e\\
 n&w&q&f\\
 a&g&h&i
\end{array}
\qquad(e,f,g,h,i\in J).
\]
Cancellation in $P$ gives $\pi(x)=\pi(w)$, so by (4) we can write
$x=t+c$, $w=t+d$ with $c,d\in J$. Comparing the first row and
column, then the second, gives
\[
 (d+g)-(c+e)\in S_y,\qquad (c+h)-(d+f)\in S_z
\]
using (3) at $p+t$ and $q+t$. The two differences sum to $a-b$.
\end{proof}

\medskip
\noindent\textbf{Local group completions.}
For $y\in P$ let $P_y=\{z:z\le ky\text{ for some }k\ge1\}$
and $M_y=\pi^{-1}(P_y)$. By (6), $S_z\subseteq S_y$ whenever
$z\in P_y$. Consequently
\[
 \ker\bigl(G\longrightarrow G(M_y)\bigr)=S_y .
\]
Indeed $a-b$ vanishes precisely when $a+v=b+v$ for some $v\in M_y$,
and a lift of $y$ witnesses every element of $S_y$.
Thus \eqref{eq-local-index-stabilizer} is equivalent to exactness
for every $y$ of
\[
 H_Q(y)\overset{\delta}\longrightarrow G
 \longrightarrow G(M_y)\longrightarrow G(P_y)\longrightarrow0 .
\]
Exactness at the last two groups is automatic. Equal group images
of two positive elements give equal quotient classes by cancellation
in $P_y$, hence equality after ideal additions. The global sequence
is just the test at $[1_Q]$.

One can recover $M$ from the groups $G(M_y)$, the images
$G(M_y)^+$ of $M_y$, the quotient maps and the maps induced by
inclusions. The cones may define only preorders, and the induced
maps need not be injective. The fibre over $y$ maps bijectively onto
\[
 \{w\in G(M_y)^+:w\mapsto y\text{ in }G(P_y)\}.
\]
Surjectivity follows from the definition of the cone and cancellation
in $P_y$. For $m,n$ over $y$ write $m+a=n+b$ with $a,b\in J$.
Equality in $G(M_y)$ gives $a-b\in S_y$, hence $m=n$ by ideal
cancellation. Add classes over $y,z$ in $G(M_{y+z})$.
The distinguished unit then recovers the scale.

For an actual extension with RR0 quotient, let $L_y$ be the
support ideal of $y$ as in Section~2. Then
\[
 P_y=\V(L_y),\qquad M_y=\V(q^{-1}(L_y)),\qquad
 G(M_y)=\Kzero(q^{-1}(L_y)).
\]
Indeed a projection in the ideal generated by a projection $p$
is subequivalent to a finite sum of copies of $p$, by approximating
it through such a sum and taking the polar part of the compressed
factorization. The preimage assertion follows by ideal support.
The last equality follows by continuity over unital corners along
an increasing projection approximate unit, available by real rank
zero. Thus only these preimages are needed for the middle monoid.

To pass from individual fibres to an inductive system we have
to lift several decompositions at once, using a common lift
wherever the same quotient class occurs.

\begin{lemma}[Finite residual frames and their common refinements]
\label{lem-algebraic-residual-frame}
Suppose $\pi(v)=\sum_j n_jy_j$ with $n_j\ge1$. Then
$v=h+\sum_j n_jm_j$ with $h\in J$ and $\pi(m_j)=y_j$.
More generally, for finitely many decompositions
\[
 \pi(m_j)=\sum_\ell A_{\ell j}y'_\ell,\qquad A_{\ell j}\in\mathbb N,
\]
there are common lifts $m'_\ell$ of $y'_\ell$ and $h_j\in J$ with
\[
 m_j=h_j+\sum_\ell A_{\ell j}m'_\ell .
\]
Each $h_j$ may be required to dominate any prescribed finite subset
of $\Gamma_{m_j}$.
\end{lemma}
\begin{proof}
The first assertion is the one-column case. For each $j$ choose
$b_j\in\Gamma_{m_j}$ dominating the given finite set. Lift $y'_\ell$
arbitrarily to $c_\ell$ and refine
\[
 (m_j-b_j)+i_j=\sum_\ell A_{\ell j}c_\ell+a_j,
 \qquad i_j,a_j\in J .
\]
Each copy of $c_\ell$ contributes to $m_j-b_j$ its complement
of an ideal piece going to $i_j$. For each $\ell$ choose
$t_\ell\in\Gamma_{c_\ell}$ dominating all these pieces for all $j$.
Put $m'_\ell=c_\ell-t_\ell$. A copy losing $d$ contributes
$m'_\ell+(t_\ell-d)$ by ideal cancellation. Collect the ideal
remainders together with $b_j$ and the part contributed by $a_j$.
A zero column gives $h_j=m_j\in J$.
\end{proof}

\subsection{The ordered cover and the elementary models}

Fix a unital presentation
\[
 Q=\varinjlim(B_n,\beta_n),\qquad
 B_n=\bigoplus_{j=1}^{s_n}\M_{d_{n,j}}(C(\T)).
\]
Write $A_n$ for the multiplicity matrix and $A_{n,l}$ for the
product from $n$ to $l$, with $A_{n,n}=1$. Denote the limit images
of the rank-one class and Morita generator of block $j$ by
$y_{n,j}$ and $\xi_{n,j}$. Put
\[
 y_n(\mathbf k)=\sum_jk_jy_{n,j},\qquad
 x_{n,j}=\delta(\xi_{n,j}),\qquad
 H_{n,S}=\sum_{j\in S}\Z x_{n,j}.
\]
Here $S(\mathbf k)=\{j:k_j>0\}$ as in Section~\ref{sec-middle-elementary-range}.

For each rank vector $\mathbf k$ we have
\[
 H_Q(y_n(\mathbf k))
   =\bigcup_{l\ge n}\ \sum_{j\in S(A_{n,l}\mathbf k)}\Z\xi_{l,j},
 \qquad
 \delta(H_Q(y_n(\mathbf k)))
   =\bigcup_{l\ge n} H_{l,S(A_{n,l}\mathbf k)} .
\]
Indeed choose a projection of rank $\mathbf k$ over $B_n$ and
follow its images. The corners have limit the corresponding quotient
corner, by compression of approximants and the ambient limit norm
formula. Apply continuity of $\Kone$ and the corner computation in
Theorem~\ref{thm-middle-finite-circle-V}. The union is increasing,
since a degree entry vanishes wherever the multiplicity is zero.
A projection with zero limit image vanishes at a finite stage.

Representing $y,z$ at a common stage now gives
$H_Q(y+z)=H_Q(y)+H_Q(z)$ by the union of the two supports.
Thus both sides of \eqref{eq-local-index-stabilizer} depend only
on $P_y$, and it suffices to test one lift of each $y_{n,j}$.
These lifts may be taken below $u$ by
Lemma~\ref{lem-algebraic-residual-frame}. For simple $Q$ the test
at $u$ alone suffices.

\begin{theorem}[Compatible elementary presentation of the monoid]
\label{thm-compatible-elementary-monoid-presentation}
Assume \eqref{eq-local-index-stabilizer}. For the given presentation
there are $r_n\in\Sigma$, $h_{n,j}\in J$ and intervals
$\Gamma_{n,j}\subseteq J$ such that
\begin{align*}
 \Sigma&=[0,r_n]+\sum_j d_{n,j}\Gamma_{n,j},&
 x_{n,j}&\in R_{\Gamma_{n,j}},\\
 \Gamma_{n,j}&=[0,h_{n,j}]+\sum_\ell (A_n)_{\ell j}\Gamma_{n+1,\ell},&
 r_{n+1}&=r_n+\sum_j d_{n,j}h_{n,j}.
\end{align*}
The elementary models of Theorem~\ref{thm-intrinsic-elementary-middle-range}
with these data have scaled limit $(M,[0,u],u)$. Their maps fix
$J$, induce $A_n$ on quotient ranks and are given by
\[
 (\mathbf k,g+H_{n,S(\mathbf k)})\longmapsto
 (A_n\mathbf k,g+h_n(\mathbf k)+H_{n+1,S(A_n\mathbf k)}),
 \qquad h_n(\mathbf k)=\sum_jk_jh_{n,j}.
\]
At each fixed rank $\mathbf k$ the map to $M$ is onto the fibre
over $y_n(\mathbf k)$. For $\mathbf k\le\mathbf d_n$ it is also
onto the part of this fibre below $u$ from the stage unit interval.
\end{theorem}
\begin{proof}
\emph{Frames.}
First work without $\delta$. Apply
Lemma~\ref{lem-algebraic-residual-frame} to the unit decomposition
at the first stage and then recursively to the images of the
rank-one classes. This gives lifts $m_{n,j}$ of $y_{n,j}$ with
\[
 u=r_n+\sum_jd_{n,j}m_{n,j},\qquad
 m_{n,j}=h_{n,j}+\sum_\ell(A_n)_{\ell j}m_{n+1,\ell}.
\]
Here $\mathbf d_{n+1}=A_n\mathbf d_n$ gives the asserted recursion
for $r_n$. Put $\Gamma_{n,j}=\Gamma_{m_{n,j}}$. Interval addition
gives both scale identities.

\emph{Before taking cosets.}
Write $R_n(\mathbf k)=\sum_jk_jm_{n,j}$ and set
\[
 D_{n,\mathbf k}=J-\Gamma_{R_n(\mathbf k)},\qquad
 N_n^+=\{(\mathbf k,g):\mathbf k\in\mathbb N^{s_n},\
                       g\in D_{n,\mathbf k}\}.
\]
The frame equality and the translation formula of
Section~\ref{sec-nonstable-range} give the exact equality
\[
 D_{n,\mathbf k}+h_n(\mathbf k)=D_{n+1,A_n\mathbf k}.
\]
Thus the indicated maps before taking cosets preserve positivity
and the unit $(\mathbf d_n,r_n)$. Define
\[
 \rho_n(\mathbf k,b-a)=(R_n(\mathbf k)-a)+b,\qquad
 a\in\Gamma_{R_n(\mathbf k)},\quad b\in J .
\]
By Lemma~\ref{lem-ideal-cancellation-fibers} this is well defined,
onto the specified fibre at every rank, and identifies precisely
the offset differences in $S_{y_n(\mathbf k)}$ at that rank.
Adding back the subtracted ideal terms and cancelling proves
additivity and compatibility with the frame maps. Moreover
$D_{n,\mathbf k}$ is invariant under $S_{y_n(\mathbf k)}$ by
part (5) of that lemma.

For $\mathbf k\le\mathbf d_n$, lift $m\le u$ over $y_n(\mathbf k)$
and a complement to ranks $\mathbf k$ and $\mathbf d_n-\mathbf k$.
The complementary quotient class is correct by cancellation in $P$.
The sum of the offsets differs from $r_n$ by an element of
$S_{[1_Q]}$. Split this difference into the two corresponding
stabilizers by part (6) and subtract the pieces. Both lifts stay
positive, keep their images and now add to the stage unit.

\emph{Imposing the index relations.}
Now use \eqref{eq-local-index-stabilizer}. Since $\xi_{n,j}$ is
supported on $y_{n,j}$,
\[
 x_{n,j}\in S_{y_{n,j}}\subseteq R_{\Gamma_{n,j}},\qquad
 H_{n,S(\mathbf k)}\subseteq S_{y_n(\mathbf k)} .
\]
The elementary models therefore exist. The increasing support
formula makes the connecting maps well defined on cosets, and
$\rho_n$ descends to these models. The scale is the image of the
stage unit interval by Lemma~\ref{lem-intrinsic-period-consistency}.
Continuity of $\V$ now gives surjectivity onto $M$ and its scale,
since a quotient class below $[1_Q]$ and its complement can be
represented at a common stage with ranks adding to $\mathbf d_n$.

If two classes have the same image, their ranks agree at a common
later stage by continuity of $\V$. Write this rank as $\mathbf k$
at stage $n$. Their offset difference belongs to $S_{y_n(\mathbf k)}$.
It stays constant thereafter, since both offsets receive the same
translation. By the support formula it belongs to
$H_{l,S(A_{n,l}\mathbf k)}$ for some $l$. This is exactly equality
at that stage, proving injectivity.
\end{proof}

\begin{remark}[A dimension-group cover]\label{rem:cover}
Retain the cones $N_n^+$ in the preceding proof. They are dimension
cones in $N_n=\Z^{s_n}\oplus G$ with order units $(\mathbf d_n,r_n)$.
Indeed, set all indices equal to zero in
Theorems~\ref{thm-middle-finite-circle-V} and
\ref{thm-intrinsic-elementary-middle-range}. The frame scale
identity alone gives exactly these ordered groups of the AF
preimages. The same triangular maps before taking cosets give a
countable dimension group $L$ with order unit $\widetilde u$ and
an ordered exact sequence
\[
 0\longrightarrow G\longrightarrow L
   \overset{\lambda}\longrightarrow\Kzero(Q)\longrightarrow0 .
\]
This follows by taking limits of the coordinate sequences. The rank
maps are onto on positive cones, and a positive element with zero
quotient has zero rank at a later stage. The maps fix $G$, so it
retains its order and is an order ideal.

The maps $\rho_n$ induce a surjection $\rho:L^+\to M$ fixing $J$
and carrying $\widetilde u$ to $u$. For $s,t\in L^+$ over $y$,
\[
 \rho(s)=\rho(t)\quad\Longleftrightarrow\quad s-t\in S_y,
 \qquad t+S_y\subseteq L^+.
\]
Indeed the two ranks agree at a common later stage, and there both
assertions follow from the offset calculation. If $\rho(t)=v+w$,
choose lifts of $v,w$. Their sum differs from $t$ by an element of
$S_{\pi(v)}+S_{\pi(w)}$. Correct the two lifts separately as above.
An ideal term stays fixed since $S_0=0$. Thus for every $t\in L^+$
\[
 \rho([0,t])=[0,\rho(t)],\qquad J\cap[0,t]=J\cap[0,\rho(t)] .
\]
All these cover assertions are independent of the proposed index
map. The role of \eqref{eq-local-index-stabilizer} is to identify
the fibre relations with the supported index relations.
\end{remark}

\begin{example}[Global exactness and local support]
\label{ex:global-local-support}
Let $D$ be the simple unital RR0 \AT{} algebra with $\Kone(D)=\Z$
from Remark~\ref{rem-sixterm-fixed-endpoint-counterexample}.
Take $Q=D\oplus D$, $I=\mathcal K^{\oplus3}$, and in $G=\Z^3$ put
$a=e_1-e_3$, $b=e_2-e_3$. On the two odd generators prescribe
\[
 \delta_t(1,0)=a+tb,\qquad \delta_t(0,1)=b,\qquad t=0,1,2,\ldots .
\]
All these injections have image the kernel of the coordinate sum.
By Theorem~\ref{thm-stable-pointed-range} choose full essential
extensions $E_t$ with the same pointed middle group
$\Z\oplus\Kzero(Q)$, ideal map given by the coordinate sum into the
first factor, quotient map the second projection and unit
$(0,[1_Q])$. The middle cones coincide and all $E_t$ are stably
finite by Corollary~\ref{cor-stable-range-finite}. Every lift of a
nonzero quotient class dominates all of $J$.
The ordinary pointed ordered six-term sequences are isomorphic.
From $E_0$ to $E_t$ use $(s,r)\mapsto(s,r-ts)$ on $\Kone(Q)$ and
the identity elsewhere. For $t>0$ this shear does not preserve
the two quotient support subgroups.

Keep $\V(E_0)$ and replace $\delta_0$ by $\delta_t$ for $t>0$.
The global sequence remains exact, but the stabilizer over
$([1_D],0)$ is $\Z a$ instead of $\Z(a+tb)$. Thus even with all
the above ideal intervals maximal the proposed diagram fails
\eqref{eq-local-index-stabilizer}.

In fact the monoids $\V(E_t)$ are pairwise nonisomorphic even
without markings. Their atoms are precisely $e_1,e_2,e_3$, since
any nonideal class dominates $e_1$ with nonzero remainder. Hence
an isomorphism permutes the three coordinates of $J$. By
\eqref{eq-necessary-local-stabilizer} the rank-one stabilizer
subgroups are exactly $\Z(a+tb)$ and $\Z b$. The largest absolute
coordinate among their generators is $t+1$, which recovers $t$.
\end{example}

\section{Realization from the ordered AF cover}
\label{sec-compatible-range-realization}

The ordered cover of Remark~\ref{rem:cover} separates two tasks.
We first realize the cover by an AF extension. We then extend
its Busby map from the constant coefficients to $Q$, imposing
the prescribed index relations. The next lemma shows that the
first step already fixes the ideal classes below every lift.

\begin{lemma}[Ideal intervals in the cover]\label{lem:cover-intervals}
For the cover $(L,\widetilde u,\lambda,\rho)$ of Remark~\ref{rem:cover}
and $t\in L^+$,
\[
 \rho([0,t])=[0,\rho(t)],\qquad J\cap[0,t]=J\cap[0,\rho(t)] .
\]
In particular $J\cap[0,\widetilde u]=\Sigma$. For $s,t\in L^+$
over $y$, $\rho(s)=\rho(t)$ exactly when $s-t\in S_y$. The formula
\[
 \rho(s)=\rho(t)\quad\Longleftrightarrow\quad
 s-t\in\delta(H_Q(y))
\]
holds on all positive fibres if and only if
\eqref{eq-local-index-stabilizer} holds.
\end{lemma}
\begin{proof}
All but the converse follow from Remark~\ref{rem:cover}. Fix $t$
over $y$. Test the formula on $t+a,t+b$ for arbitrary $a,b\in J$.
Their differences exhaust $G$, so $S_y=\delta(H_Q(y))$.
\end{proof}

Write $\beta_{n,\infty}:B_n\to Q$ for the limit maps of a unital circle
presentation as in Section~\ref{sec-compatible-range-presentations}.
Such a presentation is obtained by compressing along the images of
a stage unit mapping to $1_Q$ and encoding matrix summands by
evaluation at $1$. Indeed the images of the stage units form an
approximate unit, and the compressed blocks are trivial bundles.
We may arrange $\beta_n(D_n)\subseteq D_{n+1}$ for the constant
matrix algebras $D_n$. At each step trivialize the images of the
minimal projections of the incoming matrix frames and transport
bases by the matrix units. This gives a unitary change of coordinates
at the new stage, with the inverse change on its outgoing map. Put
\[
 F_0=\overline{\bigcup_n \beta_{n,\infty}(D_n)}\subseteq Q .
\]
Inclusion identifies $\V(F_0)$ with $\V(Q)$, including the units,
by continuity and the stage rank isomorphisms.

\begin{proposition}[Realization of the cover]\label{prop:groupoid-cover}
Assume the monoid hypotheses of
Section~\ref{sec-compatible-range-presentations} and
\eqref{eq-local-index-stabilizer}. There is a separable unital
extension of $Q$ by $I$ with middle algebra $B$ and index $\delta$
whose AF preimage $F$ of $F_0$ realizes the ordered cover $L$.
Inclusion induces $\rho$ under the identifications
$\V(F)=L^+$ and $\V(B)\cong M$, preserving both endpoints, the
units and the native scales.

One may prescribe any unital AF extension of $F_0$ by $I$ realizing
the scaled ordered sequence of the cover. Its Busby map $\tau_0$
extends to a Busby map $\tau$ of $Q$ with
\[
 \ker\tau=\operatorname{Ideal}_Q(\ker\tau_0).
\]

If $Q$ has real rank zero, there is also a realization of the cover
using the cyclic presentation of Section~\ref{sec:groupoid-model}
by a second-countable locally compact Hausdorff principal amenable
ample groupoid with compact unit space. Its open AF reduction and
closed complementary reduction have algebras $I$ and $Q$ respectively.
\end{proposition}

\begin{proof}[Proof of the extension assertions]
The AF range and classification theorems \cite{EHS,ElliottAF}
realize $(L,L^+,\widetilde u)$ by a unital AF algebra $F$.
The order ideal $G$ has the required scale by
Lemma~\ref{lem:cover-intervals}, and the ordered quotient with
unit is $\Kzero(F_0)$. Identify the ideal and quotient by the
prescribed scaled isomorphisms. Start now with any such extension
$q_0:F\to F_0$, and put $K=\operatorname{Ideal}_Q(\ker\tau_0)$.
For $I=0$ or $I$ unital, $F=I\oplus F_0$ over the endpoints.
Here $\delta=0$ by the test at $u$ and
Lemma~\ref{lem-ideal-cancellation-fibers}(5), since a principal
interval has zero period group. Take $B=I\oplus Q$ and use the
projection calculation at the end of the proof.

\smallskip
\noindent\emph{Fixed matrix units and defects.}
Assume henceforth that $I$ is nonzero and nonunital. Choose nested
unital finite-dimensional subalgebras $F_n\subset F$ mapping onto
$\beta_{n,\infty}(D_n)$. Indeed $q_0^{-1}(\beta_{n,\infty}(D_n))$ is AF by
Lemma~\ref{af-constant-preimage}. By finite-dimensional perturbation
it has an increasing exhaustion containing the preceding algebra,
and the images exhaust the finite-dimensional quotient at a finite
step. Lift $\beta_{n,\infty}|_{D_n}$ to $\sigma_n:D_n\to F_n$ using the summand
complementary to $F_n\cap I$. At level $n+1$ projection onto this
complementary summand takes $\sigma_n(d)$ to
$\sigma_{n+1}(\beta_n(d))$. Thus the difference for a projection
$d$ is a projection in $I$. Compose $\sigma_n$ with multiplication
on $I$ to obtain $\theta_n:D_n\to M(I)$. These lifts need not
be unital. In fact $\sigma_n(1)=1-1_{F_n\cap I}$. Dots denote passage to
$M(I)/I$.

For each block $j$ put $e=e^{(j)}_{11}$, $p=\sigma_n(e)$ and
$P=P_{n,j}=\theta_n(e)$. The scale of $PIP=pIp$ is
$J\cap[0,[p]]$. Indeed a subequivalence to $p$ transports an
ideal projection to a subprojection in $pIp$. By Lemmas~\ref{lem:cover-intervals}
and \ref{lem-ideal-cancellation-fibers}(5),
\[
 x_{n,j}=\delta(\xi_{n,j})\in S_{y_{n,j}}
 \subseteq R_{J\cap[0,[p]]}.
\]
Choose fixed defects $r,s\in PIP$ with $[r]-[s]=x_{n,j}$ and
equal residual scales, taking both zero for zero index.
The scales of $(P-r)I(P-r)$ and $(P-s)I(P-s)$ are these residual
scales by AF cancellation in $PIP$. By
Lemma~\ref{lem:af-residual-scale-complements} there are partial
isometries $v=v_{n,j}$ in $PM(I)P$ with
\[
 v^*v=P-r,\qquad vv^*=P-s .
\]
When $\dot P\ne0$ we can choose $\dot v$ with spectrum $\T$ in its
corner. Nonzero index forces this by the logarithm test. For zero
index use the strict diagonal sum of phases visiting each open arc
infinitely often on the nonzero increments of a projection approximate
unit of $PIP$, as in Theorem~\ref{thm:nonstable-circle-index-range}.
There are infinitely many increments since $P\notin I$.
For $\dot P=0$ the index is zero and we can take $v=P$.

\smallskip
\noindent\emph{Lifts of circle functions.}
There is a completely positive contraction $L_v:C(\T)\to PM(I)P$
sending $1$ to $P$, $z^k$ to $v^k$ and $z^{-k}$ to $(v^*)^k$
for $k\ge1$. Indeed on slots $0,\ldots,N$ use the unitary with
block
\[
 \begin{pmatrix}v&s\\r&-v^*\end{pmatrix}
\]
in rows $0,1$ and columns $0,N$, shifting slots $1,\ldots,N-1$
forward by one. The defect identities give unitarity. A path
leaving slot zero cannot return in at most $N$ steps. Compression
to slot zero gives the stated powers through degree $N$, in both
directions. Thus on Laurent polynomials the rule is contractive
and positive at every matrix level and extends by density.

For fixed $f$, $L_v(f)$ varies strictly continuously with $v$.
More importantly, for fixed defects
\[
 L_v(fg)-L_v(f)L_v(g)\in I
 \quad\text{varies in norm when }v\text{ varies strictly}.
\]
For monomials each cancellation of opposite powers introduces a
term with a fixed factor $r$ or $s$ between bounded strictly
continuous factors. Such products are norm continuous. Uniform
approximation proves both assertions in general.

For a tuple $\mathbf v_n$ of these partial isometries set
\[
 \Phi_n(\mathbf v_n)(f)=
 \sum_{j,i,k}\theta_n(e^{(j)}_{i1})
       L_{v_{n,j}}(f^{(j)}_{ik})\theta_n(e^{(j)}_{1k}),
 \qquad f\in B_n .
\]
This is a completely positive contraction, bimodular over $D_n$,
with the same two continuity properties. Its symbol is a unital
homomorphism since $\dot\theta_n=\tau_0\beta_{n,\infty}|_{D_n}$.
With $e,P$ as above put
\[
 T_{n,j}(\mathbf v_{n+1})
    =\Phi_{n+1}(\mathbf v_{n+1})(\beta_n(ze))\in PM(I)P .
\]
Indeed its supporting constant projection is
$\theta_{n+1}(\beta_n(e))\le P$, with fixed difference in $I$.
Consequently $T=T_{n,j}$ varies strictly and $P-T^*T,P-TT^*$
vary in norm in $I$. Writing $(b_{wj})$ for the matrix of $(\beta_n)_{*1}$, we have
\[
 \partial_{M(I)/I}[\dot T+1-\dot P]
 =\sum_w b_{wj}x_{n+1,w}=x_{n,j}.
\]
Indeed $\dot T+1-\dot P$ is the next symbol applied to
$\beta_n(ze+1-e)$, and its indices on the block generators are the
chosen differences of defects. Thus the desired
compatibility of consecutive symbols amounts to
\[
 D_{n,j}'=v_{n,j}-T_{n,j}(\mathbf v_{n+1})\in I
\]
for every $j$, since the constants and these coordinates generate.

\smallskip
\noindent\emph{Extending a finite string.}
Suppose we have compatible symbols through level $N$. Choose a new
terminal tuple at $N+1$ with full spectra on all nonzero corona
corners. At level $N$, Lemma~\ref{af-literal-defects} lifts each
new $\dot T$ with the prescribed defects to $V$. We may make this
lift arbitrarily close strictly to the previous $v$. For a projection
$h$ in an increasing approximate unit of $(P-r)I(P-r)$,
Lemma~\ref{af-port} with $c=vh$, $d=Vh$ corrects $V$ on the left by a unitary fixing
$s$ and equal to $P$ modulo $I$, so that the corrected lift agrees
with $v$ on $h$. Their adjoints agree on $vhv^*$. Since $h$ and
$vhv^*$ tend strictly to the two support projections, this gives
the asserted strict approximation.

Descend through the earlier levels. At any one coordinate let
$T_i\to T$ arise from the strictly converging replacements one
level higher, and put $D=v-T\in I$, $Y_i=T_i+D$. Then
\[
 Y_i^*Y_i\longrightarrow P-r,\qquad
 Y_iY_i^*\longrightarrow P-s\quad\text{in norm}.
\]
Indeed the defects of the $T_i$ converge in norm and the mixed
terms contain the fixed ideal element $D$. Compress $Y_i$ between
$P-s$ and $P-r$. This changes it by $o(1)$ in norm since
$\|sY_i\|,\|Y_i r\|\to0$. Both squared moduli of the compression
tend to their corner units, so its polar part $v_i$ has the required
supports for large $i$ and $\|v_i-Y_i\|\to0$. Its symbol is
$\dot T_i$ by functional calculus. Zero supports give the zero
partial isometry. Hence $v_i\to v$ strictly and $v_i-T_i\to D$
in norm. Finite backward induction therefore allows arbitrarily
small strict changes of all old coordinates and arbitrarily small
norm changes of all old differences $D_{n,j}'$.

\smallskip
\noindent\emph{Convergence and the kernel.}
Start at level one with full spectra as above. On passing from
$N$ to $N+1$, make the preceding changes smaller than $2^{-N}$
using the first $N$ strict seminorms
$X\mapsto\|Xa\|+\|aX\|$ from a dense sequence in $I$
and the norm on all old differences. Bounded strict completeness
of $M(I)$ gives limits with the same supports. The norm limits of
the differences lie in $I$ and strict continuity identifies them
with the differences of the limits. The symbols therefore induce
a unital $\tau:Q\to M(I)/I$ extending $\tau_0$.

To ensure $\ker\tau=K$, impose the following additional finite
tests during the construction. At length $l$ the terminal symbol
is faithful on every block with $\dot P_{l,j}\ne0$. Every other
block has image in $K$ since its constant unit maps into
$\ker\tau_0$. Thus for $f\in B_n$, $n\le l$, the current lift
$X_l=\Phi_n(\mathbf v_n^{(l)})(f)$ satisfies
\[
 \|\dot X_l\|
  =\|\dot\Phi_l(\mathbf v_l^{(l)})(\beta_{n,l}(f))\|
  \ge\|\beta_{n,\infty}(f)+K\|,
\]
where $\beta_{n,l}$ denotes the connecting map. Take increasing
finite lists exhausting countable dense sets in all stages, testing
only stages already present. For a projection approximate unit
$(e_l)$ of $I$, choose for each test at length $l$ a contraction
$a\in I$ with
\[
 \|X_l(1-e_l)a\|\ge\|\beta_{n,\infty}(f)+K\|-2^{-l}.
\]
This is possible by the multiplier norm. At each subsequent step
$N\to N+1$ require all previously tested products to change by
less than $2^{-N}$ in norm, possible by strict continuity.
For each fixed test the limiting lift $X$ then satisfies
$\|X(1-e_l)\|\ge\|\beta_{n,\infty}(f)+K\|-3\cdot2^{-l}$ for all large $l$.
The left side tends to $\|\dot X\|$, by subtracting arbitrary
elements of $I$ for the upper bound and passing to the quotient
for the lower bound. Density and $K\subseteq\ker\tau$ give equality
of the kernels.

Take the multiplier pullback of $\tau$. It is separable by
separability of the endpoints and has the prescribed preimage $F$
by Lemma~\ref{gi-nonessential-pullback}. Its index is $\delta$ on
the stage generators, hence everywhere. Finally
Theorem~\ref{thm-middle-circle-V} applies to $F_0\subseteq Q$.
The map $\V(F)=L^+\to\V(B)$ is onto and has precisely the fibres
of $\rho$ by Lemma~\ref{lem:cover-intervals}. This gives the
claimed isomorphism with all markings.
\end{proof}

The extension part of Proposition~\ref{prop:groupoid-cover}
suffices for Theorem~\ref{thm-intrinsic-af-at-range}. The groupoid
assertion is proved separately in Section~\ref{sec:groupoid-model}.
We next give an application in which both endpoints may vary
and the connecting maps on the middle terms are given only on
projection monoids.

\begin{lemma}[Passage to a compatible limit]\label{lem:compatible-limit}
For the system in Theorem~\ref{thm-compatible-range-realization}
below with $Q\ne0$, the limit data satisfy the monoid and index
hypotheses of Proposition~\ref{prop:groupoid-cover}.
\end{lemma}
\begin{proof}
Put $M_n=\V(E_n)$ and $J_n=\V(I_n)$. By
Proposition~\ref{prop-necessary-intrinsic-af-at-range} the assertions
hold at each stage. Conicality and refinement pass to the limit since
finite equalities hold at a common later stage. The limit is countable,
$u$ is an order unit and $\Sigma_M=[0,u]$ by the same observation
applied to inequalities.

By continuity $\varinjlim J_n=\V(I)$. This monoid embeds in $M$ as
an order ideal. Indeed equality or a decomposition of ideal elements
is witnessed at a later stage, where $J_l$ is embedded and hereditary.
Testing against the unit gives $J\cap[0,u]=\Sigma(I)$, since the
native scale of an inductive limit is the union of the images of the
native scales. For this last fact approximate a projection by a
selfadjoint stage element and cut at $1/2$ once its projection error
is small at a later stage. Its image can be made less than one in norm from the
given projection. Similarly $M/J\cong\V(Q)$, since every quotient
class lifts at a stage and equality of quotient classes gives
equality after ideal additions at a common later stage.

Write $m=\eta_n(m_n)$ and $m_l$ for the successive images of $m_n$.
Put $y_l=\V(q_l)m_l$. Then
\[
 \operatorname{Stab}_M(m)
 =\bigcup_{l\ge n}(a_l)_{*0}\operatorname{Stab}_{M_l}(m_l)
 =\bigcup_{l\ge n}(a_l)_{*0}\partial_l(H_{B_l}(y_l))
 =\delta(H_Q(\rho(m))).
\]
For the first equality represent both ideal summands at a common
stage and pass to a later stage witnessing their equality after
addition of $m_l$. The second equality is the stage identity.
For the last one follow a projection representing $y_n$ along the
quotient maps. Compression of approximants and the limit norm formula
identify the limit of its corners with the limit projection's corner.
Apply continuity of $\Kone$ and index compatibility. This includes
projections vanishing in the limit.
\end{proof}

\begin{theorem}[Realization of a compatible elementary presentation]
\label{thm-compatible-range-realization}
Let
\[
 0\longrightarrow I_n\overset{\iota_n}{\longrightarrow}E_n
 \overset{q_n}{\longrightarrow}B_n\longrightarrow0
 \qquad(n\geq1)
\]
be separable unital extensions with $I_n$ AF and $B_n$ finite direct
sums of matrix algebras over $C(\T)$. Let $\alpha_n:I_n\to I_{n+1}$
be arbitrary homomorphisms and $\beta_n:B_n\to B_{n+1}$ unital
homomorphisms. Write $a_n,r_n$ for the maps to the respective limits
$I,Q$. Suppose unit-preserving monoid maps
$\Theta_n:\V(E_n)\to \V(E_{n+1})$ satisfy
\begin{align*}
 \Theta_n\V(\iota_n)&=\V(\iota_{n+1})\V(\alpha_n),\\
 \V(q_{n+1})\Theta_n&=\V(\beta_n)\V(q_n),\\
 (\alpha_n)_{*0}\partial_n&=\partial_{n+1}(\beta_n)_{*1},
\end{align*}
where $\partial_n:\Kone(B_n)\to\Kzero(I_n)$ is the index map. Put
\[
 M=\varinjlim(\V(E_n),\Theta_n),\qquad
 \Sigma_M=\bigcup_n\eta_n(\Sigma(E_n)),\qquad
 u=\eta_n([1_{E_n}]),
\]
with $\eta_n$ the canonical maps. Define
$\rho:M\to\V(Q)$ and $\delta:\Kone(Q)\to\Kzero(I)$ by
\[
 \rho\eta_n=\V(r_nq_n),\qquad
 \delta(r_n)_{*1}=(a_n)_{*0}\partial_n .
\]
There is a separable unital extension
\[
 0\longrightarrow I\overset\iota\longrightarrow E
 \overset q\longrightarrow Q\longrightarrow0
\]
with index $\delta$ and a monoid isomorphism $\Psi:M\to\V(E)$ satisfying
\begin{align*}
 \Psi(\Sigma_M)&=\Sigma(E),& \Psi(u)&=[1_E],\\
 \Psi\eta_n\V(\iota_n)&=\V(\iota)\V(a_n),& \V(q)\Psi&=\rho .
\end{align*}
The middle algebra is nuclear, $q_{*1}$ identifies $\Kone(E)$ with
$\ker\delta$, and $E$ has real rank zero precisely when $Q$ does.
No connecting homomorphisms between the $E_n$ are required.
\end{theorem}
\begin{proof}
If $Q=0$, the image of the first unit eventually has norm less
than one, so the system has a zero quotient tail. There $E_n=I_n$
and $\Theta_n=\V(\alpha_n)$. The $\alpha_n$ on this tail are unital
since they preserve the unit class and AF cancellation makes the
complement zero. Take $E=I$. Otherwise apply
Lemma~\ref{lem:compatible-limit} and the extension assertion of
Proposition~\ref{prop:groupoid-cover}, taking the inverse monoid
isomorphism as $\Psi$. Nuclearity passes to extensions. The six-term
sequence gives the assertion on $\Kone$, and
Proposition~\ref{af-middle-rr0} and passage to quotients give the
real rank assertion.
\end{proof}

\begin{remark}[An ordinary pullback presentation after realization]
Apply Lemma~\ref{gi-pullbacks} to the extension just constructed and
the original quotient presentation of $Q$. It expresses $E$ as an
ordinary inductive limit of AF-by-circle pullbacks with genuine
connecting homomorphisms and constant ideal $I$. Those pullback stages
need not coincide with the initially selected elementary models.
\end{remark}

\section{The intrinsic range theorem}
\label{sec-intrinsic-af-at-range}

We can now state the range criterion without choosing a system
of elementary models. The key point is that the local index
identity forces full refinement once equalities with an ideal
summand can be refined.

Let $I$ be a separable AF algebra and $Q$ a nonzero separable
unital \AT{} algebra of arbitrary real rank. Put $G=\Kzero(I)$,
$J=G^+$ and $\Sigma=\Sigma(I)$.

\begin{theorem}[Intrinsic range for a fixed \AT{} quotient]
\label{thm-intrinsic-af-at-range}
Let $M$ be a commutative monoid containing $J$ as an order ideal.
Assume that every equality $x+y=z+a$ with $a\in J$ admits a
refinement. Let $u\in M$ and suppose that an identification of
the algebraic ideal quotient
\[
 q:M/G^+\overset{\cong}{\longrightarrow}\V(Q)
\]
carries $u$ to $[1_Q]$. Also write $q$ for the composite map from $M$.
Suppose further that
\begin{equation}\label{eq-intrinsic-inherited-ideal-scale}
 G^+\cap[0,u]=\Sigma.
\end{equation}
For a homomorphism $\delta:\Kone(Q)\to G$ the following conditions
are equivalent.
\begin{enumerate}[label=\textup{(\roman*)}]
\item There is a separable unital extension
\[
 0\longrightarrow I\overset{\iota}{\longrightarrow}E
  \overset{\pi}{\longrightarrow}Q\longrightarrow0
\]
with index map $\delta$, and a monoid isomorphism
$\theta:\V(E)\to M$ such that
\[
 \theta\iota_*a=a\quad(a\in G^+),\qquad
 q\theta=\pi_*,\qquad
 \theta([1_E])=u.
\]
It carries the middle scale onto $[0,u]$ and the ideal scale onto
$\Sigma$.
\item The local stabilizers satisfy
\begin{equation}\label{eq-intrinsic-range-local-axiom}
 \operatorname{Stab}_M(m)=\delta(H_Q(qm))
 \qquad\text{for every }m\in M.
\end{equation}
\item The monoid $M$ has full refinement and, for one unital
circle presentation of $Q$, the sequence
\[
 H_Q(y)\overset{\delta}\longrightarrow G\longrightarrow G(M_y)
 \longrightarrow G(P_y)\longrightarrow0
\]
is exact for every image $y$ of a rank-one block class, where
$P_y=\{z\in\V(Q):z\le ky\text{ for some }k\ge1\}$ and
$M_y=q^{-1}(P_y)$.
\end{enumerate}

If $M$ has full refinement, it suffices in \textup{(ii)} to
test one lift of each rank-one block class in one unital circle
presentation of $Q$. With full refinement and simple $Q$ the
test at $u$ alone suffices.

When the equivalent conditions hold, let $K_M$ be the ideal of $Q$ generated
by the entries of all matrix projections of class $q(m)$ for which
$\Gamma_m=J\cap[0,m]$ has a largest element. In every realization
$K_M$ is the ideal generated by the projections over the Busby
kernel. It is the smallest attainable Busby kernel. An essential
realization exists precisely when each nonzero $m\in M$ dominates
a nonzero element of $J$.

If $Q$ has real rank zero, every realization has Busby kernel $K_M$
and real rank zero, and the entire marked invariant of
Definition~\ref{def-invariant} is realized.
\end{theorem}
\begin{proof}
\emph{Preliminary consequences of the hypotheses.}
A zero sum lies in the conical order ideal $J$, so $M$ is
conical. If $v+a=w+a$ with $a\in J$, refine this equality.
The off-diagonal entries belong to $J$ and are equal by
cancellation in $J$. Thus $v=w$. For fixed $m$ each $n$ in its
fibre satisfies $n+a=m+b$ for some $a,b\in J$. This pair
determines $n$. Both $J$ and $\V(Q)$ are countable, hence so
is $M$. For any $m$ lift a complement to $q(m)\le k[1_Q]$.
This gives $m+r+a=ku+b$ with $a,b\in J$. Since the AF scale
$\Sigma$ generates $J$, \eqref{eq-intrinsic-inherited-ideal-scale}
gives $b\le\ell u$ for some $\ell$. Thus $u$ is an order unit.

\emph{Full refinement under \textup{(ii)}.}
Proposition~\ref{prop-necessary-intrinsic-af-at-range} gives
(i) $\Rightarrow$ (ii). Assume (ii). The corner calculation in
Section~\ref{sec-compatible-range-presentations} gives
$H_Q(y+z)=H_Q(y)+H_Q(z)$ for arbitrary real rank.
Indeed at a common circle stage the support of the sum is
the union of the two supports, and the same holds at every
later stage. Hence \eqref{eq-intrinsic-range-local-axiom} gives
\[
 \operatorname{Stab}_M(m+n)
      =\operatorname{Stab}_M(m)+\operatorname{Stab}_M(n).
\]
This use of additivity is independent of refinement in $M$.

Let $x_1+x_2=z_1+z_2$. Refine the image of this equality in
$\V(Q)$ to a matrix $(y_{ij})$. This is possible by continuity
from circle algebras. Each row and column decomposition lifts.
Indeed if $q(x)=y+y'$ and $s,t$ lift $y,y'$, then
$x+a=s+(t+b)$ for some $a,b\in J$. Refinement splits $x$
into lifts of $y,y'$ since the pieces of $a$ have zero image.
For the two lifts $v,w$ in a cell, refine $v+a=w+b$ with
$a,b\in J$. The entry common to $v,w$ is a lift $p_{ij}$ of
$y_{ij}$, and the two remainders belong to $J$. Thus
\[
 x_i=\sum_jp_{ij}+r_i,\qquad z_j=\sum_ip_{ij}+s_j,
                 \qquad r_i,s_j\in J .
\]
The difference $\sum_i r_i-\sum_j s_j$ stabilizes $\sum_{ij}p_{ij}$.
By additivity write it as a sum of elements
$a_{ij}-b_{ij}\in\operatorname{Stab}_M(p_{ij})$.
In each cell suppress the subscripts and refine $p+a=p+b$
as a matrix with rows $(v,c)$ and $(d,h)$. Then
\[
 p=v+c=v+d,\qquad a-b=(d+h)-(c+h)=d-c,\qquad c,d,h\in J.
\]
Since $J$ embeds in $G$, we have in $J$ the equality
\[
 \sum_i\Bigl(r_i+\sum_j c_{ij}\Bigr)
      =\sum_j\Bigl(s_j+\sum_i d_{ij}\Bigr).
\]
Refine it in the AF cone to a matrix $(e_{ij})$. The row sums
of $(v_{ij}+e_{ij})$ are $x_i$ and its column sums are $z_j$,
as required.

\emph{Local tests and realization.}
We may now use Lemma~\ref{lem-ideal-cancellation-fibers}.
With full refinement, Section~\ref{sec-compatible-range-presentations}
identifies the kernel at $G$ in (iii) with the common stabilizer
$S_y$ of the lifts of $y$. The remaining exactness is automatic.
Both $S_y$ and $\delta(H_Q(y))$ add under sums and depend only
on $P_y$. Every class is a sum of images of rank-one block
classes, so (ii) and (iii) are equivalent and the stated
rank-one test suffices. For simple $Q$, every nonzero $y$ has
$P_y=\V(Q)$, giving the unit test. Finally, under (ii) take the
cover of Remark~\ref{rem:cover} and apply the extension assertion
of Proposition~\ref{prop:groupoid-cover} to obtain (i).

\emph{The Busby kernel.}
In any realization let $p$ represent $m$ in $\M_k(E)$ and let $P$
be its image in $M(\M_k(I))$ by multiplication. The scale of
$P\M_k(I)P$ is $\Gamma_m$ by ideal support. It is principal
exactly when $P\in\M_k(I)$. Indeed an increasing projection
approximate unit has cofinal classes, so if there is a largest
class these projections eventually coincide by AF cancellation.
Their strict limit is $P$. The converse follows by taking $P$
as the largest projection. Equivalently, the Busby map kills
$\pi(p)$ at matrix level. This depends only on the quotient
class, since equivalence preserves ideal membership. Every quotient
class lifts, so $K_M$ is precisely the indicated projection-generated
ideal. Proposition~\ref{prop:groupoid-cover} attains it since
$\ker\tau_0$ is an AF ideal and hence generated by its projections.

A nonzero $m$ with $\Gamma_m=\{0\}$ has nonzero quotient and forces
$K_M\ne0$. Conversely if $K_M\ne0$, take $m$ over a nonzero class
with largest ideal subelement $a$. Then $m-a$ is nonzero and
$\Gamma_{m-a}=\{0\}$ by Lemma~\ref{lem-ideal-cancellation-fibers}(2).
This proves the essentialness criterion since the ideal is essential
exactly when the Busby map is injective. For RR0 $Q$ all its ideals
are generated by projections. Apply Proposition~\ref{af-middle-rr0}
to finish.
\end{proof}

\begin{corollary}[Global exactness and the native scale obstruction]
\label{cor-intrinsic-range-global-exactness}
Under the hypotheses and local identity of
Theorem~\ref{thm-intrinsic-af-at-range}, the sequence
\begin{equation}\label{eq-intrinsic-range-group-exactness}
 \Kone(Q)\overset{\delta}{\longrightarrow}G
 \longrightarrow G(M)\longrightarrow \Kzero(Q)\longrightarrow0
\end{equation}
is exact. Writing $i:G\to G(M)$ for the inclusion-induced map and
$G(M)^+$ for the image of $M$, we have
\begin{equation}\label{eq-intrinsic-range-scale-obstruction}
 \operatorname{im}\delta\subseteq\mathcal R_\Sigma,\qquad
 \Sigma=\{a\in G^+:[u]-i(a)\in G(M)^+\}.
\end{equation}
These statements hold before analytic realization.
\end{corollary}
\begin{proof}
The local identity gives full refinement by the algebraic part
of the preceding proof. Take $y=[1_Q]$ in the local exact
sequence of Section~\ref{subsec-compatible-monoid-presentation}. Its support group is
$\Kone(Q)$ and $M_y=M$. Now
$\operatorname{im}\delta=S_y\subseteq\mathcal R_{\Gamma_u}$
by Lemma~\ref{lem-ideal-cancellation-fibers}(5), with
$\Gamma_u=\Sigma$. If $[u]-i(a)=[m]$, cancellation in $\V(Q)$
gives $q(m)=y$. Then $m+a$ and $u$ have the same class in $G(M_y)$
and belong to the same fibre. Local reconstruction in
Section~\ref{sec-compatible-range-presentations} gives $m+a=u$.
The reverse inclusion follows by taking a complement in $u$.
\end{proof}

\begin{remark}[Scope of the quotient data]
Outside real rank zero we fix $Q$ itself, and the actual Busby
kernel can vary. Take $I=\mathcal K$ and $Q=C(\T)$. For every
nonempty closed $X\subseteq\T$ take a diagonal unitary with entries
in $X$ meeting every nonempty relatively open set infinitely often.
Sending $z$ to its Calkin image gives kernel
$\{f:f|_X=0\}$ by the diagonal tail norm formula. All these maps
have zero index and agree on the constants. Hence by
Theorem~\ref{thm-middle-circle-V} they give the same marked scaled
diagram, with $K_M=0$. Only $X=\T$ gives an essential realization.

For RR0 quotients one can start with a realizable graded dimension
range and choose $Q$ by Elliott's classification. In both
settings the local support tests are indispensable, as the example
at the end of Section~\ref{sec-compatible-range-presentations} shows.
\end{remark}

\section{Ample groupoid models}
\label{sec:groupoid-model}

We return to RR0 quotients. A single construction gives the
groupoid realization in Proposition~\ref{prop:groupoid-cover}
and the model of Theorem~\ref{thm:groupoid-realization}. We first
model $Q$ by cycles, then lift the constant matrices through an
AF extension and the circle coordinates by bisections with
prescribed defects. Only the final identification with a given
extension uses marked classification.

As in Putnam's construction \cite{PutnamGroupoid}, the groupoid
contains an open AF subrelation. In our setting we must also
realize the signed windings on every quotient ideal. A single choice of multiplicities ensures both
real rank zero and the existence of a clopen colouring for each
compact set of arrows.

\subsection{The cyclic quotient presentation}\label{grp:sec:quotient}

Let $Q$ be nonzero, separable, unital and \AT{} of real rank zero.
Take a unital circle presentation as in
Section~\ref{sec-compatible-range-realization}, with blocks
\[
 Q_n=\bigoplus_{v\in V_n}\M_{d_{n,v}}(C(\T)).
\]
For a source block and a target block, write $m$ for the rank of
the image of a constant rank-one atom and $b$ for the winding of
the determinant of the image of its circle coordinate in that
corner. Put $b=0$ when $m=0$. These are the corresponding entries
of the $\Kzero$ and $\Kone$ matrices.

After telescoping replace each route with $m>0$ by
$(f_{ij})\mapsto(f_{ij}(U_{m,b}))$, using
\begin{equation}\label{grp:eq:cycle}
 U_{m,b}(z)e_j=
 \begin{cases}
 e_{j+1},&0\le j<m-1,\\
 z^be_0,&j=m-1 .
 \end{cases}
\end{equation}
Use standard coordinate blocks, also when $b=0$. The determinant
is $(-1)^{m-1}z^b$. These maps preserve partial monomial matrices,
meaning matrices with at most one nonzero entry in each row and
column, each such entry a power of $z$ with coefficient one.

\smallskip
\noindent\emph{One choice of telescope.}
Having chosen the replacement through $Q_n$, let $L_n\ge1$ bound
the absolute exponents of all entries of the images in $Q_n$ of
the first rank-one coordinates $ze_{11}^{(v)}$ from stages $s\le n$.
There are finitely many. Choose the next original stage so that
\[
 b\ne0\quad\Longrightarrow\quad m\ge(n+1)L_n
\]
on every route, by Lemma~\ref{lem:qmod-large-multiplicities}.
Write $\beta_{s,n}$ for the replacement maps. Every earlier
partial monomial with exponents bounded in absolute value by $k$
has exponents bounded by $kL_n$ in $Q_n$, by taking powers in the
appropriate corners and transporting by constant matrix units.

Consider the image of one earlier first coordinate on its support.
It is a permutation of slots with monomial entries. On a route
$(m,b)$ out of $Q_n$, a step with exponent $a$ moves the new copy
index by $a$ modulo $m$. Thus on a cycle of length $r$ in $Q_{n+1}$
the successive old exponents $a_i$ satisfy $\sum_i a_i=mq$.
The cycle product is $z^{bq}$ since $U_{m,b}^m=z^b1$.
For $b\ne0$ and $r\le n$ we have $|\sum_i a_i|\le nL_n<m$.
Consequently every cycle with nonconstant product has length at
least $n+1$.

On a cycle the spectrum is the grid of $r$th roots of its product.
Between any two fibres the grids are identical or can be matched
within angular distance $\pi/(n+1)$. Match eigenbases in the first
corner and transport by the constant matrix units. For every finite
$\mathcal F\subset Q_s$, $s\le n$, this gives
\[
 \omega_{Q_{n+1}}(\beta_{s,n+1}(\mathcal F))
 \le \Omega_{\mathcal F}\left(2\sin\frac{\pi}{2(n+1)}\right).
\]
Apply Lemma~\ref{lem:qmod-selfadjoint} to selfadjoint singletons.
The new limit has real rank zero. The multiplicity and degree
matrices are unchanged. The identification argument of
Proposition~\ref{prop:qmod-replacement}, using
\eqref{eq:qmod-graded-cone} and
Proposition~\ref{elliott-quotient-realization}, therefore identifies
the new limit with $Q$ by the prescribed graded isomorphism.

Write \(F_0\subseteq Q\) for the limit of the constant full matrix subalgebras and
\(D_0\subseteq F_0\) for the limit of their diagonals. We may delete any stage
vertex whose unit has zero image in \(Q\), together with its unused coordinates. A
dead vertex has no route to a live vertex, and the constant matrix algebras on the
remaining vertices embed in \(F_0\). The resulting circle connecting maps may have
kernels. Write \(X=\widehat D_0\).

\smallskip
\noindent\emph{Boundary germs.}
Partial monomial matrices form an inverse semigroup at each
stage. Their limit elements normalize $D_0$, inducing partial
homeomorphisms on $X$. Off-diagonal entries stay off the diagonal.
A diagonal term $z^k$ on a matrix atom acts as the $k$th power
of the first coordinate transported to that atom. For $0<|k|\le n$
a fixed slot at level $n+1$ belongs to a cycle of length dividing
$|k|$. Its cycle product is one, so the diagonal entry there is
one. Thus each fixed partial monomial eventually has only zeros
and ones on the diagonal. If it fixes a point of $X$, at a
sufficiently late stage it restricts to the literal identity
matrix on the cylinder of that point.

Take \(R\) to be the groupoid of germs on \(X\) of these partial homeomorphisms
and their clopen restrictions. The preceding fixed-point test makes \(R\)
principal. The source and range map into \(X\times X\) is injective and
continuous, so \(R\) is Hausdorff. Its cylinder charts form a countable
compact-open bisection basis. Within each stage the bisection indicators for the
constant matrix units and for the rank-one coordinate define a representation of
the matrix-circle block, using the universal property of the circle unitary. At
the next stage formula~\eqref{grp:eq:cycle} is the exact bisection identity for
its image, so these representations give a homomorphism \(Q\to\Cr(R)\). It is onto
because the bisection indicators span a dense algebra. Its restriction to \(D_0\)
identifies \(D_0\) with \(C(X)\). A nonzero kernel would contain a nonzero
projection by real rank zero. Every projection in \(Q\) is equivalent to one from
a finite-stage constant diagonal, by projection approximation and triviality of
bundles over the circle. Hence the kernel is zero. Amenability follows from
nuclearity and \cite[Theorem~5.4]{Takeishi}. At each level the
constant matrix units give a compact open equivalence relation,
with one arrow between corresponding points in any two slots of a
block. Their increasing union is a wide open AF subgroupoid
$R_0\subseteq R$, with $\Cr(R_0)=F_0$. Here wide means having the
same unit space.

\begin{proposition}\label{grp:prop:marks}
The map \(\V(F_0)\to \V(Q)\) is an isomorphism with scale, and the intersection
map \(J\mapsto J\cap F_0\) identifies the ideal lattices. If \(V_n(J)\) is the set
of vertices whose units map into \(J\), then
\[
 \Kone(J)=\varinjlim\bigl(\Z^{V_n(J)},(b_{wv})_{w\in V_{n+1}(J),\,v\in V_n(J)}\bigr).
\]
The formula is natural for inclusions of ideals. The same marked summands in the
constant matrix system compute the scaled ordered \(\Kzero(J)\).
For $J_1\subseteq J_2$ the same formulas on
$V_n(J_2)\setminus V_n(J_1)$ compute the groups of $J_2/J_1$,
including the order and scale on $\Kzero$.
\end{proposition}
\begin{proof}
The scaled projection monoids agree at each stage and therefore
in the limit. A marked block propagates along every route of
positive multiplicity. The closure of the increasing union of
the marked stage images is an ideal, since products are computed
at common stages. It equals $J$. Indeed $J$ is generated by
projections, each equivalent to a stage diagonal, and a nonzero
constant diagonal in one block is full there. The same reasoning
in $F_0$ gives $J\cap F_0$ from the same marks.

Conversely mark the vertices belonging to a given ideal of $F_0$.
Quotient the constant and the circle systems by the marked
summands. The inclusion of the remaining constants into each
quotient stage is isometric, hence so is the limit inclusion by
the limit norm formula. Thus the ideal generated by the marks
in $Q$ intersects $F_0$ in the given ideal. Continuity gives the
group formulas and their naturality, with the rank-one coordinate
completed by the identity in the forced unitization. For the
subquotient take the quotient of the two marked systems before
passing to the limit. Exactness of inductive limits gives the
assertion, using the native stage scales.
\end{proof}

\subsection{A relative AF presentation}\label{grp:sec:af}

We now lift the constant part of the cyclic model. Start with
a separable unital AF extension $q:F\to F_0$ by $I$ and a
homomorphism $\delta:\Kone(Q)\to\Kzero(I)$. For
Proposition~\ref{prop:groupoid-cover} take any AF realization of
the cover over these cyclic constants, as in its extension proof.
For Theorem~\ref{thm:groupoid-realization} take $F$ to be the preimage of $F_0$ in the given
extension, and $\delta$ its index. This preimage is AF by closure
under extensions. In both cases we will construct the model
relative to $F$.

Write $F_{0,n}$ for the nested constant algebras in $F_0$. Choose
nested unital finite-dimensional $F_n\subseteq q^{-1}(F_{0,n})$
mapping onto $F_{0,n}$ with dense union in $F$. Indeed each
preimage is AF by Lemma~\ref{af-constant-preimage}. Take a
finite-dimensional exhaustion containing $F_{n-1}$, by
finite-dimensional perturbation. The images exhaust $F_{0,n}$ at
a finite step. Choose a later term also approximating the first $n$
elements of a fixed dense sequence in $I$ within $2^{-n}$.
The closure of the union contains $I$ and maps onto $F_0$.
The killed summands $F_n\cap I$ have dense union in $I$ since
the quotient-bearing component of an approximant to an ideal
element has norm at most the approximation error.

On each summand of \(F_n\) that survives \(q\), take matrix units lifting the
prescribed frame of \(F_{0,n}\). On the summands killed by \(q\), choose matrix
units with standard multiplicity inclusions from the preceding stage. The
surviving frames are already compatible with standard inclusions, because their
quotient frames have that property. Thus there is an AF groupoid \(H\) of \(F\)
with unit space \(Y\), with \(X\) closed invariant and \(H|_X=R_0\). Put
$U=Y\setminus X$. The paths in $U$ are exactly those entering
a killed vertex, so $I=\Cr(H|_U)$. We use matrix-unit bisections of \(H\)
as fixed AF columns. As the stages change, two such finite expressions with the
same boundary restriction differ by compact-open arrows over \(U\). For example,
within a lifted old matrix atom the union of its surviving finer copies misses
only the clopen part killed by \(q\), which is compact and contained in \(U\).

For each surviving vertex \(v\) at level \(n\), let \(P_{n,v}\subseteq U\) be the
open part of its lifted first matrix atom, and $p_{n,v}\in F$ the
projection of the full atom in $Y$. We call the chart of the
first circle coordinate on $X$ a root. On $U$ we shall lift it
by a partial bisection of the corresponding open atom.

For relatively clopen $P,Q'\subseteq U$ and an open bisection
$W:P\dashrightarrow Q'$ of $H|_U$ with compact-open holes
$S_W=P\setminus s(W)$ and $E_W=Q'\setminus r(W)$, put
\begin{equation}\label{grp:eq:ind}
 \ind_{P,Q'}(W)=[S_W]-[E_W]\quad\text{in }\Kzero(I),
 \qquad [D]=[1_D].
\end{equation}
Write $\ind_P$ if $Q'=P$. Composition acts from right to left.
The partial maps on $U$ used below have clopen domains and ranges.

\begin{lemma}[Prescribing the defects]\label{grp:lem:defects}
In either setting above, for each surviving vertex one can choose
compact-open defects $S,E\subseteq P=P_{n,v}$ with
$[S]-[E]=\delta(\xi_{n,v})$, where $\xi_{n,v}$ is the class of the
first coordinate completed by the identity. Every such pair occurs
as the exact holes of an open bisection of $H|_U$ on $P$. One can
also prescribe any compact-open AF bisection inside the required
source and range as part of this bisection.
\end{lemma}
\begin{proof}
Write $p=p_{n,v}$, $P=P_{n,v}$ and let $\xi$ be the class of
the rank-one coordinate in $\Kone(Q)$. Put
\[
 \Gamma(P)=\{[D]:D\subseteq P\text{ compact open}\}.
\]
This is the set of ideal classes below $[p]$ in $\V(F)$.
In fact, any such class has a representative in $pIp$, and
the compact-open subsets of $P$ exhaust this corner. Compress
the representative into a sufficiently large compact-open
corner up to equivalence, then diagonalize at a finite AF stage.
Conversely every such set gives a subprojection of $p$.

In the cover case $\xi\in H_Q([q(p)])$, so
\eqref{eq-local-index-stabilizer} and
Lemmas~\ref{lem:cover-intervals} and
\ref{lem-ideal-cancellation-fibers}(5) give
\[
 x=\delta(\xi)\in\operatorname{Stab}_M(\rho([p]))
                   \subseteq\mathcal R_{\Gamma(P)}.
\]
For a given extension lift the coordinate in $pAp$ to a partial
isometry by Lemma~\ref{af-partial-unitary-lift}. Its two defects
$e,f\in pIp$ have difference of classes $x$. The partial isometry
identifies the ideal corners of $p-e$ and $p-f$, preserving their
scales in $\Kzero(I)$, since its restriction to an ideal projection
belongs to $I$. The scales are $\Gamma(P)-[e]$ and $\Gamma(P)-[f]$
by AF cancellation. Thus again $x\in\mathcal R_{\Gamma(P)}$.

This gives a pair of defects. For \emph{any} pair with difference
$x$, the residual intervals agree. Indeed for $c\ge0$,
$c\in\Gamma$ exactly when $-c\in D_\Gamma$ in the notation of
Section~\ref{sec-nonstable-range}. Apply translation by the period
$x$ to $-[S]-c$ with $\Gamma=\Gamma(P)$. The residual intervals
are precisely $\Gamma(P\setminus S)$ and $\Gamma(P\setminus E)$
by the same corner argument. Removing the two ends of any prescribed
compact-open bisection from these complements subtracts the same
class on both sides and preserves equality of the intervals.

Match the two complements by alternating along compact-open
exhaustions. At a source step take the as yet unmatched part
of the next compact-open set. Its class occurs in the remaining
range interval. Choose a compact-open representative there and
match the two sets by a compact-open AF bisection, using equality
of their multiplicities at a common finite level. The residual
intervals remain equal by subtracting the same class on both
sides. Reverse the roles at the next step. Adjoining the prescribed piece
to this disjoint union gives an open bisection of $H|_U$ with exactly the prescribed
defects, including when both complements are empty. Write
$S_{n,v},E_{n,v}$ for the chosen source and range holes.
\end{proof}

\subsection{Compact corrections and successive refinement}\label{grp:sec:fusion}

Lemma~\ref{grp:lem:defects} provides the lifts one at a time.
We now make the choices compatible across levels, allowing
corrections on compact open subsets of $U$.

For clopen subsets of \(U\), every bisection used below is a homeomorphism between
its source and range, so images and preimages of compact sets in these supports
are compact. All statements about maps on a compact test include the domain of
definition there. A test on the range means the corresponding test for the inverse
map.

\begin{lemma}[Index calculus]\label{grp:lem:add}
The index in \eqref{grp:eq:ind} adds under composition with
matching ambient sets and changes sign under inversion.
Full matrix columns have index zero. Indices add under finite
unions with pairwise disjoint ambient sources and pairwise
disjoint ambient ranges.
\end{lemma}
\begin{proof}
For $W:P\dashrightarrow Q'$ and $V:Q'\dashrightarrow P'$,
\[
 \begin{aligned}
 S_{VW}&=S_W\sqcup W^{-1}(S_V\setminus E_W),\\
 E_{VW}&=E_V\sqcup V(E_W\setminus S_V).
 \end{aligned}
\]
The restrictions transport ideal classes. Subtracting cancels
the common intersection $S_V\cap E_W$ and gives the sum of the
indices. Inversion interchanges holes, full columns have none,
and in a disjoint union the two sets of holes add separately.
\end{proof}

For a root at level \(n\), apply \eqref{grp:eq:cycle} to the finer open bisections
of level \(n+1\). On the \(m\) finer copies belonging to a given pair of vertices,
the first \(m-1\) edges are AF columns, and the last edge is transported from the
appropriate power \(W^b\) in the first matrix atom of the finer vertex. Set
\(W^0\) equal to the identity on that whole atom. Use the fixed finer frames and
restrict to the finer surviving copies of the old root. This defines a candidate
\(B_{n,v}(W_{n+1})\) on the old open atom. Its domain and range miss compact-open
sets. Within each set of copies the only index contribution is that of the wrap,
because full matrix columns transport the defects without correction. The
discarded part of the old atom is compact and is counted on both sides. We obtain
\begin{equation}\label{grp:eq:recindex}
 \ind_{P_{n,v}}\bigl(B_{n,v}(W_{n+1})\bigr)
 =\sum_{w\in V_{n+1}} b_{wv}\,\ind_{P_{n+1,w}}(W_{n+1,w}).
\end{equation}
Applying $\delta$ to the $\Kone$ connecting formula shows that
this is the index prescribed for $W_{n,v}$.

More generally, on a route \((m,b)\), the power \(k\in\Z\) of the circle
coordinate sends slot \(j\) to \(j+k\bmod m\), with exponent
\begin{equation}\label{grp:eq:quotient-power}
     b\left\lfloor\frac{j+k}{m}\right\rfloor
\end{equation}
in the target root. The floor is the usual integer floor, including for negative
arguments. Indeed writing $j+k=mq+i$ with $0\le i<m$ gives the
term $z^{bq}e_i$ by \eqref{grp:eq:cycle}. On the open atoms this
power formula will be used only modulo compact sets.

\begin{lemma}[Compact correction]\label{grp:lem:repair}
Let $W,B$ be open AF bisections on $P$ with compact-open holes
and equal index. Given finitely many compact-open source and range
tests for $W$, there is a bisection $W'$ with the exact source and
range of $W$ satisfying those tests, of the form
\begin{equation}\label{grp:eq:perm}
 W'=C\sqcup(B\setminus D),\qquad D\subseteq B,
\end{equation}
where $C,D$ are compact-open bisections.
\end{lemma}
\begin{proof}
Let $L$ consist of the arrows of $W$ on the source or range tests.
Remove from $B$ the arrows $D$ meeting $S_W\cup s(L)$ at their
source or $E_W\cup r(L)$ at their range. Both $L$ and $D$ are
compact open since the supports are clopen. Deletion leaves the
index unchanged since $[s(D)]=[r(D)]$, as does adjoining $L$.
The resulting bisection has supports inside those of $W$.
The remaining holes in these supports have equal classes by
subtraction of the index of $W$. Match them by a compact-open
AF bisection, using equality of ranks at a common stage. Its union
with $L$ gives $C$. This also preserves the undefined parts of
the tests.
\end{proof}

\begin{lemma}[Finite tests]\label{grp:lem:trace}
With the holes of the variables fixed, the exact holes of any
finite collection of signed powers and compositions with matching
ambient sets can be preserved by finitely many compact-open source
and range tests on the variables. We may also preserve the values
of the words and their inverses on prescribed compact-open sets.
\end{lemma}
\begin{proof}
For $VW$ first preserve the two pairs of holes of $V,W$.
The formulas in Lemma~\ref{grp:lem:add} require only the additional
values of $W^{-1}$ on $S_V\setminus E_W$ and of $V$ on
$E_W\setminus S_V$. For a source test $T$ preserve $W$ on $T$
and $V$ on $W(T\cap s(W))$. Apply the same rule to the inverse
for a range test. These sets are compact open. Induction on word
length proves the assertions, including failed steps. For a
disjoint union use the tests on each piece.
\end{proof}

\begin{proposition}[Simultaneous refinement]\label{grp:prop:fusion}
Choose defects and, optionally, a compact-open partial bisection
for each root as in Lemma~\ref{grp:lem:defects}. There are open
bisections $W_{n,v}$ with exactly these defects and containing
the prescribed pieces, such that
\begin{equation}\label{grp:eq:fusion}
 W_{n,v}=C_{n,v}\sqcup
          \bigl(B_{n,v}(W_{n+1})\setminus D_{n,v}\bigr),
\end{equation}
where $C_{n,v},D_{n,v}$ are fixed compact-open bisections and
$D_{n,v}\subseteq B_{n,v}(W_{n+1})$.
\end{proposition}
\begin{proof}
Exhaust $U$ by increasing compact-open sets $U_n$. Start with
the first level supplied by Lemma~\ref{grp:lem:defects}. At step
$n$ we have tentative bisections through level $n$ and permanent
equations \eqref{grp:eq:fusion} below level $n$. For each current
root require agreement in both directions on $U_n$ intersected
with its atom and on its prescribed piece. These are compact-open
tests since the atoms are relatively clopen in $U$.

Pass the requirements to finer levels, starting with the first.
For an existing equation $W=C\sqcup(B\setminus D)$, preserve
the exact holes of the candidate $B$, its values over $s(D)$
and the source and inverse tests passed to this level. These
require only finitely many finer tests by Lemma~\ref{grp:lem:trace}
applied to the cyclic formula, with the discarded compact part
fixed. In particular $D$ remains a sub-bisection. Deleting it leaves
exactly the previous supports, so adjoining $C$ still gives a
bisection with the original holes and the required agreements.

Choose provisional roots at level $n+1$ by
Lemma~\ref{grp:lem:defects}. At level $n$ use
\eqref{grp:eq:recindex} and Lemma~\ref{grp:lem:repair} to install
the new equations with all tests just obtained. Recompute the
earlier levels in descending order with their fixed additions
and deletions. The preceding argument proves the induction step.

Each root and its inverse eventually agree on every compact-open
test. Their stabilized restrictions are open AF bisections and
give mutually inverse maps on the prescribed supports. Indeed a
fixed arrow and its two endpoints eventually lie in the tests on
both sides. Each finite word follows only finitely many points,
with any undefined step detected by the fixed holes. Its value
therefore stabilizes to the corresponding word of the limits.
This proves \eqref{grp:eq:fusion} for the limiting bisections.
\end{proof}

\subsection{The groupoid of the extension}\label{grp:sec:top}

The corrections in Proposition~\ref{grp:prop:fusion} are confined
to compact subsets of $U$. We use this fact to join the lifts
on $U$ to the prescribed charts on the closed complement $X$.

\noindent\emph{Joining the charts.}
Identify clopen partial homeomorphisms of $U$ if they agree,
including their domains, off a compact source set. This is an
inverse semigroup congruence. Indeed the two images of the
exceptional set in the respective domains are compact, giving
the inverse assertion. Under composition an additional compact
error pulls back to a compact set since domains and ranges are
clopen. Finite disjoint unions and restrictions to clopens respect
this relation. Two clopen lifts in $Y$ of the same boundary set
differ by a compact-open subset of $U$.

Modulo this congruence a root is invertible on its whole open
atom. Using its signed powers and the AF columns thus respects
the multiplication and inversion of partial monomial matrices
at each stage. Upon refinement the constant columns agree off
the killed cylinders. Equations \eqref{grp:eq:fusion} and
\eqref{grp:eq:quotient-power} give the same assertion for every
power of a root. Hence every finite word, also with clopen
restrictions, agrees on $U$ modulo compact sets with the lift
of its boundary calculation at any sufficiently late common
stage. Here the boundary calculation uses the actual monomial
matrices. In particular a literal cylinder identity lifts to
an identity there modulo a compact set.

For each root join its open bisection to the boundary root chart.
The source and range are the full lifted atom minus the respective
compact-open holes. To verify continuity at $x\in X$ take a clopen
neighbourhood $O$ of its image. At a sufficiently late stage the
rewritten root sends the source cylinder of $x$ into a target
cylinder contained in $O\cap X$. In fact the monomial permutes
the corresponding slots at every finer stage. In $Y$ the portion
of that lifted target cylinder outside $O$ is compact in $U$.
Delete its compact preimage under the rewritten open map, the
compact rewrite error and the source holes from the lifted source
cylinder. This leaves a neighbourhood of $x$ mapped into $O$.
The inverse works in the same way.

Let $G$ be the groupoid of germs generated by these joined partial
homeomorphisms and the AF matrix columns, with clopen restrictions.
They preserve $U$ and $X$. On $U$ each new germ already belongs
to $H|_U$, so $G|_U=H|_U$. Restricting germs over $X$ gives a
surjection onto $R$. If a word fixes $x\in X$, write its boundary
restriction near $x$ as a monomial at a common stage. The fixed
point calculation in Section~\ref{grp:sec:quotient} gives a
literal cylinder identity at a later stage. On the lifted cylinder
we have the identity outside a compact subset of $U$. This subset
is closed in $Y$ and misses $x$. Thus the germ in $Y$ is the unit.
Applying this to the comparison of two words proves injectivity.
The restricted charts are exactly a basis for $R$, so $G|_X=R$
topologically. This argument includes the case where $U$ is not
dense.

Both reductions are principal. Thus $(r,s):G\to Y\times Y$ is
continuous and injective, giving Hausdorffness. The germ charts
give a countable compact-open bisection basis. The AF charts
identify $H$ with a wide open subgroupoid of $G$, with
$H|_X=R_0$.

\smallskip
\noindent\emph{Two clopen sets.}
Let $K\subseteq G$ be compact, $d\ge1$, and $V\subseteq Y$ a
clopen neighbourhood of both ends of $K\setminus H$. There are
disjoint clopen sets $W_0,W_1\subseteq V$ such that
\begin{enumerate}[label=\textup{(\roman*)}]
\item every arrow of $K\setminus H$ goes from one of $W_0,W_1$
to the other,
\item there are $d$ compact-open bisections of $H$ with common
source $W=W_0\cup W_1$ and pairwise disjoint ranges in $V\setminus W$.
\end{enumerate}

Indeed $K\setminus H$ is compact and lies over $X$. Cover it by
finitely many boundary monomial charts at a common stage $s$.
Let $k\ge1$ bound the absolute exponents. Choose $n\ge s$ with
$n+1\ge2(d+1)k$ such that $V$ is a union of level-$n$ cylinders
in $Y$. Each expanded exponent $a$ at that level has
$|a|\le h=kL_n$. For every route with $b\ne0$ and every old
matrix slot in $V$, take the first $h$ and last $h$ of its $m$
new copies for $W_0$ and $W_1$ respectively. Use their full
lifted cylinders. We have $m\ge2(d+1)h$.

A column with zero new exponent is a constant matrix column
on the boundary and gives an arrow of $H$. For a nonzero new
exponent, \eqref{grp:eq:quotient-power} requires $b\ne0$ and
a passage across the end of the list of copies. If $a>0$ then
$j\ge m-a$ and $j+a-m<h$. If $a<0$ then $j<-a$ and
$j+a+m\ge m-h$. The target may belong to a different old
matrix slot, but it too lies in $V$ for the arrows in question.
This proves (i). In each family of $m$ copies the remaining
$m-2h\ge2dh$ slots accommodate $d$ disjoint copies of the selected
$2h$ by AF matrix columns. Taking their unions proves (ii).
In particular $W_0$ and $Y\setminus W_0$ give the colouring in
Theorem~\ref{thm:groupoid-realization}.

\smallskip
\noindent\emph{Dimension and exactness.}
The two sets $Y\setminus W_i$ cover $Y$. The arrows of $K$ having
both ends in either one of these sets form a compact subset of
$H$, hence lie in a compact open AF stage subgroupoid. Applied to
the closure of a relatively compact open set, this gives dynamic
asymptotic dimension at most one. Our groupoid is second countable,
principal and \'etale with zero-dimensional unit space. By
\cite[Remark~8.5(i) and Theorem~8.6]{GWY},
\[
 \dim_{\mathrm{nuc}}\Cr(G)\le1 .
\]
In particular $\Cr(G)$ is nuclear, so $G$ is amenable by
\cite[Theorem~5.4]{Takeishi}. Thus the full open--closed exact
sequence \cite[Proposition~4.3.2]{Sims} is also the reduced one.
The inclusion of $\Cr(H)$ by extension by zero is isometric.
Indeed the regular representation on a source fibre $G_y$
restricts to a sum over the sets $H_{r(\gamma)}\gamma$, with
one representative $\gamma$ per set. These carry the regular
representations of $H$ at $r(\gamma)$, including the one at $y$.

\smallskip
\noindent\emph{Orbits, ideals and traces.}
Three distinct $H$-orbits inside a $G$-orbit would give three
points joined pairwise by arrows outside $H$. Taking those three
arrows for $K$ contradicts (i). Moreover $H$ and $G$ have the
same orbit closures. On $U$ they agree. On $X$ a monomial arrow
takes each sufficiently fine source cylinder onto a cylinder of
the same vertex. A constant column takes its source point into
that target cylinder. This proves density of the $H$-orbit in
the $G$-orbit. In particular the two groupoids have the same open
invariant sets. By \cite[Theorem~4.3.3]{Sims}, applicable since
all closed invariant reductions are principal, intersection with
$\Cr(H)$ identifies their ideal lattices. Indeed for an invariant
open set the two quotient maps restrict compatibly, and the
inclusion on the closed complement is isometric by the same
source fibre argument.

For an $H$-invariant Radon measure $\mu$, (ii) gives
$(d+1)\mu(W)\le\mu(V)$. For every compact-open bisection $K$,
both ends of $K\setminus H$ are therefore null. On $K\cap H$
use $H$-invariance, exhausting by compact-open sub-bisections.
Thus the invariant measures coincide. In a principal ample
groupoid tracial states correspond to invariant probability
measures by the diagonal expectation. Indeed a compact-open
bisection off the units partitions into finitely many bisections
each with disjoint source and range, on whose indicators a trace
vanishes. Invariance follows by comparing the initial and final
projections. Conversely invariance gives the trace identity on
bisection indicators by inversion. In particular restriction gives
an affine homeomorphism on tracial state spaces, both with the
weak star topology. The inverse takes a trace on $\Cr(H)$,
restricts it to the diagonal and composes with the expectation
of $\Cr(G)$ onto that diagonal. This formula also works for
locally compact unit spaces since the diagonal contains an
approximate identity.

\subsection{Identification of the invariant}\label{grp:sec:compare}

To identify the extension by Theorem~\ref{thm-middle-circle-V},
we determine the preimage of the constant matrices and compute
the index map.

\noindent\emph{The boundary map.}
Set $B=\Cr(G)$. The inclusion of $\Cr(H)$ identifies $F$ with the
full preimage of $F_0$ in $B$, since it contains $I$ and maps onto
$F_0$. Complete the indicator of each joined root chart by the
identity outside its matrix atom. It lifts the corresponding
quotient unitary and has initial and final defects $1_{S_{n,v}}$
and $1_{E_{n,v}}$. Its index is $\delta(\xi_{n,v})$ by
Lemma~\ref{grp:lem:defects}, where $\xi_{n,v}$ is the class of
the rank-one coordinate. These classes generate $\Kone(Q)$ by
continuity. Thus the actual boundary homomorphism is $\delta$.

\begin{proof}[Groupoid assertion of Proposition~\ref{prop:groupoid-cover}]
Take $F$ realizing the cover. Proposition~\ref{grp:prop:marks}
identifies $\V(F_0)$ with $\V(Q)$. By the boundary calculation,
Theorem~\ref{thm-middle-circle-V} and
Lemma~\ref{lem:cover-intervals} identify $\V(F)\to\V(B)$ with
$\rho$, preserving the endpoint markings, unit and native scales.
\end{proof}

\begin{theorem}[Groupoid models and the AF subalgebra]
\label{thm:groupoid-realization}\label{grp:nonunital}
Let $0\to I\to A\to Q\to0$ be a separable extension with $I$
AF and $Q$ a real-rank-zero \AT{} algebra. There is a
second-countable locally compact Hausdorff principal amenable
ample groupoid $G$ with unit space $Y$ and invariant open subset
$U\subseteq Y$ such that the extension is isomorphic to the untwisted reduction sequence
\[
 0\longrightarrow\Cr(G|_U)\longrightarrow\Cr(G)
    \longrightarrow\Cr(G|_{Y\setminus U})\longrightarrow0 .
\]
The reduction over $U$ is AF. For $Q$ nonzero and unital the
closed reduction can be chosen to be the cyclic model of
Section~\ref{grp:sec:quotient}. For $Q$ nonunital it can be taken
to be an invariant open reduction of the cyclic model of its
unitization.

There is an open AF subgroupoid $H\subseteq G$ with unit space
$Y$ and $H|_U=G|_U$. Write $D=\Cr(H)$ and identify $A$ with
$\Cr(G)$. Then $I\subseteq D$, and the following hold.
\begin{enumerate}[label=\textup{(\roman*)}]
\item Each $G$-orbit is the union of at most two $H$-orbits, each
dense in the given $G$-orbit. Intersection with $D$ identifies
the ideal lattices of $A$ and $D$. Restriction is an affine
homeomorphism of their tracial state spaces.
\item For each compact $K\subseteq G$ there is a clopen colouring
of $Y$ with at most two colours such that every arrow of $K$
with both ends of the same colour belongs to $H$.
The dynamic asymptotic dimension of $G$ is at most one.
\item If $A$ is unital then $Y$ is compact. For nonzero unital
$A$ the unit ball of $D$ is dense in that of $A$ for
$\|a\|_{2,u}=\sup_{\tau\in\mathrm T(A)}\tau(a^*a)^{1/2}$.
\item For $A\ne0$ the nuclear dimension of $A$ is zero if $Q$
is AF and one otherwise. For unital $Q$, the AF case is
equivalent to $\Kone(Q)=0$.
\end{enumerate}
\end{theorem}
\begin{proof}
\emph{Identification of the unital extension.}
If $Q=0$ the AF model of $A$ with $G=H$ and $U=Y$ gives
all the assertions. Assume henceforth that $Q\ne0$. For unital
$A$, apply Section~\ref{grp:sec:af} to the preimage $F$ of $F_0$
in $A$ and to $\delta=\partial_A$. By
Section~\ref{grp:sec:top} the constructed groupoid has compact
unit space and gives the indicated reduction sequence with
middle algebra $B=\Cr(G)$, as well as \textup{(i)} and
\textup{(ii)}. The maps $\V(F)\to\V(A)$ and $\V(F)\to\V(B)$
are surjective with identical fibres by
Theorem~\ref{thm-middle-circle-V}, since both use $F_0\subseteq Q$
and the same index. They therefore give an isomorphism of marked
invariants with identity maps on the endpoint invariants.
Theorem~\ref{main-classification} gives a unital isomorphism
$A\to B$ carrying $I$ onto $\Cr(G|_U)$ and inducing this
invariant isomorphism. We take $D$ in $A$ to be the inverse
image of $\Cr(H)$ under this isomorphism. There is no assertion
that the isomorphism fixes the original $F$ pointwise.

\emph{Uniform tracial density.}
Suppose $A$ is nonzero and unital. The unital AF algebra $D$
has a tracial state, so \textup{(i)} gives one on $A$.
For a finite set $\mathcal S\subset C_c(G)$ and an integer $d\ge1$,
apply the two-clopen-set construction of Section~\ref{grp:sec:top}
with $K$ the union of the supports and $V=Y$. Put $p=1_W$ for
$W=W_0\cup W_1$. The $d$ bisections in $H$ give partial isometries
in $D$ with initial projection $p$ and pairwise orthogonal final
projections under $1-p$. Thus
\[
 (d+1)[p]\le[1_D]\quad\text{in }\V(D),\qquad
 \tau(p)\le(d+1)^{-1}\quad(\tau\in\mathrm T(A)).
\]
Both ends of each arrow of $K\setminus H$ lie in $W$. Hence
$a(1-p)$ and $(1-p)a$ have compact support in $H$ for
$a\in\mathcal S$. The first of these satisfies
\[
 \|a(1-p)\|\le\|a\|,\qquad
 \|a-a(1-p)\|_{2,u}^2
   =\sup_{\tau\in\mathrm T(A)}\tau(pa^*ap)
   \le\frac{\|a\|^2}{d+1}.
\]
Let $d$ tend to infinity and use norm density of the contractions
in $C_c(G)$ in the unit ball of $A$. This proves \textup{(iii)}.

\emph{The locally compact case.}
For nonunital $A$ use $0\to I\to A^\dagger\to Q^\dagger\to0$.
Forced unitization preserves the \AT{} presentation by adding
a scalar summand at each stage, and preserves real rank zero by
scalar translation. For unital $Q$ use the disjoint union of its
cyclic model and a point for $Q^\dagger=Q\oplus\C$.

By \cite[Theorem~4.3.3]{Sims} the ideal $A$ corresponds to an
invariant open set $Y'$ containing $U$. Its complement is a single
unit, since the restriction algebra there is $\C$ and contains
the continuous functions on the complement. The remaining closed
reduction represents $Q$. In the case $Q^\dagger=Q\oplus\C$
the deleted point is the added scalar point by the prescribed
quotient $\Kzero$ map on the scalar summand and ideal support.

Restrict $G$ and $H$ to $Y'$. The restricted $H$ is AF,
by restricting its increasing stages to an increasing compact-open
exhaustion of the open set. For a compact set of arrows in the
reduction choose a compact open neighbourhood $V$ of the
relevant endpoints inside $Y'$ in the two-clopen-set argument. The bisections and both clopen sets then stay inside.
The arguments of Section~\ref{grp:sec:top} for orbits, ideals,
invariant measures and dimension now apply to the reduction.

\emph{Nuclear dimension.}
Section~\ref{grp:sec:top} gives $\dim_{\mathrm{nuc}}A\le1$ in
both cases. Moreover $A$ is AF exactly when $Q$ is AF, by passage
to quotients and closure under extensions. This proves the
dimension formula by \cite[Remark~2.2(iii)]{WZ}. If $Q$ is
nonzero and unital and $\Kone(Q)=0$, the AF algebra $F_0$ of
cyclic constants has the same graded dimension range as $Q$
by Proposition~\ref{grp:prop:marks} and
Lemma~\ref{quotient-graded-range}. Proposition~\ref{elliott-quotient-realization}
gives $Q\cong F_0$. The converse holds for every AF algebra.
\end{proof}

\begin{example}[A nonzero index]\label{grp:ex:odometer}
We give two extensions with the same odometer quotient.
The first has a proper isometry and the second is stably finite.

Let $X_2=\varprojlim_n\Z/2^n\Z$ with odometer $h(x)=x+1$.
On $X_2\times(\mathbb N_0\cup\{\infty\})$ use
\[
 S(x,n)=(h(x),n+1),\qquad S(x,\infty)=(h(x),\infty).
\]
The range omits the clopen floor at zero. The partial action
groupoid is principal by freeness of $h$. It is Hausdorff and
ample. On the open ray $h^{-n}(x)$ parametrizes the copies of
the pair groupoid on $\mathbb N_0$. Thus the ideal is
$C(X_2)\otimes\mathcal K$. The closed reduction is the odometer
transformation groupoid. Both reductions are amenable, so the
full open--closed sequence is also reduced. Indeed an element
in the kernel of the regular representation restricts to zero
on the closed reduction, hence belongs to the open ideal, where
the regular representation is faithful.

Let $u$ implement $h$ and $p$ be the zero residue projection
modulo $d=2^n$. The elements $u^i p u^{-j}$ for $0\le i,j<d$
are matrix units, and $u^dp$ has full spectrum in the corner
by the bilateral shift on that residue in a regular representation.
They generate a matrix circle containing $u$ as the cyclic shift
with last entry $u^dp$. The increasing union of these algebras generates the
crossed product. Subdividing residues gives the route $(2,1)$,
and after $k$ steps the route $(2^k,1)$ in the corresponding
slot order. Thus the quotient is simple by minimality and
principality, has real rank zero by the grid estimate above
and has $\Kone\cong\Z$ generated by $[u]$. The indicator of the graph of $S$ is an
isometry lifting $u$, with range defect the floor. Hence
$\partial[u]=-\mathbf 1$ in $C(X_2,\Z)$.

For a stably finite example use the one-point compactification
of two disjoint rays in place of $\mathbb N_0\cup\{\infty\}$.
Keep the outgoing ray as above, and on the incoming ray send
$(x,n)$ to $(h(x),n-1)$ for $n>0$. Leave its floor outside the
domain. Both rays have the same boundary action. On the incoming
ray use $h^n(x)$ to parametrize the pair groupoids. Listing the
incoming ideal first, the index is now
\[
 \partial[u]=(\mathbf 1,-\mathbf 1)\in C(X_2,\Z)^{\oplus2}.
\]
Every matrix isometry maps to a unitary in the stably finite
quotient. Its range defect has positive class in the ideal and
lies in the index image, hence is zero by AF cancellation.
Both examples are essential. If a positive element annihilates
the ideal, its diagonal expectation vanishes on the dense open
part and hence everywhere. Faithfulness gives the assertion.

In the second example injectivity of the index gives $\Kone(A)=0$
by exactness, while $\dim_{\mathrm{nuc}}A=1$ by
Theorem~\ref{thm:groupoid-realization}. Such an extension cannot
come from an aperiodic Cantor system with one minimal component.
On that component the invariant continuous integer-valued functions
are constant, so the implementing unitary generates the quotient
$\Kone$ by the Pimsner--Voiculescu sequence. It lifts to the global
implementing unitary and hence has index zero.
\end{example}

\end{document}